\documentclass[reqno]{amsart}
\usepackage{amssymb,amsmath,amsthm,mathtools}
\usepackage{fvextra}
\usepackage[hidelinks,unicode]{hyperref}
\newcommand{\certprog}[1]{Program~\ref{cert:prog:#1}}
\DefineVerbatimEnvironment{CertSource}{Verbatim}{fontsize=\scriptsize,breaklines=true,breakanywhere=true,breakautoindent=true}
\AddToHook{env/abstract/begin}{}
\allowdisplaybreaks
\newcommand{\B}{\mathcal B}
\newcommand{\D}{\mathcal D}
\newcommand{\T}{\mathcal T}
\newcommand{\M}{\mathcal M}
\newcommand{\F}{\mathbb F_2}
\newcommand{\Ncal}{\mathcal N}
\newcommand{\Scal}{\mathcal S}

\DeclareMathOperator{\gr}{gr}
\DeclareMathOperator{\im}{im}
\DeclareMathOperator{\var}{var}

\theoremstyle{plain}
\newtheorem{theorem}{Theorem}[section]
\newtheorem{lemma}[theorem]{Lemma}
\newtheorem{proposition}[theorem]{Proposition}
\newtheorem{corollary}[theorem]{Corollary}
\theoremstyle{definition}

\numberwithin{equation}{section}

\begin{document}
\hypersetup{pdfauthor={Yilin Zhou and Zidong Gao},pdftitle={The Specht property of the Burnside variety of exponent four},
pdfkeywords={variety of groups, Specht property, finite identity basis, Burnside variety}}
\title[The Specht property in exponent four]%
{The Specht property of the Burnside variety of exponent four}

\author{YILIN ZHOU}
\address{School of Mathematics, Northwest University, Xi'an, 710127, Shaanxi, P.R. China}
\email{zhou990619@163.com}

\author{ZIDONG GAO}
\address{School of Mathematics, Northwest University, Xi'an, 710127, Shaanxi, P.R. China}
\email{zidonggao@yeah.net}


\begin{abstract}

We prove that every subvariety of the Burnside variety $\mathcal{B}$ of exponent four has a finite basis of group identities. This establishes the Specht property for $\mathcal{B}$ and gives an affirmative answer to Problem 17.97, posed by P. M. Neumann in the Kourovka Notebook \cite{KOUROVKA}.
\end{abstract}

\maketitle
\enlargethispage{3pt}

\section{Introduction}\label{sec:definitions}

Our coefficient field is the field \(\F\) of two elements. Let
\(\B=\mathcal B_4\) be the Burnside variety defined by \(x^4=1\).
A variety of groups is \emph{finitely based} if it can be defined by finitely
many identities in the language of groups. It has the \emph{Specht property}
if every one of its subvarieties, including the variety itself, is finitely
based. Theorem~\ref{thm:main} establishes the Specht property for \(\B\).
The assertion is the affirmative answer to Problem~17.97, posed by
P.\,M. Neumann in the \emph{Kourovka Notebook} \cite{KOUROVKA}.

Every soluble subvariety of \(\B\) has a finite
basis \cite[pp.~275, 278]{GK}. In fact, if the derived length is bounded
throughout the variety, Tobin's theorem gives a uniform bound on the
nilpotency class of the derived subgroups \cite{TOBIN}. The relatively free
group of countable rank then has nilpotent derived subgroup. Its identities
have a finite basis by Krasil'nikov's theorem \cite{KRAS}, and these are
precisely the identities of the variety. Quick classified an interval of subvarieties of the variety
of \(4\)-Engel groups in \(\B\) \cite{QUICK97} and proved that this
\(4\)-Engel variety is maximal among the proper subvarieties of \(\B\)
\cite{QUICK99}. Section~\ref{qu:section} uses the classification to
reduce the finite basis problem to a single subvariety.

For comparison, Gao and Zhou construct a countable group generating a
\emph{limit variety}, that is, a variety without a finite basis whose proper
subvarieties are all finitely based \cite[Theorem~7.1]{GAOZHOU}. This
limit variety lies in the product variety \(\mathcal B_4\mathcal B_2\), where
\(\mathcal B_2\) denotes the variety of elementary abelian \(2\)-groups.
Groups in this product have a normal subgroup of exponent dividing four
with elementary abelian quotient. Such extensions have exponent dividing eight. Theorem~\ref{thm:main}
concerns varieties in which every group has exponent dividing four.

\subsection{Notation and the reduction to relative identities}
For a variety \(\mathcal A\), let \(F_{\mathcal A}(X)\) be its relatively
free group on \(X\), and let \(R_{\mathcal A}(G)\) be the verbal subgroup
generated by the values in \(G\) of the laws of \(\mathcal A\).
We use the commutator convention \([a,b]=a^{-1}b^{-1}ab\) and associate
longer commutators to the left. Write \(\gamma_1G=G\) and
\(\gamma_{i+1}G=[\gamma_iG,G]\), with
\(\gr_iG=\gamma_iG/\gamma_{i+1}G\). For the lower exponent-two central
series write \(P_1G=G\) and \(P_{i+1}G=(P_iG)^2[P_iG,G]\), where
\(K^2\) is the subgroup generated by the squares in \(K\).
Write \(G^{(0)}=G\) and \(G^{(j+1)}=[G^{(j)},G^{(j)}]\).
The varieties \(\Ncal_c\) and \(\Scal_j\) consist of the groups of
nilpotency class at most \(c\) and derived length at most \(j\),
respectively. A variety is called soluble if it is contained in
\(\Scal_j\) for some fixed \(j\). We write \(\vee\) for the join of varieties and \(\cap\) for
their meet.

For finite rank \(r\ge1\), write \(B(r,4)=F_{\B}(r)\).
Wright proved that \(\gamma_{3r}B(r,4)=1\) \cite[Theorem~3]{WRIGHT}.
Each lower central factor of \(B(r,4)\) is generated by the images of
commutators of the corresponding weight in the \(r\) generators. These
factors are finitely generated abelian groups of exponent dividing four.
Consequently \(B(r,4)\), and hence every \(r\)-generated group in \(\B\),
is a finite \(2\)-group.

A \emph{mark} is an involution with abelian normal closure. Such a normal
closure is elementary abelian, since it is generated by conjugate
involutions. Let \(\T\) be the variety generated by the groups in \(\B\)
that are generated by marks. Define \(\D\) within \(\B\) by the fourth
Engel identity \([y,x,x,x,x]=1\) and the identity \(\lambda(y,x,z)=1\),
where
\[
\begin{aligned}
 \lambda(y,x,z)={}&[y,x,x,x,z]\,[y,x,x,y,z,x]\\
                 &{}\cdot[y,x,x,z,x,z,z]\,[z^2,x,y^2,x,x].
\end{aligned}
\]
For \(F=F_{\D}(\aleph_0)\) and \(H=R_{\T}(F)\),
Theorem~\ref{thm:cutoff} gives \(H\cap\gamma_{25}F=1\). In the lattice
of subvarieties of \(\D\), this identity yields
\(\D=\T\vee(\D\cap\Ncal_{24})\).

The other variety in the reduction is \(\M\), the least insoluble
subvariety of \(\B\) (Theorem~\ref{li:least}). We recall the construction
to specify the notation. Let \(e_1,e_2,e_3\) form an orthonormal basis
of a space over \(\F\), with alternating bracket \([e_i,e_j]=e_k\) for
distinct \(i,j,k\). Partition an even number \(s\ge2\) of labels into
pairs and distinguish the pair \(\{0,1\}\). Give its labels colors \(1\)
and \(2\), respectively. A commutator starting at label \(0\) and using
every other label once determines a scalar \(\ell\) as follows. Assign
each remaining pair a common color, evaluate the commutator on the
corresponding basis vectors and sum the \(e_3\)-coordinates over all
assignments. Set \(\ell=0\) on shorter lists. In the unital associative
algebra on the \(s-1\) remaining letters \(X_i\), impose the relation that
every monomial with a repeated letter is zero. Let \(A_s\) be the quotient
of the right regular module by the right ideal of those \(f\) for which
\(\ell(fg)=0\) for all \(g\). The units \(1+X_i\) induce a group \(K_s\)
of operators on \(A_s\). Then \(\M\) is the join of the varieties
generated by the groups \(H_s=(A_s,+)\rtimes K_s\).

\subsection{Multilinear notation and the weight bound}
In \(F_{\B\cap\Ncal_n}(n)\), let \(T_n\) be the intersection of the
kernels of the \(n\) endomorphisms that each delete one free generator.
It is spanned by the commutators of weight \(n\) in which each generator
occurs once, and is a vector space over \(\F\) for \(n\ge2\).
Fixing the initial letter of a left-normed commutator identifies the
remaining entries with an ordered list, whose entries we call
\emph{actors}. For a list of \(m\) distinct actors, the \emph{cubic sum}
\(C_m\) ranges over all assignments of its positions to three ordered,
nonempty subsequences. Each term concatenates these subsequences in their
assigned order and retains the original order within each subsequence.
The enlarged space \(T_n^+\) is defined by imposing two types of
relations on actor lists. A proper cubic sum vanishes whenever it has
a nonempty left or right context, and any two full cubic sums are equal.
If \(c_n\) denotes their common class, then \(T_n=T_n^+/\langle c_n\rangle\).

Each bracket tree has one output terminal in addition to its input
terminals. A \emph{decorated test} attaches further bracket trees at
terminals, assigns three distinct fixed colors to three external leaves,
and pairs the remaining external leaves. The test contracts the bracket
tensor and sums over the common colors of the pairs. Write \(Q_n\) for
the common kernel of these tests on \(T_n\), and \(W_n=T_n/Q_n\).
For a partition \(p\) of the input labels, \(d_p\) identifies the labels
in each block, and \(N_p\) sums over the permutations acting within
blocks. We also write \(d_i\) for the endomorphism deleting the generator
with label \(i\). On an additive layer generated by the labels in \(S\),
the product \(\prod_{i\in S}(1-d_i)\) projects onto the component of
support exactly \(S\). At the level of group words, successive replacements
\(w\mapsto w\,d_i(w)^{-1}\) impose the corresponding deletion conditions,
since the deletions commute.

The pairing groups of Section~\ref{li:chapter} determine \(\M\).
The multilinear tests and their kernels control the relations obtained
when input labels are identified. The localization step in
Section~\ref{qu:section} reduces the problem to \(\D\).
For a class of weight \(n\), evaluation on \(n+1\) marks gives equations
on subsets of the support. These are the cocycle equations of a simplex.
The group identities of Section~\ref{sec:rows} show that each
coboundary represents zero in the homogeneous component. The resulting bound on \(H\)
gives the finite basis theorem in Section~\ref{sec:main}.
Appendix~\ref{app:programs} contains the source code and inputs for the nine finite calculations used in the proof. References to individual programs identify the calculation used at each step. The same sources are supplied as ancillary files with instructions and expected outputs.

\section{Pairing groups and the least insoluble variety}\label{li:chapter}
The pairing construction uses the binary Lie algebra of Razmyslov~\cite{RAZ}. The construction associates a finite group to each pairing. These groups determine the least insoluble subvariety and give the lower bound for the four-generator comparison. Write $\delta_s$ for the derived word on the $2^s$ leaves of the balanced binary tree, with $\delta_0(x)=x$.

\subsection{Finite groups attached to paired labels}\label{li:groups}
Fix a positive even integer $n$.
Identify the colors $1,2,3$ with the nonzero elements of the binary plane, whose addition is denoted by $\oplus$. On the three-dimensional $\F$-space with basis $e_1,e_2,e_3$, define
\[
 [e_i,e_j]=e_{i\oplus j},\qquad e_0=0 .
\]
The Jacobi identity on basis triples shows that the bilinear extension defines a Lie algebra $L$. Let $M_i$ be the matrix of the right adjoint action of $e_i$ on row vectors. Each $M_i$ is symmetric with zero diagonal, and the bracket of two distinct $M_i$ is the matrix of the third color.

Choose a perfect matching on $n$ labels. Name the ends of one distinguished pair $0,1$ and assign them colors $1,2$, respectively. Assign both ends of each other pair the same color and sum independently over these colors. A Lie tree on all the labels evaluates either to zero or to $e_3$, by adding colors. Its \emph{pairing value} is the parity of the number of nonzero evaluations.

Designate label 0 as the translation generator. Let $R$ be the unital free associative binary algebra on $X_1,\ldots,X_{n-1}$ modulo all monomials with a repeated label. Define a linear functional $\ell$ to vanish on proper supports. On the monomial
$X_{i_1}\cdots X_{i_{n-1}}$ its value is the pairing value of the left-normed bracket with inputs $0,i_1,\ldots,i_{n-1}$. Set
\[
 J=\{f\in R\mid \ell(fg)=0\text{ for every }g\in R\},\qquad A=R/J.
\]
Let $K_n$ be the faithful image on the right module $A$ of the group generated by the units $1+X_i$. Put $H_n=A\rtimes K_n$, using the additive group of $A$, with right conjugation action. The marked generators are $1+J$ in $A$ and the units in $K_n$. All choices of ordinary pairs are equivalent by relabeling.

The construction gives four properties of the marked group.
\begin{itemize}
\item The group is finite. Each marked generator is an involution with abelian normal closure. Indeed, in the semidirect product before taking the module quotient, every conjugate of the actor $1+X_i$ differs from the identity by an affine matrix with entries in the square-zero ideal $(X_i)$. The corresponding assertion for the translation follows from the abelian base. The conjugates of the translation span $A$ because products of the units span $R$ over $\F$.
\item A group generated by $n$ abelian normal subgroups has class at most $n$. Each lower central term is a product of iterated commutators of the given normal subgroups. In a left-normed commutator each intermediate subgroup lies in every preceding entry. Repetition of an abelian entry therefore makes the commutator trivial. In $H_n$, a bracket using each mark once lies in the degree-$(n-1)$ component of the translation module $A$. Its coordinate under $\ell$ is the pairing value. Right multiplication gives this equality for brackets starting at the translation mark. Antisymmetry and the Jacobi identity extend it to all brackets in this degree. Left-normed brackets starting at a fixed letter span the multilinear Lie part.
\item If $\ell\ne0$, the center of $H_n$ is the one-dimensional subgroup of translations by the degree-$(n-1)$ component of $A$. Since $K_n$ acts faithfully on $A$, every central element is a translation. Testing against complementary supports shows that the right ideal $J$ is homogeneous with respect to exact support. In a nonzero class, choose a nonzero component of minimal support. Right multiplication by a suitable monomial on the complementary support sends this component to a nonzero class in top degree and all other components to zero. If the complementary support is nonempty, at least one actor moves the original class. The top-degree component modulo $J$ is one-dimensional and fixed by every actor.
\item Deleting any mark induces an endomorphism. Deletion of the translation is the projection onto the actors. Deletion of an actor sets the corresponding $X_i$ equal to zero. Both $J$ and the operator annihilator $\{p\mid\ell(RpR)=0\}$ are homogeneous by exact support. Thus the deletion descends to the module and the image of the actor group.
\end{itemize}

There is an epimorphism from $H_{n+2}$ onto $H_n$. To extend the pairing, pair the former partner of $0$ with a new mark $t$ and use another new mark $u$ as the distinguished partner of $0$. With $D=X_tX_u+X_uX_t$ and deletion $d$ of the new marks, we have
\[
 \ell_{n+2}(fD)=\ell_n(d f).
\]
Only monomials on the full set of old actor labels contribute. For a monomial $f$ on that support, assign colors $a,b$ to the original distinguished ends. Color symmetry gives the sum of the evaluated vectors as $\ell_n(f)[e_a,e_b]$. For $a=b$ the total binary sum of all colors is zero, so every evaluation is zero. The two new slots give the factor
$\sum_i [[e_1,e_i],[e_i,e_2]]=e_3$. The formula follows. Induction from $n=2$ then gives $\ell_n\ne0$ for every positive even $n$. Testing with arbitrary old left and right contexts shows that $d$ carries the larger right ideal into the smaller one, and likewise for the operator annihilators. The induced epimorphism deletes the two new marks. Nonvanishing of the pairing gives class exactly $n$. Deleting all marks but one gives $n$ independent maps to the two-element group, so the minimum number of generators is $n$.
\subsection{Shortening arbitrary operator tests}\label{li:shortening}
For a binary linear combination $P$ of group words on $r$ letters, write $P(g_1,\ldots,g_r)$ for the operator on $A$ obtained by substituting actor elements. Constant terms are allowed.
\begin{lemma}\label{li:bound}
If $P$ is nonzero on a tuple in some $K_n$, then it is nonzero on a tuple in $K_m$ for some even $m\le7r+4$.
\end{lemma}
\begin{proof}
Lift the inputs to words in the units of $R$. By the definition of the operator annihilator, $\ell(uP(g)v)=1$ for some $u,v\in R$. Since words in the units span $R$, we may take $u$ and $v$ to be such words. Conjugating all inputs by $u$ replaces the expression by $\ell(P(u g u^{-1})uv)$. Hence only one right context is needed.

Let $S=\F[t_1,\ldots,t_{n-1}]/(t_i^2)$. For each coloring $\chi$, define the homomorphism $E_\chi\colon R\to M_3(S)$ on generators by
\[
 E_\chi(X_i)=t_i M_{\chi(i)} .
\]
For $f\in R$, the value $\ell(f)$ is the sum, over all allowed colorings $\chi$, of the coefficient of $\prod_i t_i$ in entry $(1,3)$ of $E_\chi(f)$. It suffices to check this coefficient formula on monomials of $R$, before passing to the faithful actor action.

Write $F(G_1,\ldots,G_r,V)=(P(G_1,\ldots,G_r)V)_{13}$ as a regular function of $r+1$ invertible matrices. In the coloring test each argument is a product of factors $I+t_i M_{\chi(i)}$. To extract the coefficient, first assign an independent square-zero parameter to each occurrence of a primitive label across the $r+1$ argument lists. After identifying parameters of like labels, the desired coefficient is the sum over choices of one occurrence of each label, with all unchosen occurrences set to zero. Repeated uses of an argument inside $F$ retain the same parameters. A nonzero contraction therefore has a nonzero summand in which each primitive label is assigned to exactly one occurrence.

On functions of a matrix argument $G$ write $D_X f$ for the coefficient of $z$ in $f(G(I+zX))$, $z^2=0$. Sequential applications in the order of the list, evaluated at the identity, give the required coefficient. Operators in different arguments commute. Within one argument the operators are derivations and satisfy
\[
 [D_X,D_Y]=D_{XY+YX},\qquad D_X^2=D_{X^2}.
\]
Both sides are derivations in characteristic two and agree on the matrix entries, hence also on the localization by the determinant. Put $D_i=D_{M_i}$ and $E_i=D_i^2$. The $E_i$ are commuting idempotents, $E_3=E_1+E_2$, and
\[
 [D_i,D_j]=D_{i\oplus j},\quad D_0=0,\qquad
 [E_i,D_j]=\begin{cases}D_j&i\ne j,\\0&i=j.\end{cases}
\]

A test has an ordered list of derivative positions for each argument. A Kronecker delta connects the two occurrences of each summed color. The remaining position carries a fixed external index of color $2$. Introduce also the tensor $\epsilon_{ijk}$ equal to one for three distinct colors and zero otherwise. Exchanging adjacent derivative positions gives a correction with one fewer derivative by
$[D_i,D_j]=\sum_k\epsilon_{ijk}D_k$.

\certprog{2} in Section~\ref{li:checks} gives an identity with 230 summands on eight positions. A token lists disjoint pairs before the vertical bar and an ordering of all remaining positions after it. Each pair supplies a Kronecker delta and each remaining index supplies its $D$ in the stated order. For every assignment of colors to the eight positions the sum is zero. The numbers of summands with $0,1,2,3$ pairs are $81,72,47,30$, respectively. For each of the $3^8$ assignments, the stated operator relations reduce the sum to zero by expressing it in sorted squarefree products of $D_1,D_2,D_3,E_1,E_2$.

If a list has at least eight positions, apply the identity to eight consecutive ones. Reorder each of the 81 unpaired terms to the original order, recording a shorter correction for each interchange. Their leading sum is the original product, since 81 is odd. Every remaining term has fewer derivative factors. The context list admits a further reduction because $F$ is linear in $V$. Its derivatives at the identity are ordinary matrix products. In column notation, $M_i M_j=\delta_{ij}I+e_j e_i^{\rm T}$. Thus
\[
 M_i M_j M_k=\delta_{ij} M_k+
 \sum_t\epsilon_{ikt}M_t M_j+\epsilon_{ikj}I .
\]
Induction on the total number of positions leaves at most seven for each input and two for the context.

The resulting terms are contractions of Kronecker deltas and three-index tensors, with exactly one fixed external index. Any two three-index tensors can be removed by
\[
 \epsilon_{abc}\epsilon_{ijk}=
 \det(\delta_{pq})_{p=a,b,c\,;\ q=i,j,k}.
\]
This identity holds even when indices are joined to one another. Delta chains collapse, and a closed loop gives $3=1$ in $\F$. If one three-index tensor remains, its contribution vanishes when two of its indices are contracted with each other. In every other case, at least one index is connected to a derivative position, since only one external index is fixed. At that position use $\sum_k\epsilon_{ijk}D_k=D_iD_j+D_jD_i$, creating one extra position. This is also valid for the context matrices. The resulting contractions consist of ordinary pairs and a single distinguished position.

To realize a resulting summand in the original family, assign a distinct primitive mark to each derivative position and adjoin the translation mark of color $1$. A nonzero summand thus detects a nonzero operator in some $K_m$. Counting the translation gives $m\le7r+2+1+1$, and $m$ is even.
\end{proof}
\subsection{The fourth-power law and its multilinear test}\label{li:exponent}
\begin{lemma}\label{li:cube}
Every $a\in K_n$ satisfies $(a-1)^3=0$ on $A$.
\end{lemma}
\begin{proof}
Apply the reduction in Lemma~\ref{li:bound} to $P(a)=(a-1)^3$. After the possible extra position from the three-index tensor is taken into account, the argument list has at most eight positions, the context at most three, and their total is odd and at most nine. The finite family of contractions tested in \certprog{3} and described in Section~\ref{li:checks} contains every case in this range. To compute the coefficient for the argument with $b$ positions, assign positions to three nonempty subsequences, retain the order within each and concatenate them in succession. Sum their matrix products modulo two. This gives the coefficient because each of the three factors $a-1$ excludes the empty choice. Append the context matrices, read entry $(1,3)$ and sum according to the pairing. All such sums are zero. The computation includes extra left contexts and totals up to eleven, with 120063 contractions in all.
\end{proof}

Lemma~\ref{li:cube} implies $a^4=1$ and $1+a+a^2+a^3=0$. Thus $H_n$ has exponent dividing four by taking fourth powers in the semidirect product.

To determine the marked kernel from the generator deletions, let $n\ge2$, put $F=F_{\B\cap\Ncal_n}(n)$ and let $T_n$ be the intersection of the $n$ deletion kernels in $F$. It is the binary space spanned by all multilinear weight-$n$ commutators. On $\gamma_j/\gamma_{j+1}$ the operator $\prod_i(1-d_i)$, formed from the commuting deletions $d_i$, retains precisely the commutators using every letter. The operator fixes the class of any element in the intersection of the deletion kernels, and its image in each successive factor of degree $j<n$ is zero. The layer of degree $n$ is central and has exponent dividing two. In class two the fourth-power formula gives $[x,y]^6=1$, hence $[x,y]^2=1$, and graded bracketing gives exponent two in every degree at least two. For any deletion-stable normal subgroups $I,J_0$ of $F$, the intersection with $T_n$ satisfies
\[
 (IJ_0)\cap T_n=(I\cap T_n)(J_0\cap T_n).
\]
For $ab\in(IJ_0)\cap T_n$, take $a\in I$ and $b\in J_0$. For each deletion $d$, replace the two factors by $a\,d(a)^{-1}$ and $d(b)^{-1}b$. Their product remains $ab$ because $d(a)d(b)=1$. Both factors now lie in $\ker d$, and the commuting deletions preserve the conditions imposed at earlier steps.

Let $J_0$ be the kernel of the marked surjection $F\to H_n$. Then $J_0\cap T_n$ is the kernel of the pairing. Suppose that $I$ is deletion-stable and $I\cap T_n\le J_0$. If its image in $H_n$ were nontrivial, this normal subgroup would contain the unique nonidentity central translation $z$. Since $\ell\ne0$, a full-support bracket $t\in T_n$ has image $z$. The element $z$ also has a preimage in $I$, so $t\in(IJ_0)\cap T_n$. The factorization just proved then gives $t\in J_0$, contradicting its image $z$. Thus $I\le J_0$.

Interchanging the distinguished ends does not change the pairing, by simultaneously interchanging colors 1 and 2. The marked kernels for the two choices of distinguished translation therefore coincide, by the preceding argument in both directions. In the epimorphism $H_{n+2}\to H_n$ we can designate $u$ as the translation. All the surviving marks then belong to the actor complement, which maps onto $H_n$. Hence
\[
 \M=\bigvee_{n\ {\rm even}}\var(H_n)
    =\bigvee_{n\ {\rm even}}\var(K_n).
\]
\subsection{Admissible functionals}\label{li:sec:func}
To prove that $\M$ is insoluble, we construct a pairing detecting $\delta_s$ for each $s\ge1$. The distinguished pair detects $\delta_1$. Given a pairing detecting $\delta_s$, take two copies on disjoint leaves and connect one distinguished end from each by a new ordinary pair, making the other two ends distinguished. Summing at the joining node gives $\sum_i [[e_1,e_i],[e_i,e_2]]=e_3$, just as in Section~\ref{li:groups}. Hence the new pairing detects $\delta_{s+1}$.

For $\mathcal V\le\B$, call a binary functional on formal multilinear Lie brackets in $n$ inputs \emph{admissible} if it vanishes on all relations between their classes in
$\gamma_n F_{\mathcal V}(n)/\gamma_{n+1}F_{\mathcal V}(n)$. The admissible functionals form a permutation-invariant space. 
\begin{lemma}\label{li:admissible}
Let $n$ be positive and even. A pairing on $n$ labels induces an admissible functional for $\mathcal V$ if and only if $H_n\in\mathcal V$. Moreover, if the trees of a forest are disjoint and use each primitive position once, their substitution pulls an admissible functional on the primitive positions back to an admissible functional on the outputs.
\end{lemma}
\begin{proof}
For the forward implication, apply the marked-kernel argument with $I$ the law kernel of $\mathcal V\cap\Ncal_n$ in $F_{\B\cap\Ncal_n}(n)$, noting that $F_{\mathcal V\cap\Ncal_n}(n)=F_{\mathcal V}(n)/\gamma_{n+1}F_{\mathcal V}(n)$. The converse follows by evaluation.

For the substitution assertion, let the forest have $m$ output trees and $n$ primitive positions. A relation in degree $m$ expresses a fully supported product of $m$-input brackets, in $\mathcal V$, as a word in the ordinary lower central subgroup $\gamma_{m+1}$. Choose a lift of the latter word in $\gamma_{m+1}$ of the ordinary free group on the $m$ inputs. Successively replace this lift $v$ by $v\,d_i(v)^{-1}$. Each replacement stays in $\gamma_{m+1}$ and preserves its image in $F_{\mathcal V}(m)$, since the product it represents is trivial under each deletion. The final lift lies in every deletion kernel, because the deletions commute. Work modulo $\gamma_{n+1}$ of the ordinary free group. In each factor $\gamma_j/\gamma_{j+1}$, starting at $j=m+1$, the full-support projector expresses the current class as a sum of weight-$j$ brackets using all $m$ inputs. Remove a product of these brackets and continue with the residual word in $\gamma_{j+1}$, still in every deletion kernel. Each selected bracket repeats at least one input. If the substituted trees contain $n$ primitive positions altogether, its substituted weight is therefore at least $n+1$. The residual word in $\gamma_{n+1}$ remains in $\gamma_{n+1}$ under substitution. This proves that the substituted relation vanishes in degree $n$.
\end{proof}
\subsection{The balanced-tree permutation sum}\label{li:sec:swap}
\subsubsection{Multilinear retention}\label{li:retention}
For any set of $d\ge2$ labels, let $T_d$ denote the binary space defined in Section~\ref{li:exponent} on those labels. Each element is a sum of multilinear brackets modulo the relations in the top degree of the free group of $\B\cap\Ncal_d$. Substituting disjoint brackets in the labels defines linear maps from this space to the space in the resulting larger degree. The deletion proof in Section~\ref{li:sec:func} works unchanged with $\mathcal V=\B$, including substitutions of blocks of different sizes.

Fix a label $l$ and let $F_0$ be the free nilpotent group of class $d$ on the given labels. Let $I$ be the subgroup generated by the fourth powers in $F_0$. Let $J_0$ be the normal subgroup of $F_0$ generated by the relations requiring each generator to be an involution with abelian normal closure. Then
\[
 F_0/I\longrightarrow F_0/(IJ_0)
\]
is injective on $T_d$.

To prove injectivity, lift an element of the kernel on $T_d$ to a product $w$ of ordinary multilinear brackets. The element $w$ lies in every deletion kernel. The deletion-stable factorization argument of Section~\ref{li:exponent} applies already in $F_0$. Thus $w=ab$ with $a\in I$ and $b\in J_0$, both in every deletion kernel. By the same lower central argument as in Section~\ref{li:exponent}, $b$ is a product of multilinear commutators. It can be expressed using only the left-normed ones starting with $l$, by Jacobi and antisymmetry. Send each generator to $1+X_i$ in the binary free associative algebra on all labels modulo the monomials with repeated labels. The positive-degree ideal has $(d+1)$st power zero and each ideal generated by one label squares to zero. This map factors through $F_0$ and sends $J_0$ to the identity. Each of the indicated commutators has in degree $d$ precisely one monomial starting with $X_l$, with the remaining variables in the order of that commutator. Hence all the coefficients in the expression for $b$ are even. In $F_0/I$ the last lower central term has exponent dividing two. This proves $b\in I$, as required.

In $F_0/(IJ_0)$ the normal closure of $l$ is an elementary abelian group. Write $X_i$ for the right conjugation by the mark $i\ne l$ minus the identity on this module. Every monomial repeating an index vanishes. Indeed after using $X_i$ the value lies in the normal closure of $i$, is kept there by all intervening actions, and is centralized by $i$. For every word $h$ in the actor marks, its conjugation operator satisfies $(h-1)^3=0$ by the fourth-power law on products of $h$ with an element of the module. Thus to prove a relation on left-normed multilinear brackets starting at $l$ we may work in the squarefree associative algebra on the remaining indices, modulo the two-sided ideal generated by these cubic relations on group words in the $1+X_i$. The action on $l$ replaces each monomial by the corresponding left-normed bracket. The actor algebra therefore supplies a sufficient criterion for relations in $T_d$. The ideal is stable under deleting any actor label, since deleting a label from a cubic relation gives another such relation. Therefore we may take the component using all labels by the product of the linear deletion differences.

\subsubsection{Interchanging two positions}

For distinct labels $x,y$, let $\tau=(x\ y)$ and denote by $B_{xy}\le T_d$ the span of the brackets containing $[x,y]$ as a subtree. For $d\ge3$ this is the image of $T_{d-1}$ by substitution of $[x,y]$ for one letter.

\begin{lemma}\label{li:lem:remove}
If $d=3,4$, then $(1+\tau)T_d\subseteq B_{xy}$. If $d\ge5$ and $\rho=(p\ q)$ is a transposition of two other labels, then
\[
 (1+\tau)T_d\ \,\subseteq\ B_{xy}+(1+\tau)\ker(1+\rho).
\]
\end{lemma}

\begin{proof}
Choose $l$ other than $x,y$. Modulo $B_{xy}$, we may impose $XY=YX$ in the actor algebra, writing $X=X_x$, $Y=X_y$. Indeed, in the component using all labels the added ideal is spanned modulo the old relations by words with a factor $XY+YX$. Applied to $l$ these have $[x,y]$ as a subbracket by Jacobi. The projection to this component works because the new ideal is also stable under all label deletions.

Let $Z$ be a third actor difference and set $A=h-1$, where $h$ is a word in the remaining actors. In the quotient imposing $XY=YX$,
\[
 (XAY+YAX)Z=0,\qquad Z(XAY+YAX)=0.                   \tag{*}
\]
To prove these identities, write $\{U,V\}=UV+VU$ and let $Q(U,V,W)$ be the sum of the six ordered products. For $B,C$ two distinct actor differences, and $A$ as above on any actors other than $B,C$, put
\[
 D_A(T)=A^2T+ATA+TA^2,\quad P=BC+CB,\quad L_T=BTC+CTB.
\]
For arbitrary distinct actors $B,C$, we shall prove
\[
 D_A(BC)=Q(A,B,C),\qquad L_{A^2}=\{A^2,P\}.          \tag{**}
\]
To verify them, set $H=1+A$. The relation $(A+HB)^3=0$, multiplied on the left by $H^{-1}$, gives $D_A(B)=0$ since $A^3=0$ and terms repeating $B$ vanish. Likewise $D_A(C)=0$, so
\[
 L_{A^2}=AL_A+A^2P=L_AA+PA^2.
\]
Put $U=B+C+BC$. Expanding $H^{-1}(A+HU)^3=0$ gives
\[
 0=D_A(U)+AUHU+UHUA+UAHU
   =D_A(BC)+\{A,P+L_A\}+L_A+L_{A^2},
\]
since $UHUHU=0$. Consequently
\[
 D_A(BC)=Q(A,B,C)+\{A^2,P\}+L_{A^2}.
\]
This is symmetric in $B,C$, so $D_A(P)=0$. Replacing $A$ by $A^2=H^2-1$ in this last formula for $D_A(BC)$ gives
$E:=A^2BCA^2=\{A^2,P\}+L_{A^2}$. Thus $D_A(BC)=Q(A,B,C)+E$. Multiplication on the left by $A^2$ gives $E=A^2PA+A^2 L_A$. But
$A^2 L_A=A L_{A^2}=A(E+\{A^2,P\})=APA^2$.
Hence $E=A D_A(P)=0$, proving (**).

Now take $L=XAY+YAX$. By (**) and the formulas preceding it,
$AL=LA=XA^2Y+YA^2X=0$. Also $XZY+YZX=0$, since $Q(Z,X,Y)=D_Z(XY)=0$ by repetition of $Z$. For any ordering $T,B,C$ of $X,Y,Z$, apply (**) with $A$ replaced by $A+T+AT=H(1+T)-1$ and subtract the original instance. Terms quadratic in $T+AT$ vanish, and $Q(T,B,C)=0$. This gives
\[
 R(T,B,C):=Q(AT,B,C)+Q(A,T,BC)+Q(A,AT,BC)=0.
\]
Set $f(W)=XWY+YWX$, $S=f(AZ)$, $S'=f(ZA)$, $J=f(Z)=0$ and $K=f(A^2)=0$. Expanding the two instances of $R$ gives
\[
 0=R(X,Z,Y)+R(Y,Z,X)=AS+AZL+LZ+S+S'.
\]
After using $XY=YX$, the other terms in this expansion are $A^2J+AJA+JA+ZK+ZLA$. They all vanish.

Take $W=(1+Z)H-1=A+Z+ZA$. Repetition of $Z$ and $D_A(Z)=0$ give
\[
 W^2=A^2+AZ+ZA+A^2Z.
\]
By (**) with $W$ in place of $A$, we have $f(W^2)=0$. Hence $S+S'=f(A^2Z)$. Moving $A^2$ past $X,Y$ by $D_A(X)=D_A(Y)=0$ gives
$f(A^2Z)=AS+A^2J=AS$. The displayed sum of the two $R$ terms therefore gives $LZ=AZL$. Reversal of words preserves the algebra relations and sends a group word to a group word. Starting with the reversed $h$ and reversing the result gives $ZL=LZA$. It follows that $LZ=ALZA=0$, since $AL=0$, and then $ZL=0$.

By linearity, (*) also holds with an arbitrary intervening monomial on the remaining labels in place of $A$. Every nonempty such monomial is a sum of elements $h-1$, by expanding the factors $X_i=(1+X_i)+1$. The empty monomial is covered by $XY=YX$.

For $f\in T_d$ consider the class of $(1+\tau)f$ modulo $B_{xy}$. Left-normed brackets starting at $l$ span $T_d$. By (*) their classes after this operation vanish unless the actor list starts with one of $x,y$ and ends with the other. For $d=3$ the two actors are then adjacent, so these classes also vanish. For $d=4$ the full three-actor component of the cubic relation gives the sum over all six orders of the actors. The four orders in which $X,Y$ are adjacent cancel in pairs, proving the assertion.

The surviving brackets all give the same class, independently of the initial label $l$ and the order of the actors between $x$ and $y$. Since $\tau(1+\tau)=1+\tau$, we may place $x$ before $y$. Write the exceptional bracket as
\[
 [l,x,a_1,\ldots,a_m,y].
\]
Make $a_j$ the first letter by reversing its bracket with the preceding subtree $[l,x,a_1,\ldots,a_{j-1}]$ and expanding the adjoint of that subtree into associative monomials by Jacobi. Signs disappear in the binary layer. Of the resulting actor lists ending in $y$, only the one beginning in $x$ can contribute, now using $a_j$ as the designated initial mark in (*). Its initial segment is $x,l,a_1,\ldots,a_{j-1}$, the unique term beginning in $x$ of that subtree expansion. Thus one may move any $a_j$ to the front of the list $(l,a_1,\ldots,a_m)$ while preserving the order of its other entries. These moves generate all reorderings.

When $d\ge5$, take $z$ outside $x,y,p,q$. Form $f_0$ by summing three brackets
\[
 [x,c_1,c_2,c_3,\text{remaining labels},y],
\]
using one representative of each orbit of $\rho$ on the six orders of $p,q,z$, and the same order of all remaining labels. Each is exceptional upon interchanging the first two inputs of the initial bracket. Their number is odd, so $(1+\tau)f_0$ gives the common exceptional class. The six-term cubic relation gives $(1+\rho)f_0=0$ with $x$ as initial mark and the remaining suffix appended. Thus $f_0\in\ker(1+\rho)$ represents the possible exceptional class after applying $1+\tau$.
\end{proof}

\subsubsection{Symmetrization on the two root subtrees}

For $s\ge2$ write $n=2^s$. At each proper internal node of the perfect binary tree for $\delta_s$, take the involution interchanging the two child blocks in order. Apply the operators $1+\sigma$ from the bottom level to the top, omitting the root, to obtain $Y_s$. Equivalently, $Y_s$ is the sum in $\F S_n$ over the automorphisms that act independently on the two ordered root subtrees. Each element occurs once, by the recursive decomposition into independent automorphisms of the children followed by the choice of swapping them. In particular $Y_s$ is fixed by the group-algebra involution taking each permutation to its inverse.

\begin{lemma}\label{li:lem:line}
The image of $Y_s$ on $T_n$ is contained in $\F\delta_s$.
\end{lemma}
\begin{proof}
Apply the factors of $Y_s$ level by level, in the prescribed order. At each step use a multilinear polynomial in the current labels, each of which represents the perfect bracket on the leaves already combined at that label. Initially these labels are single leaves. For the current pair $(x,y)$ the corresponding block swap on the original leaves acts on this representation as $\tau$, because the two substituted brackets have identical shapes. It suffices to work modulo the kernel of the product of the remaining operators.

If there are at least five current labels, choose a disjoint pair $\rho$ as follows. If another pair at this level remains, choose it. If the current pair is last at its level, the level started with at least eight labels, because the number at the start is a power of two and the number before the last pair is half that number plus one. The next level then has at least two pairs, among which one does not involve the result of the current pair. Choose this latter pair. Its two children have already been combined, have equal shape and are current labels. In either case its block swap can be applied immediately after the current one, by commutation with the intervening swaps of its level, and commutes with the current swap.

By Lemma~\ref{li:lem:remove}, applying $1+\tau$ gives a sum of a polynomial factored through $[x,y]$ and an error annihilated by $1+\rho$. Disjoint substitution preserves the relations, and the product of the remaining operators annihilates the error. For three or four current labels factor directly using the same lemma. Each step thus replaces $x,y$ by one label representing their joined perfect bracket. Only two labels remain at the end, and their multilinear bracket space is spanned by their bracket. After substitution this is $\delta_s$.
\end{proof}

\subsection{From a derived word to a pairing}\label{li:sec:transfer}
Suppose that $\mathcal V\le\B$ and $\delta_s$ survives in degree $n=2^s$ of $F_{\mathcal V}(n)$, with $s\ge3$. Choose a functional $\eta$ admissible for $\mathcal V$ with $\eta(\delta_s)=1$. Choose a pairing functional $\eta_0$ detecting $\delta_s$ as in Section~\ref{li:sec:func}. Both are defined on $T_n$. By Lemma~\ref{li:lem:line},
\[
 \eta\circ Y_s=\eta_0\circ Y_s.
\]
The left-hand functional is admissible for $\mathcal V$. The equality therefore identifies it with the color calculation on the right, regardless of the admissibility of $\eta_0$ for $\mathcal V$ itself.

Represent $\eta_0$ by the indicator array of the allowed colorings. Each allowed coloring has total binary sum $3$. Evaluation on a bracket sums the indicators of its nonzero outputs. The group sum is invariant under inversion, so precomposition with $Y_s$ acts on this array by the same bottom-up permutation sum.
On two individual color indices the swap sum makes equal-index entries zero. For distinct indices the resulting entry is the sum of both ordered entries with their given bracket output. At the next level the two blocks have identical shapes, so the same rule applies to their root indices. Indeed, if $J_L$ sends $e_a\otimes e_b$ to $[e_a,e_b]$, then $1+\sigma=J_L^{\rm T}J_L$ on two slots. Swapping two expanded child arrays interchanges their parent indices because their expansion maps agree. The composite operator on either half is therefore $J_T^{\rm T}J_T$, where $J_T$ evaluates the whole half-tree. The two final indices of the resulting expansion count successful child colorings in the original array. Only $(1,2)$ and $(2,1)$ can occur, and their coefficients sum to $\eta_0(\delta_s)=1$. The two choices give the same test functional by global symmetry. Hence the functional obtained by summing over two perfect trees of height $s-1$ with respective output colors 1 and 2 is admissible.

\subsubsection{Contracting two trees}
Write
\[
 Z=\sum_{c=1}^3 e_c\otimes e_c,\qquad
 P(i,j)=e_i\otimes e_j+\mathbf{1}_{i=j}Z .
\]
A forest is an ordered list of disjoint bracket trees using all the primitive leaves once. Sum the tensor of its outputs over the successful colorings of two perfect trees of height $h$ with prescribed outputs $i,j$. We allow binary sums of forests.

\begin{lemma}\label{li:gain}
For $h\ge2$ put $q=2^{h-1}$, $p=q-1$. There are two sums of forests on the leaves of the two height-$h$ trees giving respectively
\[
 P(i,j)\otimes Z^{\otimes p},\qquad
 [e_i,e_j]\otimes Z^{\otimes q}
\]
for every pair of root colors $i,j$. In each forest of the first sum the second output tree has at least two leaves. In each forest of the second sum the first output tree has at least two leaves.
\end{lemma}
\begin{proof}
Denote the two forest sums by $P_h,Q_h$, respectively. For $h=2$, label the leaves of the first tree $0,1,2,3$ and of the second $4,5,6,7$ in order. Each string stands for the left-normed bracket on its entries, including a single leaf if its length is one. Define $P_2$ as the sum of the three forests
\[
 (54,30,72,61),\qquad (41,02,73,65),\qquad (71,30,4,265),
\]
and $Q_2$ as the sum of the four forests
\[
\begin{array}{ll}
 (51,74,20,3,6), &(25,0,471,3,6),\\
 (502,6,73,4,1), &(631,0,57,4,2).
\end{array}
\]
For roots $1,2$ the tuples of odd multiplicity for the two sums are $(1,2,c,c)$ and $(3,c,c,d,d)$, respectively, for all colors $c,d$. For roots $1,1$ they are $(b,b,c,c)$ for $b=2,3$ and all $c$ for the first sum, and none for the second sum. To check this, assign the two colors different from the color of each node to its children in either order. This gives $64$ choices for each root pair. Discard each tuple containing a zero, and cancel identical tuples in pairs. Simultaneous color permutations give all the other cases.

To pass to height $h+1$ write $(a,b)$ and $(c,d)$ for the ordered pairs of child colors of $i$ and $j$. Apply the induction hypothesis separately to the child subtrees with roots $a,c$ and to those with roots $b,d$. For a fixed choice of child colors the two leaf-coloring sums are independent. In both constructions keep the output trees for the $p+q$ existing copies of $Z$ unchanged, and place them last.

For $P_{h+1}$ use $Q_h$ on $a,c$ with leading output $t$, and $P_h$ on $b,d$ with leading outputs $w,z$. Make the new leading outputs $w,[t,z]$. For $Q_{h+1}$ use $P_h$ on $a,c$ with leading outputs $u,v$ and $Q_h$ on $b,d$ with leading output $t$. Its tree splits at its root as $t=[w,z]$. Form the three forests with respective leading outputs
\[
 (v,z,[u,w]),\qquad (v,u,[w,z]),\qquad (v,w,[z,u]).
\]
All leaves still occur once in each forest. The required nonsingleton trees at the new height are $[t,z]$ in the first construction and $v$ in the second.

To verify the second construction, let the same letters denote the vectors obtained by evaluation. For the usual dot product on $L$ we have
\[
 z\otimes[u,w]+u\otimes[w,z]+w\otimes[z,u]=(u\cdot[w,z])Z.
\]
On three distinct basis vectors both sides equal $Z$, and on a triple with a repeated vector both sides vanish. Hence the three leading tensors sum to $(u\cdot t)v\otimes Z$, which depends on the split tree only through its original output $t$. This multilinearity permits using the induction hypothesis for both child pairs.

Expand $P(b,d)=\sum w\otimes z$ and $P(a,c)=\sum u\otimes v$ in basis tensors. Over the four choices of child colors the two required local sums are
\begin{align*}
 \sum_{a,b,c,d}\sum_{w,z} w\otimes [[e_a,e_c],z]&=P(i,j),\\
 \sum_{a,b,c,d}\sum_{u,v}(u\cdot[e_b,e_d])v&=[e_i,e_j].
\end{align*}
For roots $1,2$ they give $e_1\otimes e_2$ and $e_3$, and for roots $1,1$ they give $e_2\otimes e_2+e_3\otimes e_3$ and zero. Color symmetry gives the remaining cases. The two constructions therefore yield $p+q$ and $p+q+1$ ordinary pairs, respectively. The base case uses the 64 child assignments at height two. Each local sum in the induction step uses four choices of child colors.
\end{proof}

Apply Lemma~\ref{li:gain} with $h=s-1$. Substitute the outputs of each forest for the inputs of a test bracket and add the resulting functionals. By Section~\ref{li:sec:func} they are admissible. Since $P(1,2)=e_1\otimes e_2$, the sum is a single pairing on $2^{s-1}$ inputs. The marked-kernel argument proves
\begin{equation}\label{li:eq:survival}
 \delta_s\ne0\text{ in degree }2^s\quad\Longrightarrow\quad
 H_{2^{s-1}}\in\mathcal V.
\end{equation}

\subsection{Leastness and a rank-two identity}\label{li:leastsection}
\begin{theorem}\label{li:least}
For each positive even integer $n$, the group $H_n$ has exponent dividing four. Let $\M=\bigvee_{n\text{ even}}\var(H_n)$. A subvariety $\mathcal V\le\B$ has unbounded derived length if and only if it contains $\M$.
\end{theorem}
\begin{proof}
The exponent assertion follows from Lemma~\ref{li:cube} and the ensuing fourth-power calculation in $H_n$. Section~\ref{li:sec:func} shows that every derived word has a nonzero value in $\M$. For the converse, Wright's class bound for $r$-generator groups of exponent four gives $\gamma_{3r}F_{\B}(r)=1$~\cite[Theorem~3]{WRIGHT}. Fix $s\ge3$ and set $n=2^s$. If $\delta_s$ vanishes in degree $n$ of $F_{\mathcal V}(n)$, then all its values in $G\in\mathcal V$ belong to $\gamma_{n+1}(G)$. Those values generate $G^{(s)}$. Applying the same inclusion in the successive derived subgroups and using $\gamma_b(\gamma_a(G))\le\gamma_{ab}(G)$ gives $G^{(st)}\le\gamma_{(n+1)^t}(G)$. Choose $t$ with $(1+1/n)^t\ge3$. Wright's bound makes this lower central term trivial in $F_{\mathcal V}(n^t)$. Since $\delta_{st}$ uses $2^{st}=n^t$ inputs, it is an identity of $\mathcal V$. By contraposition, if $\mathcal V$ is insoluble, $\delta_s$ survives in degree $2^s$ for every $s\ge3$. Implication~\eqref{li:eq:survival} then gives $H_{2^{s-1}}\in\mathcal V$ for every such $s$. Since $H_{k+2}$ maps onto $H_k$, this gives $\M\le\mathcal V$.
\end{proof}
For the square substitutions used below, write $G^2$ for the subgroup generated by all squares in $G$. We shall use the identity
\begin{equation}\label{li:eq:r2}
 [x^2,(x^2)^y]=[y,x,x,x,x]
\end{equation}
in groups of exponent dividing four, with $a^b=b^{-1}ab$. To prove it, recall that in every such group all lower central factors in degrees at least two have exponent dividing two, by the class-two fourth-power formula and graded bracketing. For any $u,v$ one has $[u,v]^2\in\gamma_4\langle u,v\rangle$. Indeed, with $c=[v,u]$, collection modulo $\gamma_4$ gives
\[
 (uv)^4=u^4v^4c^6[c,u]^4[c,v]^{14}.
\]
In passing from $(uv)^j$ to $(uv)^{j+1}$, collection increases the exponents of $c,[c,u],[c,v]$ by $j,\binom j2,j^2$, respectively. The last two factors in the displayed formula are trivial.

In $G=\langle x,y\rangle$ the class is at most five~\cite[Theorem~3]{WRIGHT}. The abelian subgroup $\gamma_4(G)$ has exponent dividing two. Its generators $[u,v]$ with $u\in\gamma_3(G)$ have square in $\gamma_4\langle u,v\rangle\le\gamma_6(G)$, since all the nontrivial generating brackets involve $u$. Put $q=[x,y]$ and $t=q^x q$. Then $(x^2)^y=x^2t$ and $t\equiv[q,x]\pmod{\gamma_4(G)}$. Thus
\[
 [x^2,(x^2)^y]=[x^2,t]=[x,t]^x[x,t]=[[x,t],x],
\]
because $[x,t]\in\gamma_4(G)$. Computing this last bracket in the binary fifth layer gives the right side of~\eqref{li:eq:r2}.

In a fourth Engel group in $\B$, each square has order dividing two and, by~\eqref{li:eq:r2}, commutes with all its conjugates. Its conjugates therefore commute pairwise, so its normal closure is elementary abelian.
\subsection{A six-degree certificate for the four-generator upper bound}
\label{lr:section}

Let $B_4=F_{\B}(4)$. Alford, Havas and Newman obtained \(\lvert B_4\rvert=2^{422}\)
\cite{AHN75}. The ten successive ranks are also tabulated by
Vaughan-Lee \cite[p.~130]{VL85}. Havas and Newman describe the nilpotent-quotient computation in~\cite[Section~3.1]{HN80}.
Throughout this calculation, put $P_1G=G$ and $P_{i+1}G=(P_iG)^2[P_iG,G]$.
Tuffley indexes the same series from zero \cite[Section~1, equations~(1)--(4), and Section~4, Table~2]{TUFFLEY}.
In our indexing, $P_{11}B_4=1$ and the dimensions of $P_iB_4/P_{i+1}B_4$ for $1\le i\le10$ are
\[
 4,10,20,55,99,84,80,40,20,10.
\]
Their sum is $422$.

Let $A$ be the free unital associative algebra on $X_0,\ldots,X_3$ over
$\F$, truncated after degree six, and let $A_{\ge d}$ be the subspace
spanned by words of length at least $d$. Put $g_i=1+X_i$. Form the
two-sided ideal $J$ generated by $(w-1)^4$ for all positive words $w$
of length at most six in the $g_i$.

\begin{lemma}\label{lr:norm}
The group generated by the images of the $g_i$ in $(A/J)^\times$
has exponent dividing four.
\end{lemma}

\begin{proof}
Pass to the quotient of $A^{\otimes4}$ by terms of total degree greater than six, and set $h_i=g_i^{\otimes4}-1$. Each $h_i$ has positive total degree.
Any product of the $g_i^{\otimes4}=1+h_i$ is a linear combination of
products of at most six $h_i$. Expanding these latter products expresses it
as a linear combination of $u^{\otimes4}$ with $u$ of length at most six
in the $g_i$, the empty word included. The linear map on this tensor space
given on simple tensors by
\[
 a\otimes b\otimes c\otimes d\longmapsto
 abcd-\epsilon(a)\epsilon(b)\epsilon(c)\epsilon(d)1,
\]
where $\epsilon$ extracts the constant term, vanishes on all terms of total degree greater than six.
It takes $u^{\otimes4}$ to $u^4-1=(u-1)^4$. Thus $(w-1)^4\in J$ for
every positive word. Inverses are represented by positive words since
each $g_i^4=1$ in the quotient.
\end{proof}

Let $K$ be the group generated by the images $\bar g_i$ of the four units in $(A/J)^\times$, and put
\[
 q(y,x,z)=[y,x,x,x,z]\,[y,x,x,y,z,x].
\]

\begin{lemma}\label{lr:bound}
Suppose $\mathcal U\le\B$ satisfies the fourth Engel law $[y,x,x,x,x]=1$.
If $q=1$ in every quotient of $K$ that belongs to $\mathcal U$, then
$|F_{\mathcal U}(4)|\le 2^{383}$.
In particular, it suffices that $q(y,x,z)\in P_7G$ for all $x,y,z\in G$ and all $G\in\mathcal U$.
\end{lemma}

\begin{proof}
Write $I_i=(A_{\ge i}+J)/J$. For $u\in1+I_i$ and $v\in1+I_j$,
\[
 [u,v]-1=u^{-1}v^{-1}(uv-vu)\in I_{i+j}.
\]
Also $(1+a)^2=1+a^2\in1+I_{2i}$ for $a\in I_i$. Since $K\le1+I_1$, induction gives $P_iK\le1+I_i$ for $i\ge1$. Thus $P_7K=1$.
A surjection carries each term of the lower exponent-two central series onto the corresponding term of its image. This proves the stated sufficient condition.

By Lemma~\ref{lr:norm}, the assignment of the four free generators to the $\bar g_i$ gives an epimorphism $\pi:B_4\to K$. Set
\[
 N=\ker(B_4\to F_{\mathcal U}(4)),\qquad L=\pi(N).
\]
The composite $B_4\to K/L$ factors through $F_{\mathcal U}(4)$, so $K/L\in\mathcal U$. Both the Engel word and $q$ therefore vanish in $K/L$. All their values in $K$, and the commutators of those values with generators, belong to $L$.

For each variable of the two words, take the $16$ products of subsets of the $\bar g_i$ in increasing index order, including the empty product. All sampled word values and their commutators with generators lie in $1+I_5$. Here multiplication corresponds to addition in $I_5$, since $I_5^2=0$. The differences from $1$ of the sampled Engel values and the selected commutators span a binary space of dimension $20$. Including the values of $q$ and the selected commutators gives dimension $39$ by \certprog{1}. Their products therefore give at least $2^{39}$ elements of $L$. It follows that
\[
 |N|\ge |L|\ge 2^{39},\qquad |F_{\mathcal U}(4)|=|B_4|/|N|\le 2^{422-39}=2^{383}.
\]

To compute the ranks, index the words of degree $d$ by their $d$ base-four digits. Concatenation of words
of indices $i,j$ of lengths $d,e$ has index $4^e i+j$. Start with an echelon basis of the truncated fourth powers. Multiply every new basis row on both sides, separately, by each of the four letters, adjoining each independent product. The resulting span contains the generators of $J$ and is closed under left and right multiplication by the letters, so it equals $J$. Reduction against this basis gives coordinates in $A/J$. \certprog{1} carries out this elimination. It gives ideal rank
$1526$ and the two sampled ranks above. The order estimate uses only the lower bound furnished by the second rank.
\end{proof}

\subsection{Comparison of four-generator free groups}\label{li:sec:four}
For $r\geq1$, $\M[r]$ is the subvariety of $\B$ defined by all laws of $\M$ on at most $r$ variables.
\begin{theorem}\label{li:four}
Let $\mathcal Z=\var(H_{12})$. The natural maps
\[
 F_{\D}(4)\longrightarrow F_{\M}(4)\longrightarrow F_{\mathcal Z}(4)
\]
are isomorphisms of finite groups of order $2^{383}$, and $\M[3]=\M[4]=\D$.
\end{theorem}
\begin{proof}
Write $P_i=P_iG$ as in the preceding subsection. For a group $G$ of exponent dividing four, $P_2=G^2$ since $G/G^2$ is abelian. In $G/\gamma_3(G)$, commutators have order dividing two by the class-two fourth-power formula. Thus the squares are central there and generate a subgroup of exponent dividing two. It follows that $P_3=P_2^2[P_2,G]\le\gamma_3(G)$. The reverse inclusion holds because $\gamma_2(G)\le P_2$. If $P_j=\gamma_j(G)$ for $j\ge3$, then $P_{j+1}=\gamma_j(G)^2\gamma_{j+1}(G)=\gamma_{j+1}(G)$, since the ordinary lower central factors from degree two onward have exponent dividing two. This proves the equality in every degree $j\ge3$.

By Section~\ref{li:exponent}, to prove $\M\le\mathcal D$ it suffices to evaluate the two defining words on triples of actors. Let $A_0$ be the unital operator algebra generated by such a triple, and let $X,Y,Z$ be their differences from the identity. Every product of ten such differences is zero. Indeed the group generated by the three units acting on the additive regular module $A_0$ and by translation by $1$ has exponent dividing four by Lemma~\ref{li:cube}. This four-generator exponent-four group is a quotient of $F_{\B}(4)$, hence has class at most ten. A product of ten differences is the value of an eleven-entry bracket starting at that translation. Truncate the free binary algebra on $X,Y,Z$ above degree nine and factor by the two-sided ideal generated by $(h-1)^3$ for positive words $h$ of lengths one to five in the three units. Binary elimination gives dimension $133$ and zero remainder for both defining words minus one. In computing these polynomials, replace inverses by cubes, which is valid in the target groups. \certprog{4} verifies these ideal memberships by the elimination described in Section~\ref{li:checks}. Hence both laws hold in $\M$, giving $\M\le\mathcal D$.

For the upper bound, let $G\in\D$. In its defining law $\lambda=1$, the first two factors form $q$. The third belongs to $\gamma_7(G)\le P_7G$. In the last factor $[z^2,x,y^2,x,x]$, the two squares belong to $P_2G$.
Since $[P_iG,P_jG]\le P_{i+j}G$, this factor belongs to $P_7G$ as well. Hence $q(y,x,z)\in P_7G$ on every triple in $G$. The fourth Engel law holds in $\D$ by definition, so Lemma~\ref{lr:bound} yields $|F_{\D}(4)|\le2^{383}$.

For the lower bound, use the 375 simple commutators of \certprog{5}, ordered by nondecreasing weight as in Section~\ref{li:checks}. Their digits denote the four generators indexed by $0,1,2,3$. We show that all $2^{375}$ ordered products, with each word either omitted or used once, are distinct in $F_{\mathcal Z}(4)$.

Each row of the test matrix comes from an even $m\le14$. Use the distinguished ends $0,1$ and ordinary pairs $2,3$ through $m-2,m-1$. Partition the actor marks into four ordered lists and one ordered right context. Substitute into the four generators the products of their listed units, allowing empty products. For a word $w$ take
\[
 \ell_m\big((w(g_0,g_1,g_2,g_3)-1) X_{c_1}\cdots X_{c_t}\big),
\]
where $c_1,\ldots,c_t$ is the context. The defining annihilator ensures that the row depends only on the word function induced on $H_m$.

Let $a$ be the total number of marks in the four input lists. If $k\le a<2k$, the test is additive on $\gamma_k$. Indeed the augmentation filtration gives degree at least $k$ in the input marks for each word difference from this subgroup. A product of two differences vanishes by repetition. Terms of degree greater than $a$ vanish for the same reason.

Use the $27$ list patterns specified in \certprog{5}, with all $24$ orders of the input lists. At each weight $k$ keep the rows with $k\le a<2k$. The ranks on columns of weights at least $k$ and strictly greater than $k$ are as follows.
\begin{center}
\begin{tabular}{c|rrrrrrrrr}
$k$ &2&3&4&5&6&7&8&9&10\\\hline
At least $k$ &26&62&204&191&168&150&70&30&10\\
Above $k$ &20&42&149&127&88&70&30&10&0\\
Difference &6&20&55&64&80&80&40&20&10
\end{tabular}
\end{center}
The differences equal the respective numbers of weight-$k$ words. The calculation sums the paired-color selectors after reducing the derivative lists as in Section~\ref{li:shortening}. It expands the actual group words on five square-zero parameters per argument, one for each of the three off-diagonal directions and two diagonal directions. These coefficients supply all ordered derivative values. To extract the value of an ordered derivative monomial, substitute the corresponding ordered product of first-order units into the group word and take the coefficient of the product of their parameters. Inversion reverses the order of the unit factors.

For the twenty patterns with $m\le12$, these tests factor through $F_{\mathcal Z}(4)$ by the quotient chain. It remains to transfer the seven patterns with $m=14$ to $H_{12}$. Each has $a=12$ and context $X_{13}$, and hence occurs only for $2k>12$. Replace mark 12, the mate of 13, in its list by the distinguished translation of $H_{12}$. Keep actors 1 through 11 unchanged.

Work first on the regular module of the squarefree actor ring before taking its quotient. Write group elements in actor-then-translation order, so $(g,p)(h,q)=(gh,ph+q)$. Fix the colors of the retained marks and abbreviate the coloring map by $E$. For a row $v$ put $M(v)=\sum_i v_i M_i$. For $G=I+tM_i$ with $t^2=0$ we have $G^{-1}M(v)G=M(vG)$ by the bracket of the matrices. This holds also for products and inverses. Thus, for each color $c$ and a fresh parameter $\tau$ with $\tau^2=0$,
\[
 (g,p)\longmapsto E(g)\big(I+\tau M(e_c^{\rm T}E(p))\big)
\]
is a homomorphism. It takes the translation by 1 to $I+\tau M_c$.

If $(g,p)$ is the modified word value, its displayed image $W$ is the original matrix value with $\tau=t_{12}$ and color $c$ for marks $12,13$. Both $W-I$ and $E(g)-I$ have parameter degree at least $k$ for a word in $\gamma_k$. The same bound holds for $E(g)^{-1}W-I$. Its product with $E(g)-I$ vanishes because the two differences involve only twelve parameters. The part of $W-I$ containing $\tau$ is therefore $\tau M(e_c^{\rm T}E(p))$. Multiply this by the context $t_{13}M_c$ and read entry $(1,3)$. For $c=3$, the third column of the context matrix is zero. For $c=2$ the entry uses a diagonal zero of $M(e_c^{\rm T}E(p))$. For $c=1$ the result is $\tau t_{13}E(p)_{13}$. Extracting the remaining coefficient and summing the other pair colors now gives $\ell_{12}(p)$. This is well defined on the translation part modulo $J$. Thus all retained rows factor through $F_{\mathcal Z}(4)$ on $\gamma_k$.

Suppose that two distinct ordered products have the same value. Cancel their common prefix at weights below the first weight $k$ where their choices differ. Applying the additive tests at $k$ gives a nontrivial relation among the weight-$k$ columns modulo the higher columns, contrary to the rank difference in the table. Since $H_{12}$ is nonabelian it contains an element of order four. Thus $C_4$ belongs to $\mathcal Z$, and the abelianization of $F_{\mathcal Z}(4)$ is $C_4^4$, of order $2^8$. Combining this quotient with the $2^{375}$ elements in the commutator subgroup gives the lower bound $2^{383}$.

The natural isomorphisms identify the respective free generators. Thus $\M$ and $\D$ satisfy the same laws in at most four variables. Since $\D$ is defined inside $\B$ by laws in at most three variables, the definitions give \(\D\le\M[4]\le\M[3]\le\D\).
\end{proof}

\subsection{Certificates for the pairing construction and rank four}\label{li:checks}

\paragraph{The eight-position identity.} Each token has two parts separated by a bar. To its left, consecutive pairs of digits specify the paired positions. To its right, the digits give the order of the remaining derivatives. The five derivative directions are indexed in the order $D_1$, $D_2$, $D_3$, $E_1$, $E_2$. \certprog{2} gives the 230 terms in this notation and checks their sum on all $3^8=6561$ color assignments.
\paragraph{Cubic contractions.} For each $N\in\{1,3,5,7,9,11\}$, take all $0\le l,r\le3$ with $b=N-l-r\in[0,8]$. Designate one position to have color $2$ and take a perfect matching on the others. For every assignment of colors to the matching pairs, form the product in the left and right contexts, and assign the $b$ middle positions to three ordered nonempty subsequences in all surjective ways. Concatenate them preserving the order inside each subsequence. Sum entry $(1,3)$ of these products over both kinds of assignments in $\F$. The numbers of contractions for the six successive values of $N$ are $3,30,225,1680,14175,103950$. Every contraction has value zero. \certprog{3} checks those parities by the following recurrence. For a fixed coloring, define $A(S)$ as the ordered product of $M_{c_j}$ for middle positions in $S$, with $A(\varnothing)=0$ here to remove the unit. The cubic coefficient is $\sum A(S)A(T)A(U)$ summed over ordered partitions of the middle positions into three sets. The sum depends only on the middle color sequence, so one value suffices for each such sequence. Section~\ref{li:shortening} reduces every finite tuple to this domain.

\paragraph{Ternary operator algebra.} Number the words on three letters by increasing length and lexicographic order within a length, starting at index zero for the empty word. In the binary vector space on words of length at most nine use concatenation truncated at length nine. For every word $g$ of length one through five in $1+X,1+Y,1+Z$, take the row $(g-1)^3$. Construct an echelon basis over $\F$. For each new independent row $v$, reduce the six rows $vX,vY,vZ,Xv,Yv,Zv$ against the current basis and adjoin the independent remainders. Each adjunction increases the dimension, so this process terminates. The final span is the two-sided ideal generated by the initial rows. In the quotient, evaluate the two defining words using cubes for inverses in each commutator. The quotient has dimension $133$, and both word values have normal form $1$. \certprog{4} implements this elimination.

\paragraph{The rank-four lower estimate.} \certprog{5} gives the 375 digit strings specifying the successive left-normed commutators and constructs the 27 patterns in all 24 orders of the four inputs. At each weight $k$, subtract the rank on columns of weight greater than $k$ from the rank on columns of weight at least $k$. Each of the four input matrices has five commuting square-zero parameters, one for each derivative direction in the order given above. Reversing the elementary unit factors in a product computes the inverse exactly. Tensor coefficients are extracted by masks for those 20 parameters. \certprog{5} constructs the rows of the table directly from the group words and the paired matrix entries.

\section{Changes of a marked argument and multilinear retention}\label{mk:section}

Write \(E(y,x)=[y,x,x,x,x]\). In \(\lambda(y,x,z)\), the arguments occur in the order used to define \(\D\).

\begin{theorem}[Changes in an elementary abelian normal subgroup]\label{mk:inc}
Let \(G\) have exponent dividing four and let \(A\lhd G\) be elementary abelian. For all \(x,y,z\in G\) and \(a\in A\),
\[
 \lambda(y,x,za)=\lambda(y,x,z),\qquad E(ya,x)=E(y,x).
\]
\end{theorem}
\begin{proof}
Use right conjugation \(b\rho(g)=g^{-1}bg\) on the additive space \(A\).
When an argument is multiplied on the right by \(a\), denote the old and new word values by \(w\) and \(w'\), respectively. They have the same image in \(G/A\), so \(\Delta(w)=w^{-1}w'\) belongs to \(A\).
Normality and commutativity in \(A\) give
\[
 \Delta(uv)=\Delta(u)\rho(v)+\Delta(v),\qquad
 \Delta(u^{-1})=\Delta(u)\rho(u)^{-1}.
\]
Write \(X_1=\rho(x)-1, X_2=\rho(y)-1, X_3=\rho(z)-1\).
From \((gb)^4=g^4=1\) for all \(b\in A\) we obtain
\(1+\rho(g)+\rho(g)^2+\rho(g)^3=0\) on \(A\). In particular, the norm vanishes on all 363 positive words of lengths one through five in the three units. Every operator monomial of length eleven also annihilates \(A\), since its value on \(b\in A\) is a twelve-entry commutator in \(\langle b,x,y,z\rangle\). Wright's bound gives
\(\gamma_{3r} B(r,4)=1\) for the ordinary free exponent-four group on
\(r\) generators \cite[Theorem~3]{WRIGHT}. This subgroup is a quotient of \(B(4,4)\), so the class bound applies even when \(G\) is infinite. It therefore suffices to retain terms through degree ten.

Let \(R=\F\langle X_1,X_2,X_3\rangle\) be unital, let \(J\) be
its augmentation ideal, and let \(K\) be the two-sided ideal generated
by \(1+h+h^2+h^3\) for the 363 words \(h\) above, now interpreted in
the formal units \(1+X_j\) modulo nilpotence. Set
\(S_t=R/(K+J^{t+1})\). \certprog{6} computes \(S_{10}\) and the two word derivatives in its right regular representation. We justify its construction of the successive quotients.

Suppose a basis of \(S_t\) and the matrices of right multiplication by \(X_j\) are known. Set \(V=\F\oplus\bigoplus_{j=1}^3 S_t X_j\), where the
three labeled summands are formal vector-space copies. Split each
nonconstant word immediately before its last letter to map \(R\)
linearly onto \(V\). Its kernel is \(J^{t+2}+\sum_j KX_j\).
The kernel of the resulting surjection \(V\to S_{t+1}\) is spanned
by the images of the products \(p(1+h+h^2+h^3)\), for \(p\) running
through lifts of a basis of \(S_t\). Indeed every multiple with
nonempty right context already has prefix in \(K\). Each relator
has zero constant term, so changing the prefix \(p\) by an element
of \(K+J^{t+1}\) has zero image after last-letter splitting.
The projection \(P:V\to S_t\) evaluates these formal summands using
the old right-multiplication matrices. For a partial word with
vector \(v\in V\), multiplying on the right by \(1+X_j\) adds
\(P(v)\) in the \(j\)-th block and updates \(P(v)\) by the old unit
action. In \(p+ph+ph^2+ph^3\) the initial vector occurs four times;
the increments from the first and third copies of \(h\) survive.
These are the rows used in Gaussian elimination. The induced action
of \(X_j\) on a surviving basis vector \(v\) is the reduced class
of \(P(v) X_j\). This proves the induction, starting with \(S_0=\F\).

To obtain the coefficient \(D(w)\) in \(\Delta(w)=aD(w)\), read the letters of the word, with their signs, from left to right.
With \(u=1+X_j\) and \(e=1\) for the changed name and zero otherwise,
a positive letter sends \(D\) to \(Du+e\) and a negative letter to
\((D+e)u^3\). The norm relator at a single letter gives \(u^4=1\).
The calculation in \certprog{6} gives dimensions
\(1,4,13,33,64,97,121,130,133,133,133\) for \(t=0,\ldots,10\)
and zero for both derivatives. The first binary coordinate, indexed by zero, represents the unit.
Every allowed operator action factors through \(S_{10}\), proving the
two stated identities.
\end{proof}

\paragraph{Certificate for the two derivatives.}\label{mk:calc}
\certprog{6} constructs the successive quotients from the cubic norms of
all 363 positive words of lengths one through five. It reduces each of the
two word derivatives to zero in the final quotient.

\begin{proposition}[Marked generators in groups of exponent dividing four]\label{mk:var}
The inclusions \(\M\leq\T\leq\D\leq\B\) hold.
\end{proposition}
\begin{proof}
In a group of exponent dividing four generated by marks, write an element as a finite product
of marks. Their normal closures are elementary abelian, since
conjugates have order two and commute. Apply the first identity of Theorem~\ref{mk:inc} successively to the factors of \(z\), starting from \(z=1\), and the second to the factors of \(y\), starting from \(y=1\). Each word retains its initial value, the identity.
This proves \(\T\leq\D\). For \(\M\leq\T\), consider the marked generators of \(H_s\). Its translation generator belongs to the elementary abelian normal translation subgroup. Before passage
to the right-module quotient, realize the semidirect product of the
additive squarefree algebra \(R_0\) with its actor units as the
affine matrices \(\left(\begin{smallmatrix}1&a\\0&g\end{smallmatrix}\right)\),
where \(a\in R_0\) and \(g\) is an actor unit. The ideal of matrices
over \((X_i)\) is square-zero since every monomial with repeated
\(i\) vanishes. The actor \(1+X_i\) and all its conjugates therefore
belong to the elementary abelian group given by adding that matrix
ideal to the identity. These assertions pass to the image defining
\(H_s\). Translation by \(1\) and its conjugates generate the
translation module because products of the actor units span \(R_0\).
Together with the exponent bound for the pairing groups, this shows
\(H_s\in\T\) for all even \(s\). Taking their join proves
\(\M\leq\T\). The last inclusion is by definition.
\end{proof}

\begin{theorem}[Retention of the multilinear layer]\label{mk:ret}
Let \(n\ge2\). In the rank-\(n\) free exponent-four group of class at most \(n\), the quotient imposing the mark relations on its free generators restricts to an injection on the intersection \(T_n\) of the generator-deletion kernels. Moreover, for \(\mathcal V\leq\B\), the maps \(T_n\to T_n(\mathcal V)\) are isomorphisms for every \(n\ge2\) if and only if \(\T\leq\mathcal V\). Here \(T_n(\mathcal V)\) is the span in
\(\gr_n F_{\mathcal V}(n)\) of the brackets using every input once.
\end{theorem}
\begin{proof}
In any relatively free nilpotent group of class at most \(n\) on
these names, an element in all the deletion kernels belongs to the top layer. To see this, proceed through the lower central factors in increasing order. In weight \(k<n\), the commuting deletions on the abelian factor give the projector
\(\prod_i(1-d_i)\), which fixes the class of the element. It sends each spanning bracket of length \(k\) to zero, since every such bracket omits a label. The same projector in weight \(n\) retains precisely the
multilinear span.

Let \(U\) be the free nilpotent group of class \(n\) on the \(n\)
letters without any exponent relations. Let \(I\) be the normal
subgroup generated by fourth powers, and \(J_0\) the normal
subgroup imposing involutions and commutation of conjugates of each
fixed generator. Both subgroups are deletion-stable.
An element of \(T_n\) has a lift \(w\in U\) which is a product of
multilinear brackets. If its image in \(U/(I J_0)\) is trivial, write
\(w=i j\) with \(i\in I,j\in J_0\). For each deletion \(d\),
replace the factors by \(i\,d(i)^{-1}\) and \(d(j)^{-1}j\).
The product is still \(w\) since \(d(i)d(j)=1\). Both factors now lie in \(\ker d\) and in the kernels of all previously treated deletions. It remains to show that the resulting fully supported factor in \(J_0\), which lies in the multilinear layer of \(U\), belongs to \(I\).

In this integral Lie layer every multilinear tree is an integral
linear combination of left-normed brackets starting at a fixed
input \(l\). By antisymmetry, put the subtree containing \(l\) first. Expand the other subtree using
\([u,[v,w]]=[[u,v],w]-[[u,w],v]\), repeating until all actors are
individual letters. Map the generators of \(U\) to \(1+X_i\) in
the binary algebra in which every monomial with a repeated index is zero. Its
augmentation ideal has power \(n+1\) zero, so the map is defined.
Every mark relator vanishes, since \((X_i)^2=0\) here for the
two-sided ideal \((X_i)\). For a bracket of weight \(n\), its associative Lie expansion gives the degree-\(n\) term, and every term of higher degree vanishes.
In each comb starting at \(l\) the unique term beginning with
\(X_l\) lists all actors in the order of the comb. Different combs
have different such terms. Hence all integral coefficients of the
fully supported \(J_0\) factor are even. The top layer of \(U/I\)
has exponent at most two. In fact a weight-\(n\) comb has the form
\([u,v]\) with \(u\in\gamma_{n-1}\), so \([u,v]\) is central;
the fourth power formula in \(\langle u,v\rangle\) gives
\([u,v]^6=1\), and exponent four gives \([u,v]^2=1\).
The fully supported factor in \(J_0\) therefore belongs to \(I\), proving injectivity on \(T_n\).

The group \(P=U/(I J_0)\) belongs to \(\T\). If \(\T\leq\mathcal V\), evaluation on the marked generators of \(P\) gives injectivity of \(T_n\to T_n(\mathcal V)\). The multilinear brackets span the target, which gives surjectivity. Conversely suppose all these maps
are injective. The dihedral group of order eight has a nonzero
weight-two bracket, so \(T_2\ne0\), \(\mathcal V\) is nontrivial,
and \(C_2\in\mathcal V\). We prove by induction on \(n\) that any
group of exponent dividing four generated by \(n\) marks belongs to
\(\mathcal V\). This proves the case \(n=1\). For the induction step, a group generated by \(n\) marks has class at most \(n\). In an iterated
commutator of normal closures, the intermediate subgroup is contained
in each preceding normal closure. If a normal closure occurs twice, the commutator is trivial because that normal closure is abelian. Expanding commutators
of products of normal subgroups proves the class bound.
Substitute arbitrary words on the \(n\) names into any law of
\(\mathcal V\), obtaining a word \(w\). Successively replace \(w\)
by \(w\,d_i(w)^{-1}\) in \(U/I\). The deleted word evaluates to one
on the marks by induction, and each new word still maps to one in
the class-\(n\) free group of \(\mathcal V\). The fully supported
result belongs to \(T_n\) and maps to zero in \(T_n(\mathcal V)\).
By injectivity it is trivial. Thus the original evaluation was
trivial. Every evaluation in a group generated by marks involves only finitely many marks, so the same laws hold with no restriction on the size of the generating set.
\end{proof}

\section{Multilinear commutators, terminal tests and repeated inputs}\label{gr:section}

For a variety $\mathcal A\le\B$, write $T_n(\mathcal A)$ for the
subspace of $\gamma_n F_{\mathcal A}(n)/\gamma_{n+1}F_{\mathcal A}(n)$
spanned by the brackets containing every one of its $n$ names.
For $n\ge2$ these are vector spaces over $\F$, since
$[u,v]^2\in\gamma_3\langle u,v\rangle$ by the class-two fourth-power
formula, and bracketing propagates exponent two to subsequent factors.
We put $T_n=T_n(\B)$ and $t_n=\dim T_n$.
Unless a specialization is stated, distinct positions carry distinct labels.

\subsection{The presentation by actor lists}

Fix an initial label $l$ and call the other $n-1$ labels actors. An ordered list of actors represents the left-normed bracket with initial label $l$ followed by that list. These brackets span $T_n$ by the Jacobi identity. Work in the unital free associative algebra over $\F$ on the corresponding actor variables $X_i$, setting every monomial with a repeated index to zero. Impose also the two-sided relations
\[
 (h-1)^3=0
\]
for every word $h$ in the units $1+X_i$. Denote the resulting algebra by $D$. Its full-support component consists of the span of lists using every actor.

\begin{proposition}\label{gr:presentation}
Evaluation on the initial letter identifies the full-support component of $D$ with $T_n$. The cubic sums described below, together with their arbitrary left and right contexts, generate all linear relations on the actor lists.
\end{proposition}
\begin{proof}

By Section~\ref{li:retention}, $T_n$ embeds in the quotient of the free exponent-four group of class at most $n$ obtained by requiring its generators to be involutions with abelian normal closures. On the elementary abelian normal closure of $l$ in this quotient, $X_i$ acts on the right by conjugation by the $i$th generator minus the identity. If an index occurs twice, the operator product is zero. After the first occurrence, its value lies in the abelian normal closure of that generator and remains there under every subsequent action. The fourth power of a group element multiplied by any member of the module gives the cubic relation. Thus applying the operator lists to $l$ gives a surjection onto $T_n$. For the reverse inclusion of relations, let the group generated by the units $1+X_i$ act on the additive group of $D$ by right multiplication. The resulting semidirect product has exponent dividing four. Indeed the cubic relation implies both $h^4=1$ and $1+h+h^2+h^3=0$. Its class is at most $n$, by the filtration by powers of the positive-degree ideal, counting the additive copy of $1$ as degree one. Explicitly, commutators of units of the form $1+u,1+v$ with $u,v$ in powers $i,j$ of the ideal lie in one plus power $i+j$, and an action difference by $1+u$ raises the additive filtration by $i$. Using the additive $1$ for $l$ recovers the list monomials themselves, proving injectivity.

To describe the relations explicitly, take a list of distinct actors. Distribute its positions among three ordered nonempty subsequences in every possible way. Concatenate the subsequences in their prescribed order, retaining the order within each. The sum of the resulting lists over $\F$ is the \emph{cubic sum} of the original list, and arbitrary contexts may be appended on either side. This sum is the full-support part of the norm $(h-1)^3$ for the product of the units in the given order. Extraction of exact supports is valid since the ideal of relations is stable under deletions. Conversely, even for a list with repetitions the norm expands as a sum of these cubic sums on selections of distinct actor positions with distinct labels. Terms using any actor twice vanish, and every unit generator is its own inverse. Thus there are no other relations. For a list of length three the sum consists of the six orderings.

\end{proof}
\subsection{Two distinguished actors}

Fix distinct actors $X,Y$, let $\tau=(X\ Y)$, and put $S=(1+\tau)T_n$. Let $J$ be the span of $S$ and the lists in which $X,Y$ are adjacent. Let $K$ be the span of $J$ and the lists in which exactly one actor separates $X,Y$. In the following calculations on shorter lists, work modulo the analogous spans for every support containing $X,Y$. These spans, taken together, are two-sided ideals of $D$. Indeed multiplication by a word avoiding $X,Y$ commutes with their interchange and preserves each indicated adjacency or gap. A multiplier involving $X$ or $Y$ gives zero by repetition. The full-support parts of these ideals are exactly the three spaces just defined.

\begin{lemma}\label{gr:local}
For distinct actors $Z,W$ outside $\{X,Y\}$, we have
\begin{align}
 XZYW&=ZXWY\pmod J,\label{gr:eq:slide}\\
 X(ZW+WZ)Y&=XZYW+XWYZ\pmod J.\label{gr:eq:two}
\end{align}
Modulo $K$, a list using $X,Y$ vanishes unless they occupy its two ends.
\end{lemma}
\begin{proof}
Write $Q(U,V,W)$ for the sum of the six ordered products and put
$D_A(U)=A^2U+AUA+UA^2$. For $A=h-1$ where $h$ is a group word in units on actors disjoint from $B,C$, with $B,C$ distinct single actors, the calculation in the proof of Lemma~\ref{li:lem:remove} gives
\[
 D_A(B)=0,\qquad D_A(BC)=Q(A,B,C)
\]
already in $D$. If $T$ is another single actor disjoint from $A,B,C$, replace $A$ in the second formula by $h(1+T)-1=A+T+AT$. Subtract the original instance and use the six-term relation on $T,B,C$ and vanishing by repetition of $T$. The result is
\[
 R(T,B,C):=Q(AT,B,C)+Q(A,T,BC)+Q(A,AT,BC)=0 .
\]
Take $A=W$. In $R(X,Y,Z)$, terms with two copies of $W$ vanish. Interchanging $X,Y$ freely modulo $J$ and deleting terms with these actors adjacent leaves $XZYW+ZXWY$. The same reduction in $R(X,Z,Y)$ leaves $XWYZ+XZWY+XZYW+XWZY$. This proves both congruences.

Now let $A=h-1$ use any actors other than $X,Y,Z$. Modulo $K$ put
\[
 U_0=XAYZ,\quad V_0=ZXAY,\quad C_0=XAZY,\quad C_1=XZAY .
\]
Expanding $R(X,Y,Z)$ and $R(X,Z,Y)$ modulo $K$ gives respectively
\begin{align*}
 0&=V_0+XZA^2Y+C_1A+AU_0+AC_1,\\
 0&=V_0A+C_1+AC_0+AV_0+ZXA^2Y+U_0+C_0.
\end{align*}
These expansions use interchange of $X,Y$ and the vanishing modulo $K$ of terms containing $XY$, $YX$, $XZY$ or $YZX$. By $D_A(Y)=0$, the terms $XZA^2Y$ and $ZXA^2Y$ equal $C_1A$ and $V_0A$. Using $D_A(X)=0$ in $XQ(A,Z,Y)=XD_A(ZY)$ also gives
\[
 U_0+C_0+C_1=AC_0+C_0A .
\]
The second expansion now gives $AV_0=C_0A$. Reversal of words preserves the norms and the three ideals. Apply this identity with the reversed $h$, reverse and interchange $X,Y$ to get $U_0A=AC_1$. Hence the first expansion and its reversal give
\[
 V_0=AU_0+U_0A,\qquad U_0=AV_0+V_0A.
\]
The operator $P\mapsto AP+PA$ has fourth power zero by $A^3=0$ and characteristic two. Therefore $U_0=V_0=0$. Every nonempty monomial on the remaining actors is a sum of such $h-1$, by expanding each letter as $(1+X_i)+1$. The empty monomial is covered by adjacency. Multiplication on either side proves the last assertion.
\end{proof}

\subsection{Changing the location of a pair}

\begin{lemma}\label{gr:rec}
For $n\ge5$, $t_n\le 2t_{n-1}+t_{n-2}+3$.
Consequently $t_n=O((1+\sqrt2)^n)$.
\end{lemma}
\begin{proof}
We bound the dimensions of the four factors in $0\le S\le J\le K\le T_n$. First, $\dim S\le t_{n-1}+1$. By the interchange calculation
in the proof of Lemma~\ref{li:lem:remove}, modulo insertions of the bracket $[X,Y]$
the symmetrization of a comb vanishes unless $X,Y$ occupy both ends
of the actor list. In that case all the symmetrizations have the same
class. The insertions are the image of $T_{n-1}$.

For $J/S$, replace one actor in a shorter list by the consecutive pair $XY$. This defines a map from $T_{n-1}$ onto $J/S$, giving $\dim J/S\le t_{n-1}$. To verify that it respects the relations, consider a cubic sum. If the distinguished actor occurs in the sum, replace it by consecutive $X,Y$ in the defining list. Terms allocating them to the same subsequence give
the required replacement. Allocations to different subsequences
cancel modulo $S$, by exchanging the two allocations. If the actor
is in a context the relation is preserved directly.

We prove $\dim K/J\le t_{n-2}+1$. For a nonempty list $w$ avoiding
$X,Y$, write $s(w)$ for the list with one letter $Z$ replaced by
$XZY$, taken modulo $J$. By~\eqref{gr:eq:slide} the choice of position
does not matter. Start with the space of formal multilinear Lie
brackets in $n-2$ inputs. Express its elements in the basis of combs
beginning at $l$ and apply $s$ to the actor lists. These combs
span by Jacobi and are independent by their distinct associative
terms beginning at $l$.

The insertion must also be independent of the initial letter. First observe that $J$ is unchanged when the initial label is replaced by another label outside $\{X,Y\}$. Changing to an initial
letter later in a comb expands the preceding subtree into associative
monomials by Jacobi. If this expansion includes the segment $XY$,
the relevant part has the form
\[
 [P,X,Y]_{\rm ass}=PXY+XPY+YPX+YXP
\]
in associative brackets. The middle terms belong to $S$ in sum,
and the other two contain an adjacent pair. If the new initial letter
precedes the pair then the pair stays together.

When changing the initial letter of a shorter comb, choose the
insertion after the new initial letter if an actor follows it.
Insertion then commutes with the Jacobi expansion. If the new
initial letter is last, at least one actor precedes it since
$n\ge5$. Insert around the first actor $Z$. In expanding
the preceding subtree use
\[
 [l,X,Z,Y]_{\rm ass}=s(lZ)+s(Zl)\pmod J .
\]
Indeed expansion and~\eqref{gr:eq:slide} leave $X(lZ+Zl)Y$,
and~\eqref{gr:eq:two} gives the formula. Attaching the remaining
actors preserves the identity by expansion and independence
of insertion position. Thus $s$ is independent of the initial label. The same holds for $K$, since the values of $s$ span $K/J$.

If a universal cubic relation in $T_{n-2}$ has a nonempty context, insertion in that context shows that its image under $s$ is zero. It also
vanishes on any relation obtained by splitting one slot of a
relation on one fewer input into a bracket of two letters.
Indeed use that slot as initial letter before splitting. In the
resulting combs the first pair is the pair of new letters.
Insert around the second letter of this pair. This substitutes
the same four-leaf bracket for the initial slot in the original
relation. Disjoint substitutions preserve universal relations
by the full-support deletion argument used in Section~\ref{li:retention}.

Interchanging consecutive actors in the list defining a full
cubic sum changes the sum by a cubic sum on one fewer actor
with the bracket of the two inserted in their place. Terms in
different subsequences cancel, and terms in the same subsequence
give the bracket. Thus all full cubic sums have the same image
under $s$. The cubic presentation now gives the bound on $K/J$.

By Lemma~\ref{gr:local} only the exceptional actor lists $XwY$
can survive modulo $K$, up to exchanging $X,Y$. They give
the same class. Indeed in $[l,X,a_1,\ldots,a_m,Y]$ change
the initial letter to $a_j$. Only the term beginning with
actor $X$ in the expansion of the preceding subtree can survive.
Its initial segment is $X,l,a_1,\ldots,a_{j-1}$. This moves
any letter of $(l,a_1,\ldots,a_m)$ to the front. Such moves
generate all permutations. Thus $\dim T_n/K\le1$.

Adding the four dimension bounds gives the stated recurrence. The sequence $t_n+3/2$ satisfies the corresponding homogeneous inequality with coefficients $2,1$. The growth bound follows by induction from $c^2=2c+1$ for $c=1+\sqrt2$.
\end{proof}

\subsection{Squares and repeated inputs}\label{gr:filtration}

In a group satisfying $x^4=1$ and the fourth Engel law, each square
has elementary abelian normal closure. Indeed the rank-two identity
\eqref{li:eq:r2} says that a square commutes with each of its conjugates,
and it has order dividing two. Write $\mathcal E$ for this four-Engel
subvariety of $\B$ and let $G\in\mathcal E$ have $r$ generators.

Let $P_1=G$ and
$P_{i+1}=P_i^2[P_i,G]$. Then $P_i=\gamma_i(G)$ for $i\ge3$.
In the class-two quotient, collection in exponent four gives commutators of order dividing two. The image of $P_2=G^2$ is therefore central of exponent dividing two. All the lower central
factors from degree two on have exponent dividing two by graded
bracketing. The standard lower exponent-two central series
identity $[P_i,P_j]\le P_{i+j}$ gives a graded Lie algebra
$L=\bigoplus_{i\ge1}P_i/P_{i+1}$ over $\F$. Set
$V=\bigoplus_{i\ge2}L_i$.

Every universal relation in $T_n$ holds upon substitution of
arbitrary homogeneous elements of $L$, in the degree given
by the sum of their degrees. Indeed the product of group
brackets representing such a relation equals, in exponent four,
a word from the ordinary $\gamma_{n+1}$ on the same inputs.
Apply all deletion differences to this latter lift to make it
vanish if any input is deleted. Modulo any fixed term of the lower central series, this gives a product of commutators of weights at least $n+1$, each using all the inputs. At each weight, project to full support by the deletion differences and lift the surviving brackets before passing to the next weight.
A repeated input raises the weighted degree above the required sum.
The substitution may thus involve elements of different degrees, and several inputs may receive the same element.

\begin{lemma}\label{gr:squares}
For $x\in G$, let $X$ and $\widehat X$ be the right adjoints of the degree-one class of $x$ and the degree-two class of $x^2$, respectively. Then
\begin{equation}\label{gr:powers}
 X^2=\widehat X\ \text{on }L,\qquad X^3=0\ \text{on }V .
\end{equation}
\end{lemma}
\begin{proof}
Each $L_j$ with $j\ge2$ is spanned by classes of elements
with elementary abelian normal closure in $G$. Indeed $P_2$
is generated by squares. From degree three on, bracketing
the preceding layer with degree one spans the layer, since
$\gamma_2\le P_2$ and $P_j=\gamma_j$ for $j\ge3$.
Each further bracket still lies in the same elementary abelian normal subgroup. On each such subgroup
the operator of bracketing by $x$ is conjugation minus
the identity. Its square equals conjugation by $x^2$
minus the identity. Its cube vanishes by taking the fourth power
of the product of $x$ and an element of this subgroup.
This proves~\eqref{gr:powers} on $V$. In degree one use
$[u,x^2]=[u,x]^2[u,x,x]$ and $[u,x]^2\in\gamma_4$ by
class-three collection in exponent four (as in the proof of \eqref{li:eq:r2}).
\end{proof}
\begin{lemma}\label{gr:small}
The ideal $R$ of $L$ generated by the $[u,x,x,x]$ with
$u,x\in L_1$ centralizes $V$ and satisfies
\[
 \sum_j (\dim R_j)z^j\le r^4 z^4(1+z)^r\qquad(z>0).
\]
In $L/R$, both $X^2=\widehat X$ and $X^3=0$ hold on every layer.
\end{lemma}
\begin{proof}
Let $U$ denote the right adjoint of $u$. On $V$, the adjoint of the generator $[u,x,x,x]$ is
\[
 [U,X,X,X]_{\rm ass}=X^2 U X+X U X^2
\]
by~\eqref{gr:powers}. Apply the six-term cubic relation to
$X,\widehat X,U$. As $X$ and $\widehat X$ commute, only
the two displayed terms remain, so their sum vanishes.
The centralizer of an ideal is an ideal by Jacobi.
Thus $[R,V]=0$. On $R$ the degree-one adjoints
commute and have square zero by~\eqref{gr:powers}.
The generators span at most $r^4$ dimensions by multilinearity
in four slots. Applying ordered squarefree products of the
$r$ adjoints to their span generates $R$, proving the bound.
The quotient has the required identities by construction.
\end{proof}

Pass to $L/R$. For generator $i$, let $X_i$ denote its degree-one adjoint. The operators $X_i$ and $\widehat X_i=X_i^2$ are actors of weights one and two, respectively. A linear relation of actor lists
in $T_n$ is an operator identity by weighted substitution at
all inputs including the initial letter.

Modulo symmetrizations of two distinguished actors, every list reduces to lists with the pair adjacent or separated by one actor, together with at most one exceptional list. Only pairs occupying both ends can contribute the exceptional term. The single intervening actor can be chosen
at will by sliding the insertion modulo adjacent and symmetrized
lists. For lists of length at least four this follows from
Lemmas~\ref{gr:local} and~\ref{gr:rec}. Shorter lists already have
the required form without an exceptional list.

\begin{lemma}\label{gr:repeat}
An operator product containing at least four occurrences of a fixed $X_i$ vanishes on $L/R$.
\end{lemma}
\begin{proof}
Choose two copies not occupying both ends. Symmetrization is zero
since these actors coincide. Choose a third copy as intervening
actor, so the one-gap terms vanish by $X_i^3=0$. Hence we can
replace two adjacent copies by $\widehat X_i$. Pair this letter
with one of the remaining copies of $X_i$ so they do not occupy
both ends. Use another copy of $X_i$ as the intervening actor.
The adjacent and one-gap terms now vanish.

It remains to check the symmetrized terms in the second reduction.
The distinguished actors commute, so all insertions of their
bracket vanish. The interchange calculation in the proof of Lemma~\ref{li:lem:remove} leaves only possible symmetrizations at the two ends,
all equal. Move the other copy of $X_i$ next to the first
actor in one such list. The result is
\[
 X_i X_i w\widehat X_i+\widehat X_i X_i w X_i
 =\widehat X_i w\widehat X_i=0 .
\]
Indeed two uses of $x_i^2$ give zero already in $L$ since
the intermediate group brackets stay in its abelian normal closure.
\end{proof}

\subsection{Decorated tests and splittings}

Use the Lie algebra of Section~\ref{li:groups}. Its colors $1,2,3$ are the nonzero vectors of the binary plane, with addition $\oplus$, and its basis $e_1,e_2,e_3$ has bracket
$[e_i,e_j]=e_{i\oplus j}$, with $e_0=0$. Its structure tensor
$\epsilon_{ijk}$ is one on three distinct colors and zero
otherwise. By symmetry of this tensor the output of a bracket tree
can be treated as an extra terminal.

Given a multilinear bracket sum on $n$ inputs, attach a rooted bracket tree, possibly trivial, to each of its $n+1$ terminals. Assign colors $1,2,3$ to three distinguished external leaves, respectively. Pair the remaining external leaves and sum over one common color for each pair.
The test sums the products of the $\epsilon$ tensors at all vertices,
summing also over internal edge colors, all in $\F$. The decorations
and pairing are the same throughout the bracket sum.

\begin{lemma}\label{gr:split}
Let $n\ge2$ and $\mathcal A\le\B$. All decorated tests descend to $T_n(\mathcal A)$ whenever
$H_m\in\mathcal A$ for every even $m\ge2$. If $Q_n$ is the common
kernel on $T_n$ and $W_n=T_n/Q_n$, then splitting any terminal
induces an injection $W_n\longrightarrow W_{n+1}$.
\end{lemma}
\begin{proof}

Any external leaf $d$ may be chosen as a distinguished leaf after taking a sum of tests. If $d$ is paired with $a$, this follows from
\[
 \delta_{da}\epsilon_{ijk}
 =\delta_{ia}\epsilon_{djk}+\delta_{ja}\epsilon_{idk}
   +\delta_{ka}\epsilon_{ijd}.
\]
The subscripts denote colors, with $i,j,k$ assigned to the three distinguished leaves.
This identity follows by alternation on four indices in dimension
three. To retain a prescribed ordering of the distinct colors,
sum the identity over one representative per orbit under global
permutation of the colors. For each term every contributing orbit
has exactly one assignment with its specials in the prescribed
order. The other tensor factors are invariant under permutations.

Choose a distinguished leaf on the output decoration and assign it color $3$.
The test is then obtained by substituting brackets at the inputs,
appending brackets at the output and applying a single pairing.
Under the hypothesis on $\mathcal A$, the pairing is admissible by Lemma~\ref{li:admissible}. The deletion argument for weighted substitution therefore shows that the test is well defined on $T_n(\mathcal A)$.

Consider the map obtained by splitting one input into a bracket of two new letters. A decoration at either new input gives a decoration of the original input, so this map descends to $W_n$. To prove injectivity, recover the tests on $W_n$. A test in which the chosen input already has a nontrivial decoration is recovered by retaining the two subtrees at its root.
If the decoration is trivial, choose its singleton as a distinguished leaf of color $i$ and choose another distinguished leaf of color $j$. Bracket each with one end of a new ordinary pair and interchange the colors $i,j$. The new test recovers the original by
\[
 \sum_{t=1}^3[e_j,e_t]\otimes[e_i,e_t]=e_i\otimes e_j
 \qquad (i\ne j).
\]

Reorientation at a different terminal exchanges an input with the output.
On a comb, interchanging the output and the initial label reverses the actor list.
Reversal preserves all contextual cubic sums, hence descends to
$T_n$ and preserves the decorated tests. Input permutations and
one such interchange generate all terminal permutations.
\end{proof}

Write $b_n=\dim W_n$. In the next two recurrence estimates set $c=1+\sqrt2$.

\begin{lemma}\label{gr:pell}
For $n\ge4$, $b_n\ge 2b_{n-1}+b_{n-2}$.
In particular $b_n\ge c^{n-3}$ for $n\ge2$.
\end{lemma}
\begin{proof}
For distinct labels $a,b$, let $D=1+(a\ b)$ act on $W_n$, so that $D^2=0$. Applying the Jacobi identity to combs with initial label outside $\{a,b\}$ shows that the image of the split at $a,b$ lies in $\operatorname{im}D$. Thus $\operatorname{rank}D\ge b_{n-1}$.
Choose representatives of a basis of $W_{n-2}$. In each representative, replace every outer bracket $[L,Z]$ by
\[
 [L,Z,b,a]+[L,a,Z,b]+[L,b,a,Z].
\]
These sums lie in $\ker D$ by the six-term relation. Pair $a,b$
with trivial decorations. Summing their common color recovers
$[L,Z]$. The first and last terms disappear by
$\sum_i(\operatorname{ad}e_i)^2=0$. In the middle term
for $L=e_1$, $Z=e_2$, only color 2 contributes, giving $e_3$.
Equal colors give zero and the formula follows by symmetry
and bilinearity. These tests vanish on $\operatorname{im}D$ and recover every separating test on the original basis.
Thus $\dim(\ker D/\operatorname{im}D)\ge b_{n-2}$.
This proves the inequality. The last bound follows by induction from $b_2\ge1$ and $b_3\ge b_2$.
\end{proof}

\subsection{Detection by paths on a trivalent tree}

To refine the lower bound, fix distinct inputs $a,b$ and let $n\ge5$. On a comb, define $E_{ab}$ to be $1$ if one of $a,b$ occurs in the first pair and the other is the last input, and $0$ otherwise. The next lemma realizes this rule as a functional on $W_n$. We use all $n+1$ terminals including
the output. In the unrooted comb the two end vertices each
have two terminal neighbors, with the output next to the
last input. Its other vertices form the interior of the path
between these two end vertices.

\begin{lemma}\label{gr:detector}
For $n\ge5$, $E_{ab}$ is a linear functional on $W_n$.
When $n$ is odd it equals $\Psi\circ(1+(a\ b))$ for some
linear functional $\Psi$ on $W_n$.
\end{lemma}
\begin{proof}
Use the usual dot product on the color space, put $v=e_1+e_2+e_3$
and write $C=v^\perp$. Then $\langle v\rangle\oplus C$ is an orthogonal decomposition, and the restriction of the dot product to $C$ is alternating and nondegenerate. Bracketing by $v$ is the orthogonal projection
onto $C$, as $[e_i,v]=v+e_i$. If each entry lies in one of these summands, the vertex tensor vanishes unless exactly two entries lie in $C$. With the remaining entry $v$, the value
is the dot product of those two, as follows on the basis
$v+e_1,v+e_2$ of $C$.

On a set of either two or four terminals, choose a perfect
matching $A$. Select one pair and prescribe the vectors
$v+e_2,v+e_3$ at its ends. Contract the other pair, if present,
by the inverse form on $C$. Give all unchosen terminals the
value $v$. To realize this contraction as a linear combination of decorated tests, project each chosen terminal onto $C$ by bracketing with a new leaf of value $v$. At the first prescribed terminal,
before projection use $[e_1,[e_2,v]]=e_2$, and at the second
use $e_3$. This uses three distinct special colors.
For the other pair use an ordinary matched color before
projection at both ends. Projecting the inverse dot product
gives the inverse form on $C$. We may insert a second projection
at one terminal to make the number of leaves taking value $v$
even. The sum over the colors of these leaves is obtained by summing over their ordinary pairings. Every nonzero assignment has binary
color sum zero there by summing the vertex constraints.
With an even leaf count this means all three color counts
are even. Each such assignment is counted an odd number of
times since every even-sized color class has an odd number
of perfect matchings. This proves the assertion.

Apply the same orthogonal decomposition to each internal edge.
The $C$ edges must form paths covering every vertex, with
the selected terminals as endpoints. Contracting along a path
gives the form on $C$ between its ends. With two selected
terminals on a comb this gives one precisely when they lie
at opposite ends, realizing $E_{ab}$. With four terminals
there are two paths, inducing a matching $B$.
Their contribution is zero when $A=B$, since the ordinary
pair closes a loop of value $\dim C=0$ in $\F$. Otherwise
the contribution is one, the dot product of the two prescribed
vectors. In particular the three choices of $A$ sum to zero.

For each unordered pair $\{d,e\}$ of the other terminals, choose an ordering and take the four-terminal test with matching
$\{\{a,d\},\{b,e\}\}$. Let $\Psi$ be their sum.
Symmetrization in $a,b$ replaces each matching by
$\{\{a,b\},\{d,e\}\}$ by the preceding three-term identity.
For a contribution the two paths must thus separate $a,b$.
On a comb, two paths covering every vertex omit exactly one
edge of the path between its end vertices. Fix this cut.
On each side the path endpoints are one of the two terminals
at the outer end and the single terminal next to the cut.
If the side consists of one vertex, its endpoints are
both terminals there. Thus the number of choices containing
one prescribed terminal on that side is odd precisely when
it belongs to the original outer pair. Since $d,e$ range
over all unordered pairs, the cut contributes $E_{ab}$.
There are $n-2$ cuts, giving the claimed identity for odd $n$.
\end{proof}

\begin{corollary}\label{gr:sharper}
For $n\ge5$,
\[
 b_n\ge 2b_{n-1}+b_{n-2}+
 \begin{cases}
  1 & n\text{ even},\\
  2 & n\text{ odd}.
 \end{cases}
\]
If $p_n=(c^n-(1-\sqrt2)^n)/(2\sqrt2)$ denotes the $n$th Pell number, then $b_n\ge\lceil p_n/2\rceil-1$ for $n\ge3$.
\end{corollary}
\begin{proof}
With $D$ as in Lemma~\ref{gr:pell}, the inequality $\operatorname{rank}D>b_{n-1}$ increases the lower bound for $b_n$ by at least two. Otherwise every member of
$\operatorname{im}D$ is a split and is the symmetrization
of a sum of lists with $a,b$ adjacent, starting at a label
other than $a,b$. Thus a comb with $E_{ab}=1$ can be corrected
by such lists into an element of $\ker D$ with $E_{ab}=1$.
By Lemma~\ref{gr:detector} this case is impossible for odd $n$.
For even $n$, symmetry gives $E_{ab}=0$ on $\operatorname{im}D$. The functional also vanishes on the representatives used in Lemma~\ref{gr:pell} to lift $W_{n-2}$ into $\ker D$. Indeed, in the comb representatives the bracket $L$ contains at least two letters before $a,b$ occur.
The corrected comb therefore contributes one further dimension to $\ker D/\operatorname{im}D$.
Finally $b_3\ge2$ since the two-terminal tests in the
proof of Lemma~\ref{gr:detector} apply also to the two distinct
combs beginning with a prescribed input in arity three, and $b_4\ge5$ by
Lemma~\ref{gr:pell}. The stated bound follows by induction,
since $p_n=2p_{n-1}+p_{n-2}$ and $p_n\equiv n\pmod2$.
\end{proof}

\subsection{Terminal symmetry on the common kernel}

Let $q_n=\dim Q_n$.

\begin{theorem}\label{gr:kernel}
The alternating group on the $n+1$ terminals acts trivially on $Q_n$. For each $f\in Q_n$, the element of $Q_{n+1}$ obtained by splitting a terminal and attaching a new leaf $z$ is independent of the terminal chosen. Every terminal permutation fixes this element. If $n$ is even this element is zero. Any two
successive terminal splits give zero for every $n$.
In particular, with $a=\sqrt{2+\sqrt3}$,
\[
 q_n=O(a^n).
\]
\end{theorem}
\begin{proof}
First consider the action on $T_n$. In an unrooted tree the Jacobi identity relates the three local ways of joining four branches, so it is independent of the choice of output. On combs starting at $l$,
swapping the output and $l$ reverses the actor words, which
respects the norms and the other defining relations.
Together with input permutations this generates all
terminal permutations. Decorations show that $Q_n$ is invariant.
A split at any terminal takes $Q_n$ to $Q_{n+1}$ by further
decoration and is injective on the quotients $W_n$ as proved above.

We prove by induction on $n$ that the alternating group acts trivially on $Q_n$. The cubic presentation gives $t_2=1$, $t_3=2$, and $t_4=5$. Lemma~\ref{gr:rec} gives $t_5\le15$, and
Corollary~\ref{gr:sharper} gives $b_5\ge14$. Thus $\dim Q_n\le1$ for $2\le n\le5$. Over $\F$ the action on such a space is trivial.

Take $n\ge6$ and fix the initial label $l$ and the actors
$X,Y$ in the filtration $S\le J\le K\le T_n$. Let $g$ be
a three-cycle of other actors, of which there are $n-3\ge3$.
The cycle $g$ preserves this filtration and hence the filtration it induces on $Q_n$. We examine the action on its successive factors. Write $\phi$
for splitting a shorter input into the bracket $[X,Y]$.

\emph{In $S$.} The split image $\phi(T_{n-1})$ lies in $S$
by Jacobi, and has codimension at most one there by the
interchange calculation. Indeed, $\phi(T_{n-1})\cap Q_n=\phi(Q_{n-1})$. One inclusion follows by restricting decorated tests along the split. For the other, if $\phi(u)\in Q_n$, then the class of $u$ lies in the kernel of the induced map $W_{n-1}\to W_n$, which is injective by Lemma~\ref{gr:split}.
Induction gives trivial action on $\phi(Q_{n-1})$. The quotient of $Q_n\cap S$ by this subspace has dimension at most one, so $g$ acts trivially there as well.

\emph{Modulo $S$ in $J$.} Replacing a shorter actor by $XY$
gives an equivariant surjection $T_{n-1}\to J/S$ for the
action of $g$. If the image of $u$ has a representative in
$Q_n$, then applying $1+(X\ Y)$ to this representative gives
$\phi(u)\in Q_n$, since $S$ lies in the kernel of the operator. Hence
$u\in Q_{n-1}$. Thus $g$ acts trivially on the image of
$Q_n\cap J$ in $J/S$.

\emph{Modulo $J$ in $K$.} The insertion of $XZY$ at a
shorter actor $Z$ gives an equivariant surjection from
the formal shorter comb space to $K/J$. Independence of the insertion position gives equivariance. The image
$E$ of the shorter universal relations has dimension at
most one by the proof of Lemma~\ref{gr:rec}. It is invariant
under $g$, so its action there is trivial. The surjection
modulo $E$ descends to $T_{n-2}$.

To determine which shorter classes can represent elements of $Q_n\cap K$, take an arbitrary decorated test on the shorter letters. Pair $X,Y$ together without
decorating them. The resulting test vanishes on $J$ by
symmetry and $\sum_i(\operatorname{ad}e_i)^2=0$.
It recovers the original test on the inserted lists by
$\sum_i[L,e_i,Z,e_i]=[L,Z]$ as in Lemma~\ref{gr:pell}.
Thus if a formal shorter sum maps into the image of
$Q_n\cap K$ in $K/J$, its class in $T_{n-2}$ lies in
$Q_{n-2}$. After factoring out $E$, induction again gives
trivial action by $g$.

\emph{Modulo $K$.} This factor has dimension at most one.
We have shown that $g$ acts trivially on successive
subquotients of a filtration of $Q_n$. It follows that $g-1$ is nilpotent. Since $g^3=1$ and $t^3-1$ has a simple root at $1$ in characteristic two, $g=1$ on $Q_n$. Its conjugates by all terminal permutations
generate the alternating group, proving the first assertion.

Two choices of a terminal for splitting with $z$ are related
by an even permutation of the original terminals. This permutation fixes $f$. Its extension fixing $z$ is still even and therefore fixes the split element in arity $n+1$. Thus all
choices give the same element. The split is fixed also
by exchange of its two new ends, so it is fully symmetric.
By the derivation rule for bracketing with $z$, the output
split equals the sum of the $n$ input splits. For even
$n$ the common value is therefore zero. In two consecutive
splittings one of the source arities is even.

The bounds on the filtration factors now give
\[
 q_n\le q_{n-1}+\dim\phi(Q_{n-1})+q_{n-2}+3
 \le
 \begin{cases}
  2q_{n-1}+q_{n-2}+3& n\text{ even},\\
  q_{n-1}+q_{n-2}+3& n\text{ odd}.
 \end{cases}
\]
Replacing each $q_n$ by $q_n+3$ gives two homogeneous upper inequalities. Across two consecutive steps, the product of the recurrence matrices has trace four and determinant one, and hence spectral radius $2+\sqrt3$.
Iteration proves the stated bound.
\end{proof}

\begin{corollary}\label{gr:oddQ}
For odd $n$ and any terminal transposition $\tau$,
$Q_n\cap(1+\tau)T_n=0$. In particular $Q_n$ is fixed
pointwise by the full symmetric group when $n$ is odd.
\end{corollary}
\begin{proof}
Conjugating the terminal transposition reduces to $\tau=(X\ Y)$ on two actors. For $n=3$, the assertion follows from $Q_3=0$. For odd $n\ge5$
suppose $(1+\tau)w\in Q_n$. Then $E_{XY}(w)=0$ by
Lemma~\ref{gr:detector}. By the interchange calculation
in Lemma~\ref{gr:rec}, the only possible nonsplit contribution
to $(1+\tau)w$ has coefficient $E_{XY}(w)$.
Thus $(1+\tau)w\in\phi(T_{n-1})\cap Q_n=\phi(Q_{n-1})$.
The last space is zero by Theorem~\ref{gr:kernel}, since $n-1$ is even. Taking $w\in Q_n$ shows that each transposition fixes $Q_n$ pointwise, proving the assertion about the symmetric group.
\end{proof}

\section{Exact-support coordinates on marked evaluations}\label{fb:marked}
Fix $n\ge2$, and let $P_n$ be the universal group of exponent dividing four on $n$ designated involutions with abelian normal closures. Recall that $Q_n$ is the common kernel of the decorated tests on $T_n$, that $W_n=T_n/Q_n$, and that terminal splitting induces the map of Lemma~\ref{gr:split}. For every $\M\le\mathcal V\le\B$, the kernel of the natural map $T_n\to T_n(\mathcal V)$ of Theorem~\ref{mk:ret} lies in $Q_n$.

Such a variety contains every pairing group. Its identities are preserved by relabeling the inputs, substituting bracket trees on disjoint sets of labels, and bracketing the output with further inputs. To realize a test with one of its three special leaves on the output decoration, use the identity
\[
\delta_{ab}\epsilon_{ijk}=\delta_{ib}\epsilon_{ajk}+\delta_{jb}\epsilon_{iak}+\delta_{kb}\epsilon_{ija}.
\]
The identity follows by evaluating both sides on basis colors and distinguishing the coincidences of indices. Simultaneous permutation of the colors partitions the assignments into orbits. Summing one representative from each orbit gives the test with the three distinct prescribed colors. After the substitutions and output brackets just described, each summand is a pairing functional.

For a homogeneous law modulo $\gamma_{n+1}$, the lower central filtration justifies the same argument. Let $v$ be a multilinear product of brackets representing the law. Its value in the relatively free group lifts to an element of $\gamma_{n+1}$ in the ordinary free group. Taking successive deletion differences preserves this value, since deleting any input makes $v$ trivial. Through any fixed nilpotency class the resulting lift is a product of brackets of weight at least $n+1$, each involving every input. Indeed, in each successive central quotient the exact-support projection retains only such brackets. Removing a product representing that component gives the same assertion one weight deeper.

Substitution of disjoint trees of weights $d_1,\ldots,d_n$ gives every error bracket weight at least $1+\sum_i d_i$. Each further output bracket increases both this bound and the weight of the multilinear term by one. The class bound for the pairing group on the resulting leaves therefore makes the error trivial. All decorated tests consequently annihilate the original class. Lemma~\ref{li:admissible} identifies pairing functionals with word evaluations, and Section~\ref{li:retention} identifies the full-support component on $n$ distinct marks with $T_n$. Thus powers and commutators in this component can be collected in the relatively free group before any inputs are identified.
\section{The quotient by two adjacent actors}

In the cubic presentation of Proposition~\ref{gr:presentation}, fix the initial label $l$ of a comb. An ordered list of the remaining $n-1$ labels, the actors, denotes the left-normed bracket obtained by appending those labels to $l$. The list algebra over $\F$ has the relations that every monomial with a repeated letter vanishes and that $(h-1)^3=0$ for every group word $h$ in the units $1+X_i$. The full actor-support component is $T_n$, and projection onto each exact actor support is well defined.

Fix distinct actors $X,Y$, and put $S=(1+(X\ Y))T_n$. Let $J$ be the sum of $S$ and the span of the lists in which $X,Y$ are adjacent. Let $K$ be the sum of $J$ and the span of the lists with exactly one intervening actor. The same definitions apply on any smaller support containing $X,Y$. Left or right multiplication by an actor list preserves these inclusions on the enlarged support. A repeated letter makes the product zero.

\begin{theorem}\label{fb:thm:gap}
For every $n\ge5$ the operation of replacing one actor $Z$ of
a shorter list by $XZY$ induces an isomorphism
\[
 W_{n-2}\ \longrightarrow\ K/J .
\]
The quotient $T_n/K$ has dimension one and $Q_n\le J$.
In any comb presentation, $Q_n$ is contained in the span of
the cyclic differences $wZ+Zw$, where $Z$ is any actor and $w$
lists all other actors.
\end{theorem}

\subsection{Two local identities}

Write $C(U)=XUY$, $P=XZY$ and let $\Sigma(U,V,W)$ be the
sum of all six ordered products of its three arguments. Let
$A=h-1$, where $h$ is a group word using none of the four
distinct actors $X,Y,Z,T$. We use the following congruences
in the list algebra modulo $J$, including on smaller supports:
\begin{align}
 C(AZ+ZA)&=AP+PA+APA,\label{fb:eq:cap-local}\\
 \Sigma(A,T+AT,P)&=0.\label{fb:eq:cap-increment}
\end{align}

\certprog{7}, described in Section~\ref{fb:certificate}, verifies the two congruences with one formal symbol $A$ satisfying $A^3=0$ and three or four actors among $X,Y,Z,T$, each of which vanishes on repetition. We describe the relations because their validity under substitution of $h-1$ for $A$ is essential. In rank zero the columns are $1,A,A^2$. In rank $r$, a column consists of a retained word on $r-1$ actors, followed by the remaining actor and $A^i$ for $0\le i\le2$. All choices of final actor are allowed. The relations include the preceding rows multiplied on the left by the new actor, together with the full actor-support components of $(g-1)^3$ for
\[
 g=(1+Y_1)\cdots(1+Y_r)(1+A)^z,\qquad z=0,1,2,3 ,
\]
where $Y_1,\ldots,Y_r$ list the actors. Their span is closed under relabeling, multiplication by $A$ on either side, and replacement of one actor by its conjugate under $1+A$. Relabeling and conjugation precede passage to the quotient by $J$. After $A=h-1$ is substituted, a conjugated actor still vanishes on repetition and its unit is again a group word. Deletion of actor subsets gives the required components of the norms. Reduction of prefixes followed by elimination over $\F$ gives the column counts
\[
\begin{array}{c|rrrr}
r&1&2&3&4\\\hline
\text{Columns}&9&36&144&480\\
\text{Retained columns}&6&16&40&99
\end{array}
\]
In ranks three and four, the remaining relations defining $J$ are imposed on words with zero, one, or two copies of $A$ in each gap and at either end. For every actor order these relations identify a word with its $X,Y$ interchange and annihilate a word containing consecutive $XY$. Their ranks on the retained columns are $32$ and $81$, respectively. In rank three the two sides of~\eqref{fb:eq:cap-local} have equal remainders. In rank four the remainder in~\eqref{fb:eq:cap-increment} is zero. These conclusions require only that the indicated rows be relations.

\subsection{Insertion modulo the cubic ideal}

On nonempty formal lists avoiding $X,Y$, let $s$ replace one actor $Z$ by $XZY$ and take the result modulo $J$. The sliding identity in the proof of Lemma~\ref{gr:local} makes the choice of position immaterial. In particular, $s(uv)=s(u)v=u s(v)$ for nonempty lists $u,v$. A cubic relation with nonempty context therefore maps to zero by insertion in its context. It remains to consider a cubic norm on a list of distinct actors, projected onto full support.

Put $D_A(U)=A^2U+AUA+UA^2$. We have $D_A(P)=0$ modulo $J$ whenever $1+A=h$ is a product on distinct actors other than $X,Y,Z$. For the empty product, $A=0$. Appending $1+T$ replaces $A$ by $A+T+AT$. Terms containing $T$ twice vanish, so the change in $D_A(P)$ is $\Sigma(A,T+AT,P)$, which is zero by~\eqref{fb:eq:cap-increment}.

If $Z$ is the final actor of the full cubic and $1+A$ is the product of the preceding units, the part of $(A+(1+A)Z)^3$ containing $Z$ equals $(1+A)D_A(Z)$. Inserting at $Z$ gives $(1+A)D_A(P)=0$ modulo $J$. Projection onto full support now shows that $s$ descends to $T_{n-2}$. Its image is $K/J$.

In~\eqref{fb:eq:cap-local}, replacing $APA$ by $A^2P+PA^2$
and using $A+A^2=h^{-1}-1$ gives, on the full component
for $h$ associated to a list $w$,
\begin{equation}\label{fb:eq:rotate}
 C(wZ+Zw)=s(w^{\rm rev} Z+ Z w^{\rm rev})\pmod J .
\end{equation}
Indeed $h^{-1}$ is the product of the same involutory units
in reverse order. Thus on the span of cyclic differences,
$C$ modulo $J$ equals $s$ applied after reversal.

\subsection{Induction on the number of terminals}

\begin{proof}[Proof of Theorem~\ref{fb:thm:gap}]
The initial values $Q_2=Q_3=Q_4=0$ follow from the binary enumeration in Section~\ref{fb:certificate} (\certprog{7}). Assume the inclusion in the span of cyclic differences at smaller arities. For $f\in Q_{n-2}$ the product $XfY$ splits both the initial and output terminals, and hence vanishes by the two-split assertion in the proof of Theorem~\ref{gr:kernel}. Reversal exchanges these terminals and preserves $Q_{n-2}$. Equation~\eqref{fb:eq:rotate} and the induction hypothesis now give $s(Q_{n-2})=0$.

For the reverse inclusion in the kernel, extend a decorated test of arity $n-2$ by making $X,Y$ an undecorated pair. Symmetry and the identity $\sum_i(\operatorname{ad} e_i)^2=0$ show that the extended test annihilates $J$. On an inserted list it recovers the original value, since $\sum_i[L,e_i,Z,e_i]=[L,Z]$. Both identities follow by evaluating on basis vectors of the three-color Lie algebra, as in Lemma~\ref{gr:pell}. Surjectivity of $s$ therefore gives the asserted isomorphism and $Q_n\cap K\le J$. The opposite-end indicator for $X,Y$ is a decorated test. It vanishes on $K$ and takes value one on $XwY$. The upper recurrence in the proof of Lemma~\ref{gr:rec} gives $\dim T_n/K\le1$. Hence $K$ has codimension one and is the kernel of this test. It follows that $Q_n\le K$ and therefore $Q_n\le J$.

By permuting terminals, take the distinguished pair to be the initial label and the output of a fixed comb. Terminal permutations preserve $Q_n$. In these coordinates the generators of $S$ become reversal differences. A list in which the original pair is adjacent becomes a product of two nonempty associative Lie monomials on disjoint actor sets. Indeed, the path between the new initial and output terminals has two internal vertices, with a Lie bracket on the branch leaving each vertex. Thus $Q_n$ is contained in the sum of the span of the reversal differences and the span of these products.

Let $\operatorname{tr}$ denote projection modulo the span of cyclic differences. For a list with ordered unit product $h$, its reversal difference is the full-support component of $h+h^{-1}=(h-1)^2$. The ordered bipartitions in this square occur in pairs obtained by exchanging the nonempty parts. The two products have equal trace and cancel. In a product of two disjoint Lie monomials on all actors, at least one monomial has length at least two. Cyclic permutation therefore puts its trace in the form $\operatorname{tr}([B,C]D)$ for disjoint Lie monomials $B,C,D$. The six-term relation $\Sigma(B,C,D)=0$ holds by disjoint Lie substitution. Taking traces gives $\operatorname{tr}([B,C]D)=0$, since each of the two cyclic orders occurs three times. Thus every element of $Q_n$ lies in the span of cyclic differences, completing the induction.
\end{proof}

\subsection{Every single split vanishes}\label{fb:sec:onesplit}

\begin{theorem}\label{fb:thm:onesplit}
For $n\ge2$, splitting any input or the output of a member of $Q_n$ gives zero in $T_{n+1}$. Every permutation of the $n+1$ terminals acts trivially on $Q_n$.
\end{theorem}
\begin{proof}
Theorem~\ref{gr:kernel} and Corollary~\ref{gr:oddQ} give the splitting assertion for even $n$ and the symmetry assertion for odd $n$. To prove vanishing of the split for odd $n$, fix the initial letter $l$ and write $\bar t$ for reversal of an actor list. If $q\in Q_n$, then $q=\bar q$ because reversal exchanges the initial and output terminals. The inclusion $Q_n\le J$ for this pair gives a decomposition
\[
  q=\sum_i P_i R_i + t+\bar t
\]
where each $P_i,R_i$ is an associative Lie polynomial on disjoint nonempty sets of actors. Lie polynomials are invariant under reversal in characteristic two, so
\[
  \sum_i [P_i,R_i]=q+\bar q=0
\]
in the universal actor algebra.

For a new actor $z$ let $D_z(w)$ denote the associative left-normed bracket starting at $z$ whose successive actors form $w$, with $D_z(1)=z$. This operator realizes the output split after choosing the new input as the initial letter and denoting the old initial letter by $z$. Indeed, bracketing the former output with the new input applies the adjoint of the original comb to this initial letter. In full degree the operation therefore respects the universal relations.

The contribution from a reversal difference is
\[
 D_z(t+\bar t)=z(t+\bar t)+(t+\bar t)z .
\]
By linearity it suffices to consider a word $h$ in distinct units $1+X$ avoiding $z$, since $X=(1+X)+1$. The operator $1+\operatorname{ad}X$ acts by conjugation by $1+X$ because every term that repeats $X$ vanishes. Thus $D_z(h)=h^{-1}zh$ and $\bar h=h^{-1}$. Write $A=h-1$. Then $A^3=0$ and $h^{-1}=1+A+A^2$, so the sum of the two conjugates is $zA^2+A^2z+AzA^2+A^2zA$. Expanding $(h(1+z)-1)^3=0$, using $A^3=0$ and the vanishing of terms that repeat $z$, gives $A^2z+AzA+zA^2=0$. Left multiplication by $A$ cancels the last two terms of the sum of conjugates, proving the identity.

Second, for disjoint Lie polynomials $P,R$ as above, adjoint composition and the six-term relation give
\[
 D_z(PR)=[z,P,R]=zPR+RPz+z[P,R]+[P,R]z .
\]
The six-term relation is valid on disjoint Lie substitutions, by the multilinear substitution rule, with an additional initial input if needed.

Summing the two identities gives $D_z(q)=zq+\bar qz=zq+qz$. With the original initial and output designations, $zq$ and $qz$ represent the initial and output splits with fresh input $z$. The common-split assertion in the proof of Theorem~\ref{gr:kernel} identifies them. Thus $D_z(q)=0$, and terminal symmetry gives the same conclusion for every split.

For the remaining symmetry assertion, fix an actor transposition $(a\ b)$. The interchange formula in the proof of Lemma~\ref{gr:rec} places its difference on $q\in Q_n$ in the image of the split into $a,b$, since the opposite-end test vanishes on $q$. This difference also lies in $Q_n$ by terminal invariance. Injectivity of the split on $W$ places it in the split image of $Q_{n-1}$, which vanishes for $n\ge3$. Conjugation treats every terminal transposition. For $n=2$ the assertion is immediate.
\end{proof}

\section{Dimension bounds from symmetrization}

Let $q_n=\dim Q_n$, $t_n=\dim T_n$ and $b_n=\dim W_n$. Let $\phi:T_{n-1}\to T_n$ split one input into the pair $X,Y$. Write $\tau=(X\ Y)$ and $D_\tau=1+\tau$. Recall the spaces $S,J,K$ in Theorem~\ref{fb:thm:gap}.

\begin{theorem}\label{fb:thm:dim}
In every arity $n\ge5$,
\[
  q_n\le q_{n-1}+\mathbf 1_{n\ {\rm even}}.
\]
For any two disjoint terminal transpositions $\tau,\sigma$,
$Q_n\cap D_\tau D_\sigma T_n=0$. Consequently, a multilinear class that vanishes on passage from $\B$ to an insoluble subvariety is zero if it is a full symmetrization over blocks containing two disjoint pairs.
\end{theorem}
\begin{proof}
The intersection of $Q_n$ with $\phi(T_{n-1})$ equals $\phi(Q_{n-1})=0$. This uses injectivity on $W_{n-1}$ and Theorem~\ref{fb:thm:onesplit}. The interchange calculation of Lemma~\ref{li:lem:remove} gives
\[
 D_\tau u\equiv E_{XY}(u)e\pmod{\phi(T_{n-1})},
\]
where $E_{XY}$ is the opposite-end test and $e$ is the symmetrization of any list with $X,Y$ at opposite ends. Since the split image meets $Q_n$ trivially, $\dim(Q_n\cap S)\le1$. For odd $n$ this intersection is zero by the proof of Corollary~\ref{gr:oddQ}. A disjoint transposition preserves $E_{XY}$, so $D_\tau D_\sigma T_n$ lies in the split image. Here a terminal permutation allows all four labels to be taken as actors. Decomposition into cosets of the subgroup generated by the two transpositions factors the full block symmetrizer through $D_\tau D_\sigma$. Section~\ref{fb:marked} places the law kernel of every insoluble subvariety in $Q_n$, since such a variety contains the pairing groups.

It remains to bound the image of $Q_n$ modulo $S$. By Theorem~\ref{fb:thm:gap}, $Q_n\le J$. Replacing a shorter actor by $XY$ induces a surjection $j:T_{n-1}\to J/S$, as in the proof of Lemma~\ref{gr:rec}. Indeed, allocations placing $X,Y$ in different subsequences cancel in pairs under their interchange. The other allocations give consecutive insertion into the shorter cubic. The same argument holds in a surrounding context, and insertion in the context itself preserves the relation. If $q\in Q_n$ has class $j(f)$ modulo $S$, then $0=D_\tau q=\phi(f)$ by terminal symmetry. Hence $f\in Q_{n-1}$. This bounds the image modulo $S$ by $q_{n-1}$ and proves the inequality.
\end{proof}

Taking $n=5$ gives $q_5=0$, since $q_4=0$. Theorem~\ref{fb:thm:sep} determines all the dimensions $q_n$.

\section{Evaluating on products of marks}
\begin{lemma}\label{fb:main}
Let $G\in\B$ be generated by marks, so every $g\in G$ satisfies $g^4=1$. Evaluating a law word of $\M$ on products of marks gives a product of factors indexed by subsets of the formal mark labels. A factor on $s\ge2$ labels is the exact value on those marks of a full-support element of $Q_s$. Every one-label factor is trivial.
\end{lemma}
\begin{proof}
Assign a distinct formal label to each occurrence of a mark in the input products. The word on these labels is again a law of $\M$. For each label $i$ in turn, factor each current word $v$ as $(v d_i(v)^{-1})d_i(v)$, where $d_i$ deletes that label. Both factors remain laws. Since deletions commute, each step preserves the deletion conditions imposed at earlier steps. Each final factor becomes trivial on deleting any one of its own labels. A one-label law is trivial on a mark because $H_2$ contains a cyclic subgroup of order four.

Consider a factor on $s\ge2$ labels. In each abelian lower central factor, the product of the maps $1-d_i$ annihilates every bracket of weight less than $s$. The deletion conditions thus put the word in $\gamma_s$, where only multilinear brackets contribute in weight $s$. The universal group $P_s$ on $s$ marks has class at most $s$. Indeed, in a commutator tree with two occurrences of one generator, the two branches at their first common vertex lie in the same abelian normal closure and commute. The multilinear expression is therefore exact in $P_s$. It belongs to $Q_s$ by the law property and Section~\ref{fb:marked}.

The chosen marks in $G$ generate a group of exponent dividing four, and the normal closure of each mark in that subgroup lies in its abelian normal closure in $G$. The assignment from $P_s$ onto the subgroup is consequently well defined, including when different labels have the same image. It takes the exact multilinear expression in $P_s$ to the required factor in $G$.
\end{proof}
\section{Two tests vanishing on the third derived ideal}\label{fb:sec:directions}

Fix the initial input $l$ of a formal comb and a total order on its $m=n-1$ actors. For an actor list $w=w_1\cdots w_m$ write $a=w_1$ and $d=w_m$. We define two $\F$-linear functionals on formal lists by
\begin{align*}
 B(w)&=\mathbf 1_{a>d},\\
 L(w)&=\sum_{2\le j\le m-2}
  \mathbf 1_{\max(a,w_j)>\max(w_{j+1},d)} .
\end{align*}
A combination of $B,L$ descends to $T_n$ precisely when it vanishes on the universal relations. To test this condition, let $C_m(w)$ be the sum over all allocations of $w$ to three ordered nonempty subsequences, with the subsequences concatenated in order.

\begin{lemma}\label{fb:lem:cubic-test}
For $m\ge3$, both functionals vanish on every cubic sum with nonempty left or right context. On the full cubic sum, independently of the list, they give
\[
\begin{array}{c|rrrr}
 m\bmod 4&0&1&2&3\\\hline
 B(C_m)&0&1&0&1\\
 L(C_m)&1&1&0&0.
\end{array}
\]
A linear combination whose value in the indicated column is zero therefore descends to $T_{m+1}$. Its restriction to $Q_{m+1}$ is independent of the chosen order, and it vanishes on the image $U_{m+1}$ of the third derived Lie ideal.
\end{lemma}
\begin{proof}
Interchanging consecutive actors $X,Y$ in the total order changes $B$ by the opposite-end test $E_{XY}$ and changes $L$ by the sum of the four-terminal matching tests
\[
   \{X,Y\}\mid\{i,j\}\qquad (i<j,\quad i,j<X,Y),
\]
where $i,j$ are actors. To see the second assertion, use the paths from Lemma~\ref{gr:detector}. Two paths cover all internal vertices of a comb only if they arise by cutting an internal edge. Since all four terminals are actors, the selected ones are $a,d$ at the ends and $w_j,w_{j+1}$ beside the cut. The matching test takes value one when its induced pairing differs from the prescribed one, equivalently when $X,Y$ lie on opposite sides. With the two other actors smaller, this is exactly the condition for the corresponding comparison in $L$ to change. Thus each change of order adds a sum of decorated pairing tests. For $m=3$ the sum defining $L$ is empty, and $E_{XY}$ vanishes on the sum of all six orders. It follows that the values of $B,L$ on relations and on representatives of $Q_{m+1}$ are independent of the total order.

A nonempty context fixes at least one end of the actor list. Declare that end largest in the total order. Both functionals are then constant on the terms of the cubic sum, whose cardinality is even. For a full cubic, choose the order in which the starting list is $1,\ldots,m$. To evaluate $B$, fix the first entry $a$ of the first subsequence and the last entry $d<a$ of the third. If the middle subsequence may be empty, there are $2^{m-a+d-1}$ allocations, since all entries strictly between $d$ and $a$ must lie in the middle. This count is odd only for $(a,d)=(m,1)$. The middle subsequence is empty in exactly one allocation when $a=d+1$, and in none otherwise. Removing these cases gives parity $1+(m-1)=m\bmod2$.

When $X,Y$ are the two smallest actors, interchanging them leaves $L$ unchanged. Let $j$ replace the smallest actor of a shorter list by the consecutive string $XY$. For lists of length at least three,
\[
 B(jw)=B(w),\qquad L(jw)=L(w)+B(w).
\]
For an interior insertion, the additional cut within $XY$ contributes $B(w)$. For insertion at the left or right end, the additional interior cut contributes zero or one, respectively. All earlier comparisons keep their values. In the full increasing cubic on $m+1$ actors, allocations placing the smallest two in different subsequences occur in pairs with equal $L$-values. Allocations placing them together give $jC_m$. Hence $L(C_{m+1})=L(C_m)+B(C_m)$, and the initial value $L(C_3)=0$ gives the table.

By Jacobi and symmetry a spanning set of the multilinear third derived ideal consists of brackets $[[A,P],[Q,R]]$ on disjoint names with $l$ in $A$ and all four subbrackets of length at least two. Write $A$ in combs starting at $l$. For each resulting nonempty actor prefix $v$ the full list expression becomes
\[
   vPQR+vPRQ ,
\]
where $P,Q,R$ are the corresponding associative Lie polynomials. Each has augmentation zero and is invariant under reversal of its words. With the first actor fixed, $B$ ignores at least one entire factor and hence gives zero. A cut contributing to $L$ likewise gives zero unless the positions beside the cut and the final position meet all three factors. The only possible cuts are between $P,Q$ in $vPQR$ and between $P,R$ in $vPRQ$. Their sums agree, since reversal of the words of $Q,R$ exchanges their first and last letters and the maximum on the right of the cut is symmetric. These contributions cancel, proving the assertion for $U_{m+1}$.
\end{proof}

For the two smallest actors, $L$ vanishes on the symmetrization image and $B$ takes a symmetrized list to the opposite-end indicator of the original list. Thus, for $m\equiv1\pmod4$, the descended test $L+B$ annihilates every adjacent bracket insertion and has value one on an opposite-end symmetrization. For $m\equiv2,3\pmod4$, $L$ descends, vanishes on symmetrizations, and gives the value of $L+B$ on the shorter list after consecutive insertion of the smallest pair.

\section{The presentation with a common full cubic}
Let $n\ge4$ and $m=n-1$. In the space of formal lists on $m$ actors, impose all cubic sums with a nonempty context and all differences $C_m(w)+C_m(w')$ between full cubic sums. Denote the quotient by $T_n^+$ and the common class of the full cubic sums by $c_n$. Thus
\[
  T_n=T_n^+/\langle c_n\rangle,\qquad
  Q_n^+=\ker(T_n^+\to W_n).
\]
Set $T_3^+=T_3$ and $c_3=0$ for the initial case of consecutive insertion. Two actors admit no allocation to three nonempty parts. In higher arity the common class $c_n$ can also vanish. The subspaces $S^+,J^+,K^+$ of $T_n^+$ are defined by the same lists as $S,J,K$ in $T_n$. For a transposition $\tau$ write $S_\tau^+=(1+\tau)T_n^+$.

\begin{lemma}\label{fb:lem:plusmodel}
All terminal permutations act on $T_n^+$, fixing $c_n$. Each terminal split is well defined from the ordinary $T_{n-1}$ into $T_n^+$. In the corresponding unital list algebra use the ordinary presentation on proper supports and $T_n^+$ on full support. For any group word $h$ in the distinguished units,
\[
       (h-1)^3=\epsilon(h)c_n,\qquad
       \epsilon(h)=\prod_{i=1}^m (\#_i h\bmod 2),
\]
where $\#_i h$ is the number of occurrences of the $i$th unit. In particular the right side is annihilated on either side by any element with zero constant term.
\end{lemma}
\begin{proof}
In the formal space of binary multilinear Lie brackets modulo alternation and Jacobi, the combs with a fixed initial input form a basis. The relations defining $T_n^+$ span exactly the subspace obtained by single terminal splits of universal relations in arity $n-1$. Indeed, splitting the initial input or the output adds one context letter on the left or right. Splitting an actor of a cubic sum gives the difference of the sums whose defining lists contain the two new actors consecutively in opposite orders. Allocations to different subsequences cancel, and the remaining terms insert the bracket at that actor. Splitting an actor in a context preserves the context. Conversely, a nonempty context can be shortened by removing an outer letter, and consecutive interchanges connect all orders of a full cubic. This proves the description and the existence of the split maps. Terminal invariance in the shorter universal space, as in Theorem~\ref{gr:kernel}, makes this subspace invariant under terminal permutations. The projection onto $T_n$ therefore has invariant kernel $\langle c_n\rangle$. Since the field has two elements, every terminal permutation fixes $c_n$.

In the unital algebra, repeated letters annihilate a monomial, and multiplying a proper-support relation by a nonempty context gives another imposed relation. Each generator unit is its own inverse. In the expansion of the cube, choose nonempty subsequences from three copies of the ordered list of unit occurrences. For a fixed support, first choose one occurrence of each of its labels. The sum over allocations of these occurrences is the cubic sum in their induced order. It vanishes on proper support and equals $c_n$ on full support. The number of full-support choices has parity $\epsilon(h)$, as asserted.
\end{proof}

\subsection{Interchange in the enlarged presentation}

For an actor transposition $\tau=(X\ Y)$, let $F_\tau=\phi(T_{n-1})\le T_n^+$, where $\phi$ replaces a shorter input by $[X,Y]$. The following description applies for $n\ge5$.
\begin{lemma}\label{fb:lem:plus}
The split image $F_\tau$ is isomorphic to $W_{n-1}$ and disjoint from $Q_n^+$. In $T_n^+$ one has
\[
 (1+\tau)t\equiv E_{XY}(t)e_\tau\pmod {F_\tau},
\]
with $e_\tau$ the symmetrization of any list with $X,Y$ at opposite ends. The space $Q_n^+$ is fixed pointwise by all terminal permutations. For odd $n$, $Q_n^+\cap S_\tau^+=0$.
\end{lemma}
\begin{proof}
By Theorem~\ref{fb:thm:onesplit}, splitting a member of $Q_{n-1}$ into $T_n^+$ gives a multiple of $c_n$. The source is fixed by terminal permutations, as is $c_n$, so all choices of split terminal have the same value. For odd $n$ this common value is zero because the output split is the sum of an even number of input splits. For even $n$ choose $X,Y$ as the two smallest actors. The test $B$ vanishes on bracket insertions into adjacent positions and satisfies $B(c_n)=1$ by Lemma~\ref{fb:lem:cubic-test}. Hence the split again vanishes. Injectivity on the pairing quotients gives both assertions about $F_\tau$.

To extend the interchange formula of Lemma~\ref{gr:rec} to $T_n^+$, we track the additional cubic term. In the algebra of Lemma~\ref{fb:lem:plusmodel}, put $A=H-1$ for a group word $H$ avoiding the distinct actors $U,V$. Write $P=UV+VU$, $L_T=UTV+VTU$, $D_A(T)=A^2T+ATA+TA^2$ and $\{T,P\}=TP+PT$. The required identities are
\begin{align}
 D_A(UV)&=\Sigma(A,U,V)+\epsilon(H(1+U)(1+V))c_n,\label{fb:eq:deviate}\\
 L_{A^2}&=\{A^2,P\}.\label{fb:eq:squarecross}
\end{align}
Indeed $A^3=D_A(U)=D_A(V)=0$ by the proper norms, giving
$L_{A^2}=AL_A+A^2P=L_A A+PA^2$. Expand the cube for $H(1+U)(1+V)$ and multiply by $H^{-1}$ on the left. The result is
\[
 D_A(UV)=\Sigma(A,U,V)+\{A^2,P\}+L_{A^2}+\epsilon c_n .
\]
By symmetry $D_A(P)=0$. With $H$ replaced by $H^2$ the correction vanishes, giving $D_{A^2}(UV)=A^2UVA^2=\{A^2,P\}+L_{A^2}$. Denote this expression by $D$. Multiplying the preceding expansion by $A^2$ on the left yields $D=A^2PA+A^2L_A$. But $A^2L_A=AL_{A^2}=A(D+\{A^2,P\})=APA^2$. Thus $D=A D_A(P)=0$, proving both claims.

Modulo $F_\tau$ impose $XY=YX$. The full-support part of the extra ideal is exactly the span of insertions of $XY+YX$. Fix a third actor $Z$ and take $H$ avoiding all three. Put $f(T)=XTY+YTX$, $L=f(A)$. Then $AL=LA=f(A^2)=0$ by~\eqref{fb:eq:squarecross}, and $f(Z)=0$ by the proper three-actor relation. For any ordering $T,U,V$ of $X,Y,Z$, subtract~\eqref{fb:eq:deviate} from its version with $A$ replaced by $A+T+AT$. Since $\Sigma(T,U,V)=0$ by the proper three-actor relation, the expression
\[
 R(T,U,V)=\Sigma(AT,U,V)+\Sigma(A,T,UV)+\Sigma(A,AT,UV)
\]
has the same correction $\epsilon(H(1+X)(1+Y)(1+Z))c_n$ for all permutations. In particular the corrections cancel in $R(X,Z,Y)+R(Y,Z,X)$. Setting $P_1=f(AZ)$, $P_2=f(ZA)$, expansion gives
\[
 0=AP_1+AZL+LZ+P_1+P_2 .
\]
Here the discarded terms are $A^2 f(Z)+A f(Z)A+f(Z)A+Z f(A^2)+ZLA$. For $A'=(1+Z)H-1$ one has $(A')^2=A^2+AZ+ZA+A^2 Z$ by $D_A(Z)=0$. By~\eqref{fb:eq:squarecross}, $f((A')^2)=0$. Hence $P_1+P_2=f(A^2 Z)=AP_1$ by $D_A(X)=D_A(Y)=0$ and $f(Z)=0$. This gives $LZ=AZL$. Reversing, with the reversed $H$ as starting word, gives $ZL=LZA$. Therefore $LZ=ALZA=0$ and $ZL=0$.

Every nonempty monomial between $X,Y$ is a sum of elements $H-1$ of the indicated kind. Thus every symmetrization vanishes modulo $F_\tau$ except possibly those with $X,Y$ at opposite ends. The latter all have the same class by the change of initial letter in the proof of Lemma~\ref{gr:rec}. Indeed, in $[l,X,a_1,\ldots,a_s,Y]$ choose $a_i$ as the initial letter and expand the preceding subtree. Only its unique associative term beginning with $X$ contributes. This moves $a_i$ to the front of $(l,a_1,\ldots,a_s)$ and preserves the order of the other letters. These moves generate all permutations of the list.

Since $E_{XY}$ factors through $W_n$, the interchange difference of an element of $Q_n^+$ lies in $F_\tau\cap Q_n^+=0$. Conjugation by terminal permutations gives pointwise invariance under every terminal transposition. For odd $n$, if $(1+\tau)t\in Q_n^+$, the functional $\Psi$ from the proof of Lemma~\ref{gr:detector} gives $E_{XY}(t)=0$, since $\Psi(1+\tau)=E_{XY}$. The interchange formula then places $(1+\tau)t$ in $F_\tau\cap Q_n^+=0$.
\end{proof}

\begin{lemma}\label{fb:lem:insertplus}
For $n\ge5$ consecutive insertion of $XY$ in place of one shorter actor gives
\[
 j:T_{n-1}^+\longrightarrow J^+/S^+,qquad j(c_{n-1})=c_n\bmod S^+.
\]
Every member of $Q_n^+$ is congruent modulo $S^+$ to $j(f)$ for some $f\in Q_{n-1}^+$, and $\ker j\le Q_{n-1}^+$.
\end{lemma}
\begin{proof}
The allocation argument of Theorem~\ref{fb:thm:dim} applies both to proper relations and to differences of full norms. Thus $j$ is well defined, carries $c_{n-1}$ to $c_n$ modulo $S^+$, and maps onto $J^+/S^+$ by the definition of $J^+$. In particular $c_n\in J^+$, so Theorem~\ref{fb:thm:gap} gives $Q_n^+\le J^+$. Applying $1+\tau$ to any representative of $j(f)$ gives the split of the ordinary projection of $f$. If that representative lies in $Q_n^+$, its interchange difference is zero. Lemma~\ref{fb:lem:plus} then implies $f\in Q_{n-1}^+$. Taking the zero representative gives the assertion for $\ker j$.
\end{proof}

\begin{lemma}\label{fb:lem:even-b}
If $m=n-1\ge4$ is even, $B$ vanishes on $Q_n$ and on its full
inverse image $Q_n^+$ in the enlarged presentation.
\end{lemma}
\begin{proof}
By the cubic table, $B$ descends to $T_n$. Let $X<Y$ be the two smallest actors. Extend the order to the terminals by taking the initial input $l$ first and the output $o$ last. Let $\Psi$ be the sum of the four-terminal tests $\{X,i\}\mid\{Y,j\}$ over $i<j$ outside $X,Y$. Since $n$ is odd, Lemma~\ref{gr:detector} shows that $\Psi$ evaluates the $(X\ Y)$-symmetrization of a list at its original opposite-end indicator. The same holds for $B$, so $B+\Psi$ vanishes on $S$.

Write $j_Z$ for replacement of the smallest actor $Z$ in a
shorter list by $XY$. We claim
\[
  (B+\Psi)(j_Z w)=\mathbf1_{Z\text{ last in }w}.
\]
For the contributing four-terminal tests, first suppose that $X,Y$ belong to different paths. The cut separates them, and if $i$ is the other endpoint on the left and $j$ the other endpoint on the right, the value is $\mathbf1_{i>j}$. For interior $XY$, the sum over the outer endpoints equals $B(j_Z w)$, since $l$ is least and $o$ is greatest. If $XY$ meets an end, the nearer outer endpoint must be $l$ on the left or $o$ on the right, so this sum vanishes. If $X,Y$ lie on the same path, $XY$ must meet an end and the cut must be adjacent to the segment. The other path covers at least two vertices. Its outer endpoint has two choices, each contributing one, and these cancel. Thus $B+\Psi$ is zero for interior $XY$. For $XY$ at the left or right end its value is $B(j_Z w)$, respectively zero or one, since $X,Y$ are the two least actors. This gives the displayed formula.

By Theorem~\ref{fb:thm:gap}, every $q\in Q_n$ has a representative $q=j_Z f+s$ with $s\in S$. Applying $1+(X\ Y)$ places the bracket insertion of $f$ at $Z$ in $Q_n$. Injectivity of splitting on the pairing quotients gives $f\in Q_{n-1}$. The last-position indicator on shorter lists is the opposite-end test for $l,Z$, so it vanishes on $f$ (in case $n=5$, this also follows from $Q_4=0$). Since $\Psi(q)=0$, the displayed formula yields $B(q)=0$.
\end{proof}

\subsection{An injective scalar test in odd arity}

For a terminal transposition $\tau$, write $D_\tau=1+\tau$ and $S_\tau^+=D_\tau T_n^+$. Let $F_\tau\subset S_\tau^+$ denote the image of the split into the two terminals interchanged by $\tau$. The next two lemmas determine how $Q_n^+$ meets sums of split images and sums of symmetrization images.

\begin{lemma}\label{fb:lem:two-images}
Suppose $n\ge7$ is odd. For disjoint actor
transpositions $\tau=(a\ b)$ and $\rho=(x\ y)$ one has
\[
 Q_n^+\cap(F_\tau+F_\rho)=0 .
\]
\end{lemma}
\begin{proof}
Denote the split operators by $\phi_\tau,\phi_\rho$, with arity
specified by the argument. Suppose $\phi_\rho(g)$ has the same
pairing tests as some element of $F_\tau$. Here $g\in T_{n-1}$
uses an actor $z$ to be split into $[x,y]$. It suffices to show
that $\phi_\rho(g)$ belongs to $S_\tau^+$, since this subspace
injects into $W_n$ by Lemma~\ref{fb:lem:plus}.

Let $S,J,K$ refer to $a,b$ in $T_{n-1}$. On $K$, contraction by the undecorated pair $a,b$ realizes the quotient $p:K\to W_{n-3}$ with kernel $J$ from Theorem~\ref{fb:thm:gap}. More precisely, extension by this pair of any decorated test on the smaller space gives its value on $p(g)$. This follows by evaluating on the symmetrized and adjacent lists in $J$ and on the representatives $s(w)$ of $K/J$. For $g\in K$, contraction commutes with splitting at $z$. Indeed, in a representative $s(w)$ one may insert $a,b$ around an actor distinct from $z$, while splitting preserves the defining lists in $J$.

To show that $g\in K$, let $P$ be the extension of the path tests in the arity-$(n-2)$ functional $\Psi_{xy}$ by the undecorated pair $a,b$, as in the proof of Lemma~\ref{gr:detector}. Symmetry gives $P(F_\tau)=0$. If $g\in K$, commutation with contraction gives $P(\phi_\rho(g))=0$, since $\Psi_{xy}$ annihilates the split image in arity $n-2$. Indeed, a split is $D_\rho$ applied to adjacent lists, and in this odd arity $\Psi_{xy}D_\rho=E_{xy}$.

To compute the remaining value of $P\phi_\rho$, take a comb
having $a,b$ at opposite ends, with $z$ an interior actor.
We recall the path realization used in the proof of Lemma~\ref{gr:detector}. The
color space decomposes orthogonally as the line on
$v=e_1+e_2+e_3$ and the alternating plane $C=v^\perp$.
The vertex bracket of two vectors in $C$ is their inner
product times $v$. In each term $\{x,i\}\mid\{y,j\}$ of
$\Psi_{xy}$, prescribe at $x,i$ two vectors of $C$ with inner
product one and contract $y,j$ by the inverse form of $C$.
The split therefore leaves the value $v$ at $z$ and two
prescribed vectors of inner product one at $i,j$. The pair
$a,b$ contracts by the inverse form of the whole color space.
Its line part gives $E_{ij}$ on the original comb. Summed over
$i,j$ outside $a,b,z$ this gives one, using the other terminal
at each end. Its plane part gives the four-terminal test
$\{a,b\}\mid\{i,j\}$. Each cut between consecutive internal
vertices contributes once, with $i,j$ the other two endpoints
of the covering paths. Omit the two cuts beside $z$ because
$z$ cannot be chosen. This leaves $n-3-2$ cuts, an even number.
Hence $P\phi_\rho$ is one on this comb. Since $T_{n-1}/K$ is
one-dimensional, its kernel is exactly $K$.

The assumed equality of pairing tests now gives $g\in K$. Every test extended by the pair $a,b$ vanishes on $\phi_\rho(g)$, so $\phi_\rho p(g)=0$ in $W_{n-2}$. Injectivity of the split on pairing quotients implies $p(g)=0$, hence $g\in J$. We also have $D_\tau\phi_\rho(g)=0$ in $W_n$, and thus $D_\tau g=0$ in $W_{n-1}$. Write $g=j(f)$ modulo $S$ by consecutive insertion of $a,b$ from $T_{n-2}$. Then $\phi_\tau(f)=0$ in $W_{n-1}$, so $f\in Q_{n-2}$. On formal lists, inserting $a,b$ commutes with splitting $z$ into $[x,y]$. By Lemma~\ref{fb:lem:plus}, $\phi_\rho(f)=0$ already in $T_{n-1}^+$. Lemma~\ref{fb:lem:insertplus} therefore makes its consecutive insertion zero modulo $S_\tau^+$. The split at $z$ also takes $S$ into $S_\tau^+$, proving $\phi_\rho(g)\in S_\tau^+$.
\end{proof}

\begin{lemma}\label{fb:lem:cubic-pairs}
For odd $n\ge5$ and disjoint actor transpositions $\tau,\rho$,
\[
 Q_n^+\subset S_\tau^++S_\rho^+ .
\]
\end{lemma}
\begin{proof}
Consider the quotient of $T_n^+$ by the interchange differences within each of two disjoint triples of actors. In the next formula, $X$ and $Y$ indicate the respective triples, and successive occurrences within a triple denote distinct labels. For every list $w$ of the remaining actors, including the empty list, the following relation holds.
\begin{equation}\label{fb:eq:two-triples}
 X^2wY^3X+XwY^3X^2+Y^2wX^3Y+YwX^3Y^2=0 .
\end{equation}
The exponents specify the numbers of positions occupied by the two triples.

The verification uses only proper-support relations. In the calculation of Theorem~\ref{fb:thm:gap}, put $A=h-1$ for a word $h$ on the nondistinguished actors. Through rank five the numbers of retained columns are $6,16,40,99,239$, and each relation omits at least one of the six marks. In rank six the $6\cdot3\cdot239=4302$ columns consist of a reduced five-mark prefix, the final mark, and one of $1,A,A^2$. The rows identify neighboring labels within either triple, with prefix reduction after interchange. They also include the rank-five pivot relations multiplied on the left by the remaining mark. For these latter rows it suffices to choose the first mark of either triple as multiplier and distribute the other five among the positions in all orders preserving the order within each triple. The rows have rank $4250$. The left side of~\eqref{fb:eq:two-triples} has zero remainder for both $w=1$ and $w=A$. \certprog{7} in Section~\ref{fb:certificate} records the binary elimination. No norm on all six marks enters. For nonempty $w$, substituting its ordered product of involutory units for $h$ and projecting onto full actor support gives the asserted identity.

Consecutive insertion of two actors in place of one sends $c_{r-1}$ to $c_r$ modulo their interchange differences. Indeed, allocations to different subsequences cancel in pairs, both for a single full cubic and for a difference of two such cubics. The operation therefore respects the enlarged presentations, and interchanges on disjoint actors commute with it. In arity five, $Q_5=0$ gives $Q_5^+=\langle c_5\rangle$. Starting from the zero cubic on two actors and replacing each actor by one of the two specified pairs gives $c_5$ modulo the two interchange images, proving the inclusion in the base case.

For the induction step, let $q\in Q_n^+$. Applying Lemma~\ref{fb:lem:insertplus} twice gives $d\in Q_{n-2}^+$ such that $q$, modulo $S_\tau^++S_\rho^+$, is obtained by replacing two actors $u,v$ of $d$ by the consecutive pairs of $\tau,\rho$, respectively. Indeed, the second insertion preserves the interchange differences in the first pair modulo the differences in the second pair.

Choose two more shorter actors $x,y$. By induction,
$d$ is a sum of symmetrizations in $(u,x)$ and $(v,y)$.
By interchange in the enlarged presentation, modulo the
two split images it is therefore a linear combination of
\[
  uwvyx+xwvyu,\qquad vwuxy+ywuxv ,
\]
where $w$ lists the remaining actors. To see that the coefficients agree, choose the two pairs consecutive in the total order defining $B$. The functional $B$ vanishes on each split image and takes value one on each displayed sum, while $B(d)=0$ by Lemma~\ref{fb:lem:even-b}.

Replace $u$ by two consecutive new actors and $v$ by
two more. Group the former two with $x$ in a triple $X$,
and the latter two with $y$ in a triple $Y$. Modulo all
interchanges within each triple the two split images go to
zero, because the replacements of $ux+xu$ and $vy+yv$
vanish there. The sum of the two displayed expressions
becomes~\eqref{fb:eq:two-triples}. Hence $q$ vanishes in
these coinvariants.

Let $e$ be the averaging operator for the order-nine group $A_3\times A_3$ on the triples. By Lemma~\ref{fb:lem:plus}, $e(q)=q$. The operator commutes with both symmetric groups, and all transpositions of either triple agree on its image, since they lie in the same coset of $A_3$. Thus $e$ carries the sum of all interchange images into $S_\tau^++S_\rho^+$, proving the claim.
\end{proof}

\begin{lemma}\label{fb:lem:cubic-zero}
For every odd $n\ge5$, $L$ is injective on $Q_n^+$.
In particular $Q_n=0$ if $n\equiv1\pmod4$, and
$c_n=0$ if $n\equiv3\pmod4$.
\end{lemma}
\begin{proof}
For $n=5$, $Q_5=0$ and $L(c_5)=1$. Let $n\ge7$ and take $q\in Q_n^+$ with $L(q)=0$. By Lemma~\ref{fb:lem:cubic-pairs} we may write $q=D_\tau f+D_\rho g$, with $\tau=(a\ b)$ and $\rho=(x\ y)$. Order the actors so that $a,b,x,y$ are the first four, in that order. Lemma~\ref{fb:lem:cubic-test} yields
\[
 0=L(q)=M(g),
 \qquad M=\{a,b\}\mid\{x,y\},
\]
since $LD_\tau=0$ and $LD_\rho=M$. Let $\Psi_{ab}$ be the test from the proof of Lemma~\ref{gr:detector}, with $x,y$ consecutive in the order on the other terminals. Then $\Psi_{ab}D_\tau=E_{ab}$ and $\Psi_{ab}D_\rho=M$. Indeed, terms involving exactly one of $x,y$ cancel in pairs, and the two cross matchings on $a,b,x,y$ sum to $M$. Every pairing test vanishes on $q$. Since $M(g)=0$, this gives $E_{ab}(f)=0$. The identity $B(q)=E_{ab}(f)+E_{xy}(g)=0$ then gives $E_{xy}(g)=0$. By the interchange formula, $q\in F_\tau+F_\rho$, so $q=0$ by Lemma~\ref{fb:lem:two-images}. The assertions for the two residue classes follow from the values of $L(c_n)$ in Lemma~\ref{fb:lem:cubic-test}.
\end{proof}

\subsection{A kernel for consecutive insertion}\label{fb:sec:jkernel}

\begin{lemma}\label{fb:lem:jkernel}
Let $m=n-1\ge6$ be even. If $c_{n-2}=0$ in $T_{n-2}^+$,
there exists $f\in Q_{n-1}^+$ with $B(f)=1$ such that
consecutive insertion takes $f$ to zero in $T_n^+/S^+$.
\end{lemma}

\begin{proof}
Let $N$ be the merged actor in the source and $X,Y$ its replacements in the target. The map $j$ replaces $N$ by $XY$. In target formulas we also use $N$ as an abbreviation for $XY$. Fix a total order on the source actors with $N$ smallest.

First define an operation $t$ on the formal lists on the $m-2$
actors other than $X,Y$. At any one actor $Z$, replace it by
\[
 U_Z=XZY+NZ+ZN .
\]
This operation has the same value in $T_n^+/S^+$ at every insertion position. Indeed, in any context completing the list we have $U_Z W=Z U_W$. To verify this, apply the four-actor identity $\Sigma(WX,Y,Z)+\Sigma(W,X,YZ)=0$ from the proof of Lemma~\ref{gr:local}, where $\Sigma$ is the sum of the six ordered products. Since $m>4$, this identity occurs in a proper context. Modulo the $X,Y$ interchange differences, its left side reduces to $XZYW+ZXWY+NZW+ZWN$, as required. Insertion in a nonempty context now shows that $t$ annihilates every proper cubic relation.

For each full formal cubic sum on the smaller set, we claim that there is an $F$ satisfying
\begin{equation}\label{fb:eq:odd-preimage}
 t(C_{m-2}(wTZ))=j(F),\qquad B(F)=1 ,
\end{equation}
with equality in $T_n^+/S^+$. Here $T,Z$ are the last two actors of the defining list. Put $1+A=\prod_{i\in w}(1+X_i)$ in list order, $H=A+T+AT$, and $D_H(V)=H^2V+HVH+VH^2$. The component containing $Z$ in the norm for $wTZ$ is $(1+H)D_H(Z)$. Since $1+H$ is invertible, the shorter norms force every proper-support component of $D_H(Z)$ to vanish. Thus the full component of $H D_H(Z)$ is a sum of proper relations and is annihilated by $t$. Only the terms containing $T$ in $D_H(Z)$ contribute on full support. These terms form $\Sigma(A,T+AT,Z)$ because repetitions of $T$ vanish. Inserting at $Z$ therefore identifies the left side of~\eqref{fb:eq:odd-preimage} with the full-support component of $\Sigma(A,T+AT,U_Z)$.

To evaluate this component we use the local identity
\begin{equation}\label{fb:eq:jk-local}
 \big[\Sigma(A,T+AT,U_Z)\big]_{\rm all}
   =c_n+j\big([P]_{\rm all}\big)\pmod{S^+},
\end{equation}
where on the right $P$ uses the merged actor $N$ and is
\begin{align*}
 P={}&NZAT+NAZT+ZTAN+ZATN+TNAZ+TANZ\\
    &{}+NTAZA+ZNTAA+AZATN+AATNZ .
\end{align*}
Here the subscript selects the full-support component on the relevant actor set. We verify the local identity at the end of the proof.

Every order of the full cubic on $m-1$ actors represents $c_{n-1}$. Insertion of consecutive $XY$ gives $j(c_{n-1})=c_n$ modulo $S^+$ because allocations to different subsequences cancel in pairs. Thus take $F=c_{n-1}+[P]_{\rm all}$. Lemma~\ref{fb:lem:cubic-test} gives $B(c_{n-1})=1$. In $P$ the six terms linear in $A$ cancel in pairs under $B$. The term $NTAZA$ contributes zero, while $AZATN$ contributes one for each of an even number of ordered bipartitions of $w$. For the other two terms, $A^3=0$ and inversion of $1+A$ give $[A^2]_{\mathrm{supp}(w)}=w+\bar w$. Writing $a,b$ for the ends of $w$, the two comparisons with $Z$ in $ZNTAA$ are complementary to those in $AATNZ$. Hence $B([P]_{\rm all})=0$, proving~\eqref{fb:eq:odd-preimage}.

In the presentation of $T_{n-2}^+$, the hypothesis $c_{n-2}=0$ means that some odd sum of formal full cubics is a sum of proper relations. Applying $t$ gives zero. The sum $f$ of the corresponding elements $F$ in~\eqref{fb:eq:odd-preimage} thus satisfies $j(f)=0$ and $B(f)=1$. Applying $1+(X\ Y)$ to the insertion and passing to the ordinary $T_n$ annihilates $S^+$ and gives the split of the ordinary image of $f$. Injectivity on the pairing quotients implies $f\in Q_{n-1}^+$.

\medskip
\noindent\emph{Verification of~\eqref{fb:eq:jk-local}.}
The four-mark calculation in Section~\ref{fb:certificate} (\certprog{7}) uses the prefix reduction of Theorem~\ref{fb:thm:gap}, with the full cubic retained. In the unital squarefree algebra on the target actors, impose all proper-support norms and the differences of full cubic sums. By Lemma~\ref{fb:lem:plusmodel}, the norm of a group word is $c_n$ times the product of its individual occurrence parities. Each choice of one occurrence of every actor contributes the common full cubic and all proper-support components vanish. A positive-degree multiple of $c_n$ vanishes by repetition.

The symbol $A$ remains formal, with $A^3=0$ because the actors of $w$ form a proper support. All norms vanish through rank three on the marks $X,Y,Z,T$. In rank four let $r_z$, $0\le z\le3$, denote the component containing all four marks in the norm of $(1+X)(1+Y)(1+Z)(1+T)(1+A)^z$. Substitution for $A$ gives $r_0=r_2=0$ and $r_1=r_3=c_n$ by the parity rule. The imposed rows are therefore $r_0,r_2,r_1+r_3$, the differences between $r_1$ and its mark permutations, its left and right multiples by $A$, and its difference on conjugating one mark by $1+A$. This conjugation preserves occurrence parities, and a repeated conjugated mark still makes a product vanish. These observations justify closure under permutations, the two multiplications, and conjugation differences in every rank. Equivalently, the substituted rows hold for all individual conjugates of the four marks by powers of $1+A$, and each of the operations preserves that property.

In ranks one through four the column counts are $9,36,144,480$, of which binary elimination retains $6,16,40,100$, respectively. In the final space the $X,Y$ interchange differences of the retained words have rank $41$. The remainder of $\Sigma(A,T+AT,U_Z)+r_1+P|_{N=XY}$ modulo their span is zero. Projection onto full support gives~\eqref{fb:eq:jk-local}.
\end{proof}

\section{Separation and exact dimensions}

\begin{theorem}\label{fb:thm:sep}
For $n\ge4$ the two tests $B,L$ separate $Q_n^+$.
For $n\ge6$ the following table gives the exact dimensions
and a functional separating $Q_n$ when it is nonzero.
\[
\begin{array}{c|cccc}
 n\bmod4 &0&1&2&3\\\hline
 \dim Q_n^+ &2&1&2&1\\
 \dim\langle c_n\rangle &1&1&1&0\\
 \dim Q_n &1&0&1&1\\
 \text{test on }Q_n &L&-&B+L&L
\end{array}
\]
In particular $Q_n\cap U_n=0$ for all $n\ge2$.
\end{theorem}
\begin{proof}
The binary enumeration in Section~\ref{fb:certificate} (\certprog{7}) gives $Q_2=Q_3=Q_4=0$, and Theorem~\ref{fb:thm:dim} gives $Q_5=0$. For $n=4,5$, separation now follows from the cubic table in Lemma~\ref{fb:lem:cubic-test}. For every odd $n\ge5$, Lemma~\ref{fb:lem:even-b} gives $B=0$ on $Q_n^+$ and Lemma~\ref{fb:lem:cubic-zero} gives injectivity of $L$ there.

Take $X,Y$ to be the two smallest actors and use them for consecutive insertion at the smallest actor of the shorter list. For $q\in Q_n^+$, Lemma~\ref{fb:lem:insertplus} supplies $f\in Q_{n-1}^+$ with $q\equiv j(f)\pmod{S^+}$. Since $L$ vanishes on $S^+$, the insertion rule gives
\begin{equation}\label{fb:eq:LR}
                 L(q)=L(f)+B(f).
\end{equation}
For even $n\ge6$, suppose that $B(q)=L(q)=0$. The source has odd arity, so $B(f)=0$. Equation~\eqref{fb:eq:LR} gives $L(f)=0$, whence $f=0$. Thus $q=(1+\tau)t$ for $\tau=(X\ Y)$, and $E_{XY}(t)=B(q)=0$. By Lemma~\ref{fb:lem:plus}, $q$ lies in the split image, which meets $Q_n^+$ trivially. This proves separation. In even arity the full cubic is nonzero because $B(c_n)=1$. Together with the odd-arity conclusions, the cubic table gives the dimension of $\langle c_n\rangle$. Quotienting by this space gives the stated upper bounds and the indicated tests on $Q_n$. Since each of these tests annihilates $U_n$, Lemma~\ref{fb:lem:cubic-test} also gives $Q_n\cap U_n=0$.

For the matching lower bounds, fix $h\ge2$ and take $n=4h+1$. The element $c_n$ is nonzero, and $Q_n^+\cap S^+=0$ by Lemma~\ref{fb:lem:plus}. Thus $j(c_{n-1})=c_n\bmod S^+$ is nonzero. On the other hand, $c_{n-2}=0$, so Lemma~\ref{fb:lem:jkernel} gives a nonzero $f_0\in Q_{n-1}^+\cap\ker j$. It is independent of $c_{n-1}$, proving $\dim Q_{4h}^+=2$. In this arity $S^+$ meets the two-dimensional space in dimension at most one by Lemma~\ref{fb:lem:plus}. Lemma~\ref{fb:lem:insertplus} therefore gives $\dim Q_{4h-1}^+\ge1$. In arity $4h-1$ the intersection with $S^+$ is zero, so insertion from $Q_{4h-2}^+$ has nonzero image. Its kernel contains the nonzero element $c_{4h-2}$, since $c_{4h-1}=0$. Thus $\dim Q_{4h-2}^+\ge2$. As $h$ varies, these bounds give all the remaining entries.

\end{proof}

\begin{corollary}\label{fb:pell}
Let $P(n)$ be the Pell numbers, with $P(0)=0$, $P(1)=1$ and
$P(n)=2P(n-1)+P(n-2)$. In every arity $n\ge3$,
\[
  b_n=\lceil P(n)/2\rceil-1,\qquad
  t_n=b_n+\mathbf 1_{n\ge6,\ n\not\equiv1\ ({\rm mod}\ 4)} .
\]
The leading coefficient of $t_n$ in the normalization $(1+\sqrt2)^n$
is $1/(4\sqrt2)$.
\end{corollary}
\begin{proof}
For $n\ge6$, consider the four successive quotients of the enlarged filtration. First, $\dim S^+=b_{n-1}+1$ by Lemma~\ref{fb:lem:plus}, since $B$ distinguishes an opposite-end symmetrization from the split image. Second, $\dim J^+/S^+=b_{n-1}+1$. Indeed, $\ker j\le Q_{n-1}^+$, and the restriction of $j$ to $Q_{n-1}^+$ has rank one. For an even target arity its source is a line detected by $L$, with $B=0$, so~\eqref{fb:eq:LR} detects its insertion. For an odd target arity its source has dimension two and contains a nonzero kernel element, namely $f_0$ when $n\equiv1\pmod4$ and $c_{n-1}$ when $n\equiv3\pmod4$. Its image covers the line $Q_n^+$ modulo $S^+$. Finally, $c_n\in J^+$, so Theorem~\ref{fb:thm:gap} gives dimensions $b_{n-2}$ and one for the last two quotients. Summing these four dimensions and subtracting $\dim Q_n^+$ gives
\[
 b_n=2b_{n-1}+b_{n-2}+1+\mathbf1_{n\ {\rm odd}} .
\]
The initial values $b_3=2,b_4=5,b_5=14$ follow from the cubic calculation in Section~\ref{fb:certificate} (\certprog{7}). The formula follows by induction, using $P(n)\equiv n\pmod2$. Finally $P(n)=((1+\sqrt2)^n-(1-\sqrt2)^n)/(2\sqrt2)$.
\end{proof}

\begin{theorem}\label{fb:saturation}
One has $\T=\M\vee(\T\cap\mathcal S_3)$.
\end{theorem}
\begin{proof}
By the definition of $\T$, it suffices to evaluate a common law of $\M$ and $\T\cap\mathcal S_3$ in each group $G\in\B$ generated by marks. On products of marks, Lemma~\ref{fb:main} expresses its value as a product of full-support factors. Each factor on $n$ labels represents a member of $Q_n$. It also lies in $P_n^{(3)}$ when evaluated in the universal group on these marks, since $P_n/P_n^{(3)}\in\T\cap\mathcal S_3$ and the factor remains a law of this variety.

The full-support part of $P_n^{(3)}$ is the image of $U_n$. To see this, begin with the family of all bracket trees, including leaves. At each step take the trees having a subtree both of whose children belong to the preceding family. Their values generate the corresponding derived subgroup. Indeed, they lie in that subgroup by normality. They generate a normal subgroup, since bracketing with a generator preserves the family, and their images force the generators of the preceding derived subgroup to commute in the quotient.

A tree with a repeated name has trivial value. Values with overlapping supports therefore commute, while interchanging values on disjoint supports introduces only brackets on their larger union, still in the same family. The third-family values may thus be collected in order of increasing support size. If every deletion of the product is trivial, restriction to a proper support shows inductively that the collected factor on that support is trivial. Only full-support trees remain, and these span the multilinear third derived ideal. By injectivity on $T_n$, the coefficient of each law factor belongs to $Q_n\cap U_n=0$. Hence every factor, and therefore the original law word, vanishes throughout $\T$.
\end{proof}

\section{A single repeated input in every weight}

Let $n\ge6$, and fix two actor labels $X,Y$ in $T_n$. Write $D_\tau=1+(X\ Y)$, and let $E=E_{XY}$ be the opposite-end test. Identifying the two inputs in a homogeneous bracket defines the specialization
$d:T_n\to\gamma_n F_{\D}(n-1)/\gamma_{n+1} F_{\D}(n-1)$.

\begin{theorem}\label{fb:thm:repeat}
One has
\[
       \ker D_\tau\cap\ker E\ \subseteq\ \ker d
                     \ \subseteq\ \ker D_\tau .
\]
In particular $d(\ker D_\tau)$ has dimension at most one,
and is zero unless $4\mid n$.
A member of $Q_{n-1}$ vanishes in weight $n$ if any
one input is taken to be a square in a group of $\D$.
The specialization of the third derived Lie space $U_n$
with one doubled input has kernel exactly
$U_n\cap\ker D_\tau$, even in any insoluble subvariety
of $\D$.
\end{theorem}
\begin{proof}
Work in the graded Lie algebra of the lower exponent-two central series of a group in $\D$. By the proof of Lemma~\ref{gr:squares}, this series agrees with $\gamma_i$ in degrees at least three. Let $A$ be the right adjoint of the common degree-one input after $X,Y$ are identified. Then $A^2$ is the right adjoint of its square in degree two, and $A^3$ acts trivially in degrees at least two.

For $m=n-1$, consider the modified insertion $t$ of Lemma~\ref{fb:lem:jkernel} on formal lists of $m-2$ actors, now with values in the ordinary quotient $T_n/S$. It replaces any actor $Z$ by $XZY+XYZ+ZXY$. Independence of position uses only a four-actor relation with context, which also applies for odd $m\ge5$. Its values lie in $K/S$, lift the insertion $s$ modulo $J$, and are annihilated by $D_\tau$ by the six-term relation. We shall use the identity
\begin{equation}\label{fb:eq:thread-br}
 t(BC+CB)=X[B,C]Y+XY[B,C]+[B,C]XY\pmod S
\end{equation}
in any surrounding context, for distinct actors $B,C$. Inserting at the first actor in both two-letter lists gives a difference from the right side of
\[
 XBYC+XCYB+XBCY+XCBY+BXYC+CXYB+BCXY+CBXY .
\]
This is $\Sigma(BX,C,Y)+\Sigma(B,X,CY)$ modulo
interchange of $X,Y$, hence zero by the local identity
established in the proof of Lemma~\ref{gr:local}.

After identification, the right side of~\eqref{fb:eq:thread-br} acts as $AHA+A^2H+HA^2$, where $H$ is the degree-two adjoint of the bracket of the inputs $B,C$. This operator gives zero in every nonempty context. With a prefix, the initial value has degree at least two. By Lemmas~\ref{gr:squares} and~\ref{gr:small}, the corresponding graded pieces are spanned by images of elements with elementary abelian normal closures. On each such closure let $A_0,H_0$ denote conjugation minus one by the common input and by the group commutator corresponding to $H$, respectively. These operators raise degree by at least one and two, respectively. Subtracting $A_0^3=0$ from $(A_0+H_0+A_0H_0)^3=0$ and retaining the terms of degree increase four gives the desired vanishing.

With a suffix, use the defining law of $\D$ whose first factor is $[y,x,x,x,z]$. Substitute $x[b,c]$ for $x$ and divide by the original value. In degree six only the change in this first factor contributes. All other factors have weight at least six, and their changes increase the weight by at least one. The change in the first factor is the sum of the three increments obtained by substituting $[b,c]$ in exactly one position of $x$. This is precisely the required identity followed by bracketing with $z$. Any further suffix preserves it. Since $m-2\ge3$, at least one of these contexts occurs. Therefore $d\,t$ annihilates each consecutive interchange difference on formal lists and hence every even sum of lists.

We next prove that $d$ annihilates $j(Q_{n-1})$ modulo $S$, where $j$ denotes consecutive insertion. Since $A^2$ is the adjoint of the square, this also proves the assertion on square inputs. If $n\equiv2\pmod4$, the source kernel is zero. If $n\equiv1\pmod4$, Corollary~\ref{fb:pell} and its proof identify the image of $Q_{n-1}^+$ under enlarged insertion with the line represented by $c_n$ modulo $S^+$. This line vanishes in the ordinary presentation, so $j(Q_{n-1})=0$ there.

In the other two residue classes let $C$ be a full formal cubic sum on the $m-2$ ordinary actors. Then
$t(C)\in J/S$, since its image under $s$ is zero.
As $D_\tau t(C)=0$, this is $j(f)$ with
$f\in Q_{n-1}$ by injectivity of the split on pairing
quotients. Moreover $L$ descends to $T_n/S$ for the
order with $X,Y$ smallest, and
\[
                  L(t(w))=L(w).
\]
Indeed insert at an interior actor $Z$. Outside the
three positions, comparisons are unchanged. At either
boundary the two comparisons seeing a smallest actor
cancel, leaving the comparison with $Z$. If this
boundary is outside the interior cuts, none of the
three comparisons there is counted. The internal
comparisons of the three orders $XZY,XYZ,ZXY$
cancel in pairs since $X,Y$ are smallest.
Thus $L(t(C))=1$ by the cubic table for $m-2\equiv0,1$.
This generates $j(Q_{n-1})$ by Theorem~\ref{fb:thm:sep}.
But $d\,t(C)=0$ since the cubic sum has even length.

Let $u\in\ker D_\tau\cap\ker E$. By Theorem~\ref{fb:thm:gap}, $u\in K$, and its image in $K/J$ is a sum of insertions $s$ of shorter brackets. In each shorter comb, choose a pair of input leaves forming a split. Taking the initial input outside this pair and $X,Y$ exhibits the split, after comb expansion, as an adjacent associative bracket. The change of initial input is valid because $J$ and $s$ modulo $J$ are independent of that choice outside $X,Y$, by the proof of Lemma~\ref{gr:rec}. Replacing $s$ by $t$ in this presentation gives a lift annihilated by both $d$ and $D_\tau$. Subtracting these lifts from $u$ leaves an element of $J\cap\ker D_\tau$. Its class modulo $S$ belongs to $j(Q_{n-1})$ and hence is also annihilated by $d$.

Conversely, polarization of the doubled input recovers $D_\tau$ in the multilinear component, which is unchanged in $\D$. This proves the second inclusion. For odd $n$ the identity $E=\Psi D_\tau$ holds, and for $n\equiv2\pmod4$ the identity $E=(B+L)D_\tau$ holds when $X,Y$ are the smallest actors. These identities give the dimension assertion. On formal representatives of $U_n$, the third-derived calculation in the proof of Lemma~\ref{fb:lem:cubic-test} gives zero for $B$ in each total order, including when $B$ alone does not descend to $T_n$. Interchanging the neighboring actors $X,Y$ therefore gives $E=0$ on $U_n$. Finally, polarizing a relation on $U_n$ in an insoluble subvariety gives an element of $Q_n\cap U_n=0$. This proves the kernel assertion for $U_n$.
\end{proof}

\subsection{Several repeated inputs}

Let $p$ be a partition of the $n$ input labels. Write $d_p$ for the degree-$n$ specialization in $\D$ that identifies the names within each block, and $N_p$ for the sum of all permutations preserving each block. Let $U_n^{(h)}$ denote the image of the multilinear component of the $h$th derived Lie ideal, so $U_n^{(3)}=U_n$. The results below concern homogeneous bracket spaces. Congruences on arities are modulo four unless otherwise stated.

\begin{theorem}\label{fb:thm:profiles}
Suppose $n\ge9$ and let $k$ be the number of nonsingleton
blocks. Then
\[
  \dim d_p(\ker N_p)\le1.
\]
It is zero if $n-k$ is even. When $k\ge1$, both bounds hold also for $d_p(N_p^{-1}(Q_n))$. For $h\ge3$ and $k\le 2^{h-2}$,
the specialization on $U_n^{(h)}$ has kernel exactly
$U_n^{(h)}\cap\ker N_p$, even in any insoluble subvariety
of $\D$. In particular this covers the third derived Lie
space with at most two repeated names.
\end{theorem}
\begin{proof}
First consider a homogeneous relation of degree $r$ with specified singleton inputs and possible repetitions among the remaining inputs. Lift its sum of brackets to a product word. Its value in the relatively free group of $\D$ lies in $\gamma_{r+1}$, so it also has a lift in $\gamma_{r+1}$ of the ordinary free group. Taking deletion differences at the specified inputs preserves its value in $\D$, since deleting any such input annihilates the original product. The resulting ordinary lift is trivial under every specified deletion.

Through any finite class this lift is a product of brackets of weights at least $r+1$ in which every specified input occurs. Indeed, in each layer the commuting support projections retain precisely such brackets. Removing a product that represents the resulting component gives the same assertion in the next layer. Replacing $b$ specified singleton inputs by squares therefore puts the lift in degree at least $r+1+b$ of the lower exponent-two series. The original relation consequently holds in degree $r+b$ after these substitutions, and remains valid under subsequent identifications of names.

A block of size at least four gives zero under $d_p$.
Indeed, the ideal generated by the degree-four elements $[y,x,x,x]$
centralizes the layers of degree at least two by Lemma~\ref{gr:small}.
In $\D$, the initial term of $\lambda=1$ also gives $[y,x,x,x,z]=0$
in degree five. The ideal therefore centralizes degree one and is
concentrated in degree four. Choose the initial input outside the
repeated block and apply Lemma~\ref{gr:repeat}. If the block contains
all inputs, the specialization is a bracket in one generator and vanishes. For a triple block choose a three-cycle $c$ and a transposition $\tau$ in that block. In $\F[S_3]$ one has $(1+\tau)(1+c+c^2)=\sum_{g\in S_3}g$. Applying $1+c+c^2$ to the argument preserves its folded value, since each summand folds to the same value and $3=1$ in $\F$. Distinct blocks commute, so after all cyclic sums the remaining norm is the product of the $k$ disjoint pair sums $D_i=1+\tau_i$, one from each nonsingleton block. The remaining identifications in triples
may be made after folding the pairs. For $k=0$, the norm $N_p$ is the identity, so its kernel is zero.

After the cyclic sums, take $u\in T_n$ with $D_1\cdots D_k u\in Q_n$ (possibly zero). We fold one pair at a time. At a stage with $r$ inputs and $b$ pairs remaining, the product of their $D_i$ sends the current $f\in T_r$ into $Q_r$. The previously merged slots are treated as singletons to be evaluated at squares. At every stage $r\ge n-k+1\ge6$.

For the next pair $i$, let $E_i$ be its opposite-end test. If $E_i(f)=0$, interchange gives $D_i f=\phi_i(g)$ for a split from $T_{r-1}$. The difference between $f$ and an ordered insertion of $g$ lies in $\ker D_i\cap\ker E_i$. By Theorem~\ref{fb:thm:repeat}, the two have the same folded value. For the insertion of $g$, folding evaluates its merged slot at a square, since the squared adjoint is the adjoint of the square. If previously merged slots already carry weights, the deletion argument applies to the difference before the current slot is merged. Thus the equality of folded values persists. Injectivity of the split on pairing quotients gives the required condition on $g$ for the next stage.

If $b\ge2$, the condition $E_i(f)=0$ can be imposed without changing the folded value or the product of the remaining $D_i$. Choose another remaining pair $j$ and present both pairs as actors. Let $a,d$ be the actors of pair $i$, let $z$ be another actor outside pair $j$, and let $w$ list the remaining actors outside $j$. Apply the modified insertion $t$ for $j$ to $azwd+zawd$. Its image vanishes under $D_j$ and under folding $j$ by the proof of Theorem~\ref{fb:thm:repeat}. Its $E_i$-value is one, since insertion at an interior position preserves the end test on each list. Adding this element when $E_i(f)=1$ gives the required representative. The deletion argument preserves its vanishing after the weighted substitutions.

At the last stage $r=n-k+1$. If $D_i f\in Q_r$ and $E_i(f)=0$, the interchange formula puts $D_i f$ in the split image, whose intersection with $Q_r$ is zero. Theorem~\ref{fb:thm:repeat} then gives zero after folding. Thus the final image has dimension at most one. If $r$ is odd, $E_i=\Psi D_i$ and $\Psi$ is a pairing test, so every possible final value vanishes. This proves the dimension bounds.

Suppose now that $u\in U_n^{(h)}$ and $k\le2^{h-2}$. We show that every intermediate $E_i(f)$ is already zero. Before any correction, splitting all previously merged slots recovers the result of applying the preceding $D_j$ to $u$. This follows inductively from commutativity of operations on disjoint inputs. The recovered vector therefore still lies in $U_n^{(h)}$.

In the path construction of Lemma~\ref{gr:detector}, select $2s$ terminals in the plane $C=v^\perp$. Prescribe two vectors of inner product one at two selected terminals, pair the remaining selected terminals by the inverse form on $C$, and assign $v$ to the other terminals. This gives a decorated pairing test, since the projections and the construction of the three special colors remain valid when further projected pairs are included. Its paths must cover every internal vertex.

Such a test vanishes on $U_n^{(h)}$ when $2s\le 2^{h-1}$. Indeed, the definition of the derived ideals and Jacobi show inductively that balanced brackets of depth $h$, with arbitrary nonempty brackets substituted at the inputs, span the ideal. Each of the $2^{h-1}$ bottom brackets must have a selected terminal below it for all its vertices to be covered. In the equality case each has exactly one such terminal and therefore sends a plane edge upwards by parity. The next level sends only line edges upwards. At the following level two line edges meet and their bracket is zero.

To read $E_i(f)$ on the split-back vector, select the
two terminals of $i$ and both terminals of every previous
split. Use the plane form to connect these through the
previous pairs in a single chain. Explicitly, if the
previous pairs are $(a_1,b_1),\ldots,(a_t,b_t)$ and the
current pair is $(a,d)$, take the matching
\[
 (a,a_1),(b_1,a_2),\ldots,(b_t,d)
\]
with the first pair prescribed and the others contracted.
For $t=0$ just prescribe $a,d$. Each split vertex on two
plane inputs returns their inner product times $v$.
Successive contractions thus give the two prescribed
vectors at $a,d$ and $v$ at every previously merged slot,
regardless of its position in the tree. This is $E_i(f)$.
Since $2(t+1)\le 2k\le 2^{h-1}$, the path test vanishes.
Thus no correction is necessary and even the last
folded value is zero.

Finally, a relation in any insoluble subvariety of $\D$ polarizes to an element of $Q_n$. On $U_n^{(h)}$ this polarization also lies in $U_n$, and hence vanishes by Theorem~\ref{fb:thm:sep}. This gives the asserted kernel in every such subvariety.
\end{proof}

The theorem bounds each homogeneous multiplicity profile separately. Cancellation among products of lower weights can increase their leading weight, so locating such products in the derived series requires additional information.

\section{Binary certificates for the three local operator identities}\label{fb:certificate}
For the low-arity calculation, \certprog{7} takes the actor permutations as columns, forms all cubic sums in context, and sums the distinct color pairings on each comb. In odd arity one fresh actor is appended before evaluation. The resulting test ranks equal the dimensions $1,2,5,14$ of the universal quotients in arities $2,3,4,5$, respectively. This proves $Q_n=0$ in those arities.

\certprog{7} also verifies the two local identities modulo $J$, the two residues for triple insertion, and the insertion relation with the full cubic retained. Each column represents a word in one unrestricted symbol $A$ and a specified list of distinct actors. A row is encoded by an integer whose $i$th bit is its coefficient in column $i$. Linearity makes it sufficient to close independent pivot rows under the specified maps. Prefix elimination applies earlier relations within each new column. The preceding proofs establish the validity of the norm, relabeling, conjugation, and multiplication rows before projection to the required quotient. In particular, all rows in the six-mark calculation come from proper supports, and the four-mark insertion calculation retains the full cubic defect.

\section{Localization of a variety without a finite basis}\label{qu:section}

Write $\mathcal E=\B\cap\operatorname{Mod}([y,x,x,x,x]=1)$. Quick's classification \cite{QUICK97}, in the form recorded by Bryant \cite{BRYANT}, gives a subvariety $\mathfrak L_3$ defined in $\mathcal E$ by a ternary law $\ell(x,y,z)=1$. Every variety in $[\mathfrak L_3,\B]$ has a finite basis. More explicitly, besides $\B$ and $\mathcal E$, the varieties outside $\mathcal E$ in this interval are defined in $\B$ by $\ell_n=1$ for $n\ge4$ or by $d_n=1$ for even $n\ge6$. The remaining varieties are defined in $\mathcal E$ by $\ell_n=1$ for $n\ge3$ or by $d_n=1$ for even $n\ge4$. Quick also deduces directly that a subvariety of $\B$ without a finite basis entails one inside $\mathfrak L_3$ \cite{QUICK97,BRYANT}.

For the application of Lemma~\ref{lr:bound}, it suffices to establish
\[
 q(y,x,z)\in P_7G \qquad(G\in\mathfrak L_3,\ x,y,z\in G).
\]
In Bryant's account \cite{BRYANT}, the first two factors of $\ell(x,y,z)$ form $q(y,x,z)$. The third factor is a commutator of length seven and lies in $\gamma_7(G)\le P_7G$. The final factor has the form $[b^2,x,y^2,x,x]$. The digitized review omits the base of the first square. For every choice of $b\in G$, the two squares belong to $P_2G$, so the final factor lies in $P_{2+1+2+1+1}G=P_7G$. The relation $\ell(x,y,z)=1$ now gives the asserted inclusion.

\begin{lemma}\label{qu:interval}
Let $\mathcal L\leq\mathcal A$ be group varieties. Suppose every
member of $[\mathcal L,\mathcal A]$ and every subvariety of
$\mathcal L$ is finitely based among all groups. Then every
subvariety of $\mathcal A$ is finitely based among all groups.
\end{lemma}
\begin{proof}
For a descending sequence of varieties, the subgroup of laws of its intersection in the free group on countably many variables is the union of the individual law subgroups. Indeed, an ascending union of fully invariant normal subgroups is again fully invariant and normal. If the intersection has a finite basis, all its defining words lie in one member of this union, so the sequence stabilizes. By hypothesis this applies in both intervals $[\mathcal L,\mathcal A]$ and $[1,\mathcal L]$, which therefore satisfy the descending chain condition.

For any descending sequence $X_i\le\mathcal A$, the sequences
$X_i\vee\mathcal L$ and $X_i\cap\mathcal L$ therefore stabilize.
For $i<j$ beyond both stabilization indices, modularity gives
\[
 X_i=X_i\cap(X_j\vee\mathcal L)
     =X_j\vee(X_i\cap\mathcal L)=X_j .
\]
The modular law applies because the group-variety lattice is dual to the lattice of fully invariant normal subgroups, which is closed under product and intersection in the modular lattice of normal subgroups. Thus $[1,\mathcal A]$ satisfies the descending chain condition. For any $X\le\mathcal A$, enumerate its laws on a countable alphabet and impose successive finite initial segments inside $\mathcal A$. This sequence stabilizes at its intersection $X$. Adjoining a finite basis for $\mathcal A$ gives a finite basis for $X$ among all groups.
\end{proof}

\begin{proposition}\label{qu:localize}
If $\B$ has a subvariety without a finite basis, then $\D$ has a
subvariety without a finite basis.
\end{proposition}
\begin{proof}
By Lemma~\ref{qu:interval} and the classification of $[\mathfrak L_3,\B]$, there is a variety $V\le\mathfrak L_3$ without a finite basis. The finite basis theorem for soluble subvarieties of $\B$ \cite[Theorem~C]{QUICK99} (see also \cite{GK}) implies that $V$ is insoluble, so $\M\le V$ by Theorem~\ref{li:least}. The exponent law, the fourth Engel law, and $\ell=1$ form a basis for $\mathfrak L_3$. Each uses at most three variables and holds in $\M$, hence in $\M[3]=\D$ by Theorem~\ref{li:four}. This proves $\D\le\mathfrak L_3$.

For the reverse inclusion, $\mathfrak L_3$ satisfies the fourth Engel law by definition, and the preceding weight calculation puts every value of $q$ in $P_7G$ for each $G\in\mathfrak L_3$. Lemma~\ref{lr:bound} gives
\[
             |F_{\mathfrak L_3}(4)|\le 2^{383}.
\]

The natural epimorphism $F_{\mathfrak L_3}(4)\to F_{\D}(4)$ has codomain of order $2^{383}$ by Theorem~\ref{li:four}, so it is an isomorphism. Hence the two varieties have the same laws in at most four variables. The fourth Engel law and $\lambda=1$, which define $\D$ within $\B$, therefore hold in $\mathfrak L_3$. Under the hypothesis that a nonfinitely based subvariety exists, the two inclusions therefore give $\mathfrak L_3=\D$ and hence $V\le\D$.
\end{proof}

\section{Localization and the finite-basis interval}\label{sec:structural}

\begin{proposition}\label{prop:inputs}
The inclusions \(\M\leq\T\leq\D\leq\B\) hold, and
\(\T=\M\vee(\T\cap\Scal_3)\).
For any fixed \(j\geq3\), set \(L_j=\M\vee(\D\cap\Scal_j)\).
Every subvariety of \(\B\) is finitely based if and only if every
member of \([L_j,\D]\) has a finite basis relative to \(\D\).
\end{proposition}

\begin{proof}
The inclusions follow from Proposition~\ref{mk:var}, and the identity for \(\T\) follows from Theorem~\ref{fb:saturation}. By Proposition~\ref{qu:localize}, the existence of a subvariety of $\B$ without a finite basis implies the existence of one in $\D$.
To prove the interval criterion, suppose that \(\mathcal V\leq\D\) has no finite basis, and set \(S=\D\cap\Scal_j\).
Then \(\M\leq\mathcal V\), and \(Y=\mathcal V\vee S\) belongs
to \([L_j,\D]\). The soluble variety \(\mathcal V\cap S\)
has a finite relative basis inside \(S\). Each word in that
basis can be replaced modulo the laws of \(S\) by a law of
\(\mathcal V\), since the law subgroup of the intersection is
the product of the two law subgroups. Let \(Z\) be the subvariety of \(Y\) defined by the resulting laws. Then
\(\mathcal V\leq Z\leq Y\) and \(Z\cap S=\mathcal V\cap S\).
Modularity gives \(Z=\mathcal V\vee(Z\cap S)=\mathcal V\).
A finite relative basis for \(Y\) in the finitely based
\(\D\) would therefore yield a finite basis for \(\mathcal V\).
Thus a counterexample in \(\D\) yields one in the indicated interval. Conversely, an absolute basis restricts to a relative basis in \(\D\).
\end{proof}

\paragraph{The two scalar tests.}
For an actor list \(w=w_1\cdots w_m\) of length \(m\ge3\), fix a total order on the
actors and put
\[
 B(w)=[w_1>w_m],\qquad
 L(w)=\sum_{j=2}^{m-2}
   [\,\max(w_1,w_j)>\max(w_{j+1},w_m)\,] .
\]
Each comparison has value one when the inequality holds and zero otherwise.
Both functionals vanish on cubics in nonempty combined context.
On a full cubic their values for \(m\equiv0,1,2,3\bmod4\),
in that order, are \((0,1),(1,1),(0,0),(1,0)\).
The filtration by interchange of two distinguished actors and
by insertion at their merged position makes \(L\) injective on
the inverse image of \(Q_d\) in \(T_d^+\) for odd \(d\geq5\).
Consequently \(c_d=0\) for \(d\equiv3\bmod4\), whereas
\(Q_d=0\) and \(L(c_d)=1\) for \(d\equiv1\bmod4\).
For \(n\equiv2\bmod4\), \(n\geq6\), the space \(Q_n\) is
one-dimensional and \(B+L\) detects it. If \(\tau\) interchanges
the two least actors, \((B+L)(1+\tau)\) is the indicator that these actors occupy opposite ends of the list
(Lemmas~\ref{fb:lem:cubic-test}, \ref{fb:lem:cubic-zero} and Theorems~\ref{fb:thm:sep}, \ref{fb:thm:repeat}).

\section{Specialization of homogeneous profiles}

Let \(p\) be a partition of \(n\) distinct input labels. The map \(d_p\)
identifies the labels in each block and takes the resulting bracket
in weight \(n\) of the relatively free group of \(\D\). If \(p\) has \(d\) blocks, the target of \(d_p\) is
\(\gamma_n F_{\D}(d)/\gamma_{n+1}F_{\D}(d)\).
Write \(N_p=\sum_{\sigma}\sigma\) on \(T_n\), summing over the product
of the symmetric groups of the individual blocks. For a pair \(a=\{X,Y\}\)
write \(D_a=1+(X\,Y)\), and write \(d_a\) for its identification.
For a multilinear comb rooted at a label outside \(a\), the opposite-end test \(E_a\) is one if \(X,Y\) are the first and last actors, in
either order, and zero otherwise. Let \(U_n^{(h)}\) denote the image
in \(T_n\) of the multilinear part of the \(h\)th derived ideal of
the free Lie algebra over \(\F\).

\begin{lemma}[Bounds for the dimensions of profiles]
\label{lem:profiles}
For \(n\ge6\),
\[
  \ker D_a\cap\ker E_a\ \subseteq\ \ker d_a\ \subseteq\ \ker D_a .
\]
The space \(d_a(\ker D_a)\) has dimension at most one and vanishes
unless \(4\mid n\). Substituting a square at one input of a member
of \(Q_{n-1}\) gives zero in weight \(n\) in \(\D\).
The kernel of identification on \(U_n^{(3)}\) is
\(U_n^{(3)}\cap\ker D_a\), also when the target is formed in any
insoluble subvariety of \(\D\).

For \(n\ge9\), let \(k\) count the nonsingleton blocks of \(p\).
Then \(\dim d_p(\ker N_p)\le1\), and this dimension is zero when
\(n-k\) is even. If \(k\ge1\), both conclusions hold for
\(d_p(N_p^{-1}(Q_n))\). If \(h\ge3\) and \(k\le2^{h-2}\), the
kernel of specialization on \(U_n^{(h)}\) is
\(U_n^{(h)}\cap\ker N_p\), also in any insoluble subvariety of \(\D\).
\end{lemma}
\begin{proof}
Theorem~\ref{fb:thm:repeat} gives the assertions for one pair. For a general partition, apply Theorem~\ref{fb:thm:profiles} with $k$ equal to the number of nonsingleton blocks. Its inverse-image bound applies under the two hypotheses $n\ge9$ and $k\ge1$.
\end{proof}

To identify the norm associated with a fixed partition, take a \(\T\)-law \(w\) whose first possible weight is \(n\) and represent its weight-\(n\) class by a product of brackets. Assign an ordered product of fresh marks
to each input, with one mark for every label in its block of \(p\).
Project to full support on these \(n\) marks by taking successive
deletion differences. A term of any other multiplicity misses a
mark. Terms of weight greater than \(n\) vanish by the class bound
on the group generated by the \(n\) marks. If \(u\) is the sum of
the multilinear lifts of the terms of the selected multiplicity, the
result is exactly \(N_pu\). Since \(w\) is a \(\T\)-law and the
universal marked group retains \(T_n\), we obtain \(N_pu=0\) in
\(T_n\) (Theorem~\ref{mk:ret}). The full-support projection isolates the chosen multiplicity even when the folded subspaces intersect. The derived-ideal assertion in Lemma~\ref{lem:profiles} applies to the specified Lie images. Here the symbol comes from a group law.

To choose group-word representatives for these profiles, use the lower exponent-two central series. Write \(P_1(G)=G\) and
\(P_{j+1}(G)=P_j(G)^2[P_j(G),G]\). We use
\([P_i,P_j]\le P_{i+j}\) and \(P_j=\gamma_j\) for \(j\ge3\)
in the exponent-four groups under consideration, as shown in Section~\ref{gr:filtration}.

\begin{lemma}[Normalization of a doubled profile]\label{lem:normalization}
Suppose \(n=d+k\ge9\), and partition the inputs into \(k\ge1\)
pairs and \(d-k\) singletons. Let \(S\) index the pairs and fix
\(a\in S\). If \(d_p(N_p^{-1}(Q_n))\ne0\), its unique nonzero
element is obtained in the following way. At arity \(d+1\), choose
\(f\in T_{d+1}\) with \(D_af\in Q_{d+1}\) and \(E_af=1\).
Identify the two inputs of \(a\) and replace each of the singletons
indexed by \(S\setminus\{a\}\) by its group square. Every such
choice of \(f\) gives the same weight-\(n\) value.
\end{lemma}

\begin{proof}
First consider a product of weight-\(r\) brackets, each using
every label of a specified set \(C\) once, whose value in the
relatively free \(\D\)-group belongs to \(\gamma_{r+1}\). Lift
this value to an element \(v\) of \(\gamma_{r+1}\) of the ordinary
free group. For each \(b\in C\), replace \(v\) by
\(v\,d_b(v)^{-1}\), where in this formula \(d_b\) deletes the
letter \(b\). The image of \(v\) is unchanged because deletion
sends the original product to the identity. Previously imposed deletion kernels
are preserved, since deletions commute. Through any prescribed
finite class the resulting lift is a product of brackets of
weights at least \(r+1\), each using every label of \(C\).
Indeed, in each weight apply the commuting deletion projections
to retain the components involving all labels of \(C\), remove
a product representing those components, and proceed to the
next weight. Substituting the squares at the labels of \(C\)
puts each of these error terms in \(P_{r+1+|C|}\).
The two sides of the original equality therefore agree in weight \(r+|C|\) after the square substitutions, and they continue to agree after further identifications.

We apply the folding procedure of the proof of Theorem~\ref{fb:thm:profiles},
leaving the pair \(a\) for the final identification. At an intermediate arity \(r\) let the
current vector be \(v\in T_r\). The product of the remaining pair
sums takes \(v\) into \(Q_r\). A previously merged pair is now a
singleton reserved for a square substitution. To merge a pair \(b\ne a\),
one may first arrange \(E_b(v)=0\). The correction in the proof of Theorem~\ref{fb:thm:profiles} uses another remaining pair \(c\).
Write \(x,y\) for the two actors of \(b\). Apply the modified
insertion for \(c\) to the difference of the two actor lists
\(xzw y\) and \(zxw y\), where \(z\) is a spare actor and \(w\)
lists the rest. For an insertion at an interior position, the correction has value one under the \(b\)-end test. Its \(c\)-pair sum and
its \(c\)-identification both vanish by the modified-insertion
calculation in the proof of Theorem~\ref{fb:thm:repeat}. Hence adding
it when necessary preserves the full norm and the final folded
value. There are at least two pairs when this correction is required,
and the final arity \(d+1=n-k+1\) is at least six.

Let \(\phi_b:T_{r-1}\to T_r\) replace the merged input by the
bracket of the two labels of \(b\). For \(r\ge5\) the interchange
calculation in the proof of Theorem~\ref{fb:thm:dim} gives
\[
 D_bv\equiv E_b(v)e_b\pmod{\phi_b(T_{r-1})},
\]
where \(e_b\) is \(D_b\) applied to a comb with the two actors of
\(b\) at opposite ends. With \(E_b(v)=0\) after the correction,
this yields \(g\in T_{r-1}\) such that \(D_bv=\phi_b g\).
Inserting the two actors in
consecutive order in a comb representative of \(g\) gives a
representative \(j_b g\) with \(D_b j_b g=\phi_b g\) and
\(E_b j_b g=0\). Lemma~\ref{lem:profiles} therefore shows that
\(v\) and \(j_b g\) have the same folded value. After folding,
the consecutive actors give the adjoint of the square of the
merged letter. Indeed, in the lower exponent-two graded algebra the
square of its degree-one right adjoint is the right adjoint of
its square in degree two. The group reweighting argument above
allows all earlier square substitutions. Write \(D'\) for the
product of the other pair sums. Their labels are disjoint from
\(b\), so \(\phi_b(D'g)=D'D_bv\in Q_r\). Splitting induces an
injection \(W_{r-1}\to W_r\) by the split-injection argument
of Lemma~\ref{gr:split}. Consequently
\(D'g\in Q_{r-1}\).

For the remaining pair, \(D_af\in Q_{d+1}\). If \(E_af=0\),
then the same interchange formula puts \(D_af=\phi_a g\) in the
split image. Since \(D_af\in Q_{d+1}\), injectivity
\(W_d\to W_{d+1}\) gives \(g\in Q_d\).
Theorem~\ref{fb:thm:onesplit} states that splitting any input
or the output of a member of \(Q_d\) gives zero in \(T_{d+1}\).
Thus \(D_af=\phi_a g=0\), and
Lemma~\ref{lem:profiles} gives \(d_af=0\). It follows that any
nonzero folded value has \(E_af=1\), and that the difference
of two choices with \(E_af=1\) folds to zero, also after the
reserved square substitutions. This proves the assertion.
\end{proof}

For odd \(d\), put \(r=d+1\) and order the two actors in \(a\)
before all others. When \(d\equiv3\pmod4\), the functional \(L\)
detects \(Q_r\) and vanishes on \(\operatorname{im}D_a\), so the
terminal condition is \(D_af=0\). When \(d\equiv1\pmod4\),
\(E_a=(B+L)D_a\) and \(B+L\) is nonzero on the line \(Q_r\) by Theorems~\ref{fb:thm:sep} and~\ref{fb:thm:repeat}. A terminal vector with \(E_af=1\)
then satisfies \(D_af=q_r\), the nonzero element of \(Q_r\).
In this congruence \(d_a(\ker D_a)=0\) by
Lemma~\ref{lem:profiles}, while the space used after intermediate
folds is \(d_a(D_a^{-1}(Q_r))\). When \(d\equiv1\pmod4\) and
\(k=1\), the original \(\T\)-law gives \(D_au=N_pu=0\) before
any folding. Its contribution therefore lies in
\(d_a(\ker D_a)=0\). This conclusion places no relation on the
normalized one-pair faces with \(D_af=q_r\).

The same argument permits simultaneous square substitutions at several singleton names in a leading group relation. A displayed bracket already
using one chosen name twice gains at least two units of weight there and therefore has no component in the new leading weight. For the
surviving brackets the reweighting argument controls the error one
weight higher. Thus the resulting relation concerns the normalized
faces in the unrestricted \(\D\)-group, including the possibility
that a face is zero or two representatives have the same image.

\section{Exterior powers and initial forms}

Let \(V\) be a finite-dimensional binary vector space with a chosen basis.
Write \(F_V\) for the relatively free group in \(\D\) on that basis, and
put
\[
\begin{aligned}
 L_n(V)&=\gamma_n F_V/\gamma_{n+1}F_V,\\
 H(V)&=\ker\bigl(F_V\longrightarrow F_{\T}(\dim V)\bigr),\\
 \mathcal H_n(V)&=\frac{H(V)\cap\gamma_n F_V}{H(V)\cap\gamma_{n+1}F_V}.
\end{aligned}
\]
The inclusion of the numerator induces the natural embedding of \(\mathcal H_n(V)\) in \(L_n(V)\).
In the degrees used below, \(L_n(V)\) is binary and is spanned by
weight-\(n\) brackets of generators.  A linear map \(V\to V'\) acts on
these brackets by choosing group words for the images of the generators.
Indeed, a weight-\(n\) bracket is multilinear over \(\mathbb Z\) in
the abelianized inputs in its lower central factor.  Altering an input
by a commutator has zero effect there, and an even multiple in one input
gives zero since the factor has exponent two.  The induced map on \(L_n\) consequently depends only on the binary matrix. These maps respect composition because word substitutions do, and they preserve \(\mathcal H_n\) because substitution preserves laws.

\begin{lemma}\label{lem:exterior}
For \(n\ge9\) there is a natural subfunctor \(Z_n\subseteq L_n\)
containing \(\mathcal H_n\), together with a natural surjection
\[
 \bigoplus_{\substack{d=n-k\ \mathrm{odd}\\0\le k\le d}}
    \Lambda^k V\otimes\Lambda^{d-k}V
       \longrightarrow Z_n(V).
\]
On disjoint basis vectors, the summand indexed by \(k\) gives the
folded norm-zero profile with \(k\) doubled and \(d-k\) single names.
Its value is zero if its profile space is zero.
\end{lemma}

\begin{proof}
Fix a basis of \(V\).  Express a class of \(\mathcal H_n(V)\) by a product of
weight-\(n\) brackets lifting its homogeneous value.  This product
agrees with a representative of the given \(\T\)-law in \(F_V\) modulo \(\gamma_{n+1}F_V\).
For each multiplicity vector, assign a distinct label to each of its \(n\) occurrences.  Grouping the brackets of this multiplicity gives
a contribution \(d_p u\), where \(p\) partitions the labels into
blocks belonging to the same name and \(u\in T_n\).
Set unused old names equal to the identity and replace each remaining
name by an ordered product of as many fresh marks as the size of its
block.  Evaluate in the universal group on these \(n\) marks, whose
class is at most \(n\).  In weight \(n\), projection onto the component
using every mark selects precisely \(N_p u\).  To survive, the numbers
of occurrences at the old names must all be at least the prescribed
block sizes.  Their common total \(n\) forces equality at every name,
and every permutation within each block then occurs once.  The law
vanishes on the marked group.  Multilinear retention therefore gives
\(N_p u=0\) in \(T_n\).

To describe the subspaces \(d_p(\ker N_p)\) in the chosen basis, first suppose that some block of \(p\) has at least four positions. The four-occurrence argument in the proof of Theorem~\ref{fb:thm:profiles} gives the stronger conclusion \(d_p(T_n)=0\), as follows. For a relatively
free group \(G\) in \(\D\), let
\(L=\bigoplus_{j\ge1} P_jG/P_{j+1}G\), and let \(R\) be the Lie
ideal generated by \([y,x,x,x]\) for \(x,y\in L_1\).
Lemmas~\ref{gr:small} and~\ref{gr:repeat} give two properties of the quotient construction. First,
\(R\) centralizes \(\bigoplus_{j\ge2} L_j\). Second, on \(L/R\) every product of degree-one adjoints with at least four occurrences
of a fixed generator adjoint \(X\) acts as zero. They apply since
\(G\) satisfies the fourth Engel law and has exponent dividing four.
For the second fact, the list reduction pairs two equal copies of
\(X\) away from the two opposite ends. The interchange sum folds
to zero and a third copy in the gap gives \(X^3=0\) on \(L/R\).
The adjacent pair is the adjoint \(\widehat X=X^2\) of the group
square. Pairing \(\widehat X\) with a remaining \(X\) gives zero
on adjacent and one-gap lists, using another \(X\) in the gap.
The residual interchange at the two ends reduces to
\(XXw\widehat X+\widehat XXwX=\widehat X w\widehat X=0\):
the two square inputs have the same abelian normal closure in the
fourth Engel group, as used in the proof of that lemma.

In \(\D\) the degree-five part of \(\lambda(y,x,z)=1\) gives
\([[y,x,x,x],z]=0\) for all \(x,y,z\in L_1\).
Indeed its other three factors have \(P\)-weights at least six,
seven and seven, respectively. The generators of \(R\) thus commute
with \(L_1\) as well as with \(\bigoplus_{j\ge2}L_j\), so \(R\) is
concentrated in degree four. If there is a name outside the block,
expand a multilinear representative into combs rooted at such a
name by Jacobi and then identify the labels within blocks. Every
resulting actor list contains four copies of the same \(X\). Its
weight-\(n\) value belongs to \(R_n=0\), and \(L_n\) agrees here
with the ordinary lower central factor. If the block contains all the names, the identified group is cyclic and every bracket vanishes. In particular this argument
applies when the four leaves were originally arranged in two separate
pairs and their two arguments are subsequently identified.

It remains to treat blocks of sizes one, two and three.
Refine a triple into a double and a singleton. To track the norm under the reverse identification, give the triple labels \(1,2,3\), let \(c=(123)\), and refine its block to
\(\{1,2\},\{3\}\), obtaining \(p'\).  The cosets of
\(\langle(12)\rangle\) give the identities
\[
  (1+(12))(1+c+c^2)=\sum_{g\in S_3}g,\qquad
  N_{p'}(1+c+c^2)u=N_pu.
\]
The other block permutations commute with the displayed operators.
If \(\pi\) identifies the extra singleton with the doubled name, then
\[
   \pi\,d_{p'}(1+c+c^2)u=3d_pu=d_pu.
\]
Repeating the refinement gives a profile with only doubles and singles,
still of weight \(n\) and still with zero norm.  The original
contribution is its image under a linear identification of names.

For \(k\) doubles and \(d-k\) singles one has \(n=d+k\).
By Lemma~\ref{lem:profiles} the norm-zero profile on \(d\)
distinct names has dimension at most one, and is zero when \(d\) is
even.  When the line is nonzero, its unique nonzero element defines an operation on \(d\) vectors by linear substitution from \(\F^d\). When it vanishes, take the operation to be zero.  The unique choice is invariant
under permutations within either list of names.  The operation is
additive at a single name by graded multilinearity.  At a doubled name
with occurrence labels interchanged by \(\tau\), substituting a sum
leaves two mixed terms in addition to the two diagonal terms.  On
refining this pair to two singletons to obtain \(p'\), the mixed sum
is \(d_{p'}(1+\tau)u\).  Its full norm is zero because
\(N_{p'}(1+\tau)u=N_pu\).  The new number of doubles is \(k-1\), and
\(n-(k-1)=d+1\) is even.  The profile bound therefore makes the mixed sum zero.
This proves additivity in every argument.

Identifying two doubled arguments creates four equal occurrences
and hence gives zero.  Identifying two single arguments with occurrence
labels \(i,j\) gives a profile \(p''\) with
\(N_{p''}u=(1+(ij))N_pu=0\).  There are now \(k+1\) doubles and
\(n-(k+1)=d-1\) is even, so this identification also gives zero.
The operation is therefore alternating separately on its two lists
and induces a natural map from the indicated exterior tensor product.
Define \(Z_n\) as the sum of the images of these maps.  The preceding
triple refinement takes every contribution to a law symbol into one
of the images, proving \(\mathcal H_n\subseteq Z_n\).
\end{proof}

\section{Detecting the faces with one additional mark}

Write \([d]=\{1,\ldots,d\}\). In weight \(n=d+k\), a \(k\)-subset
\(J\subset[d]\) specifies the profile in which the names in \(J\) occur
twice and the other names occur once. We use the normalized classes of
Lemma~\ref{lem:normalization}. For each profile the space of normalized classes has dimension at most one. Write \(e_J\) for its unique nonzero element when the dimension is one, and put \(e_J=0\) when the dimension is zero. Permutations of the names act transitively on the profiles for fixed \(d,k\), so all these spaces have the same dimension.

\begin{lemma}\label{lem:faces}
Let \(d\geq 9\), \(1\leq k<d\), and \(n=d+k\). Consider a fully
supported expression of weight \(n\) on \(d\) names whose terms with
\(k\) doubled names and all other names single have normalized classes
\(c_J e_J\), with \(c_J\in\F\). If the normalized profile space vanishes, set its coefficient \(c_J=0\). Suppose that in
\(\gr_n F_{\D}(d)\) this expression represents the initial form of an
identity of \(\T\), or represents zero. Then every
\((k+1)\)-subset \(K\subset[d]\) satisfies
\[
   \sum_{c\in K} c_{K\setminus\{c\}}=0 .
\]
\end{lemma}

\begin{proof}
If the common dimension of the profile spaces is zero, then every coefficient \(c_J\) is zero by convention, and the asserted sum vanishes for each \(K\). Assume henceforth that the common dimension is one.

Fix \(K\). Replace each old input \(b\in K\) by the ordered product
\(u_{b,0}u_{b,1}\) of two fresh marks, and each input outside \(K\) by
one fresh mark. This gives \(m=d+k+1=n+1\) distinct marks. Evaluate the substitution in the universal exponent-four group \(P_m\) on these marks. It belongs to \(\T\), has class at most \(m\), and its
multilinear subgroup on all \(m\) marks is \(T_m\)
(Theorem~\ref{mk:ret}). Indeed, in a bracket with two entries from the same
abelian normal closure, the two branches meeting at their first common
vertex lie in that normal closure and commute. This also applies to
conjugates of the entries. It follows by collection that every bracket of length greater than the
number of available marks is trivial.

Project onto the component supported on all \(m\) marks. A term with an
old input occurring at least three times vanishes under this
substitution. Expanding that input into its at most two normal factors
forces a repeated factor in every bracket. A doubled name outside
\(K\) vanishes for the same reason. Thus the possible contributions
from weight \(n\) have profiles \(J=K\setminus\{c\}\), one for
each \(c\in K\).

Choose a product of group commutators representing the given
weight-\(n\) expression, using normalized representatives for the
surviving profiles. Its difference from the given identity, or from
the trivial word in the second case, belongs to
\(\gamma_{n+1}F_{\D}(d)\). After substitution, only its weight-\(m\)
component can contribute. In a bracket of that weight which survives
on all \(m\) marks, each old occurrence must supply exactly one mark.
There must be two occurrences at every \(b\in K\), one at every other
name, and both assignments of the two marks at \(b\) occur.
Consequently the entire correction is in
\[
   N_K T_m,\qquad N_K=\prod_{b\in K}(1+\tau_b),
   \qquad \tau_b=(u_{b,0}\ u_{b,1}).
\]
The full-support projection is additive here because the evaluated
weight-\(n\) factors commute in \(P_m\), as \(2n>m\).
In particular, changing any of the representatives through weight \(n\)
changes the comparison by a term of the indicated form.

Consider a single surviving profile \(J=K\setminus\{c\}\), and fix
\(a\in J\). The prescribed order of folds in
Lemma~\ref{lem:normalization}, obtained from
Theorems~\ref{fb:thm:repeat} and~\ref{fb:thm:profiles}, represents \(e_J\) by a
multilinear sum \(f\in T_{d+1}\). Its two leaves \(a_0,a_1\) are
identified at \(a\), and its singleton slots \(b\in J\setminus\{a\}\)
are evaluated at group squares. If \(D_a=1+(a_0\ a_1)\), then
\[
   D_a f\in Q_{d+1},\qquad E_a(f)=1 .
\]
Here \(E_a\) is the opposite-end test. In a left comb based at a leaf
outside this pair it is one precisely when \(a_0,a_1\) are its first
and last actors, in either order. The path description of \(E_a\)
makes this rule valid with any such initial leaf.

When \(k\leq d-2\), base the combs for \(f\) at an old name
\(l\notin K\). Its single mark has elementary abelian normal closure.
On that closure write \(\Delta_g\) for right conjugation by \(g\)
minus the identity, in additive notation. A left comb based at \(l\)
acts by the successive operators \(\Delta_g\), and
\[
   \Delta_{uv}=\Delta_u+\Delta_v+\Delta_u\Delta_v .
\]
In the full component the two occurrences of \(a\) receive its two
marks in both orders. For each \(b\in J\setminus\{a\}\) the equality
\((u_{b,0}u_{b,1})^2=[u_{b,0},u_{b,1}]\) gives a bracket in a
single actor slot. The old singleton \(c\) must supply both of its
marks. It gives the ordered pair of successive operators
\(\Delta_{u_{c,0}}\Delta_{u_{c,1}}\) exactly once. Every other actor
keeps its position.

In the remaining case \(k=d-1\), one has \(K=[d]\). Choose \(b\in J\setminus\{a\}\),
which exists under the stated bound on \(d\). Before making any
fold or square substitution, write the multilinear expression \(f\)
in combs based at \(b\), using Jacobi. This retains the same class and
the same \(E_a(f)\). Lemma~\ref{lem:normalization} allows the
resulting representative to be folded and squared through weight
\(n\). The group element at its root is now
\([u_{b,0},u_{b,1}]\). Its normal closure is contained in the
intersection of the two abelian normal closures of its marks, so the
same computation with conjugation differences applies. The contribution
from \(b\) is the bracket at the initial leaf. This choice of initial leaf may depend on \(J\). A single functional on the labeled terminals evaluates all the resulting expressions.

Use the three-color space with its dot product and bracket from
Lemma~\ref{gr:detector}. Put
\[
   v=e_1+e_2+e_3,\qquad C=v^\perp,\qquad
   p=v+e_2,\qquad q=v+e_3 .
\]
The space is the orthogonal sum \(\F v\oplus C\). On \(C\) the dot
product is the alternating form \(\omega\), with \(\omega(p,q)=1\).
For \(x,y\in C\) the bracket satisfies
\([v,x]=x\) and \([x,y]=\omega(x,y)v\).
Thus \(P=\operatorname{ad}_v\) is the projection onto \(C\).
Call the \(2(k+1)\) terminals \(u_{b,i}\), \(b\in K\), active.
Give every other terminal, including the output, the value \(v\).
Choose a matching \(A\) on the active terminals such that it and the
pairs \(\{u_{b,0},u_{b,1}\}\) form a single alternating cycle.
For example, order the blocks cyclically and join the end \(1\) of
each to the end \(0\) of the next. On one fixed edge of \(A\) prescribe
\(p,q\) at its ordered ends. On each other edge of \(A\) contract by
\(\Omega_C=p\otimes q+q\otimes p\).

To express this functional as a linear combination of admissible decorated tests on \(T_m\), first bracket each active leaf with \(v\), thereby applying \(P\). At the first prescribed leaf, use
\([e_1,[e_2,v]]=e_2\) before this projection, and use \(e_3\)
at the other prescribed leaf. These decorations use the three
distinct special colors once each and give the projected values \(p,q\).
On the ordinary matched edges apply \(P\) at both ends of the inverse
dot-product tensor \(\sum_i e_i\otimes e_i\). Its image is the inverse
form \(\Omega_C\) of the alternating plane. This construction leaves
some further leaves labeled \(v\). If their number is odd, apply a
second \(P\) at one projected terminal, using \(P^2=P\).
Now sum over all ordinary perfect matchings of the \(v\)-leaves.
To verify the resulting equality, identify the three basis colors
with the nonzero elements of \(\F^2\). Their sum is zero at every
nonzero trivalent bracket. Summing around the tree shows that the
total of its external colors is zero. The three special leaves have
total zero, and the equal-color matched pairs have total zero. Thus
the counts of the three colors among the \(v\)-leaves have equal
parities. Their total number is even, so all three counts are even.
For such a coloring the number of perfect matchings pairing equal
colors is odd, since each even color class has an odd number of
perfect matchings, including the empty matching. The sum over matchings therefore gives the prescribed \(v\)-assignments. This is the decorated
path construction of Lemma~\ref{gr:detector}, applied on the indicated pairs
as in Theorem~\ref{fb:thm:profiles}.

The functional annihilates \(N_K T_m\). Expand the \(\Omega_C\)
factors into assignments of \(p,q\). If an input block receives
equal vectors, flipping that block cancels the norm in pairs. In
every other assignment each input block has \(p\) at one terminal
and \(q\) at the other. Flipping all input blocks simultaneously
then interchanges \(p\) and \(q\) on every active leaf. This
interchange extends to a bracket automorphism preserving the dot
product and fixing \(v\). It preserves the scalar of the whole
tree, so the norm again cancels in pairs.

For the value on a single profile, write \(B_0,B_1\in C\) for the values on a block \(b\), and use
\(A_i,C_i\) for the blocks \(a,c\), respectively. At a squared
actor \(b\), its bracket gives the operator \(\omega(B_0,B_1)P\).
If \(b\) is the initial leaf in the case \(k=d-1\), it gives the
initial vector \(\omega(B_0,B_1)v\). A passive actor gives \(P\).
The two successive actors at \(c\) act on the \(v\)-line as the scalar
\(\omega(C_0,C_1)\) and on \(C\) by
\[
                  y\longmapsto \omega(y,C_0)C_1 .
\]
Only the single actors at the two \(a\)-positions switch between the
line and the plane. If a passive or squared actor lies outside those
positions, the projected value is zero. If the pair of actors at
\(c\) lies outside, it contributes its scalar on the line, and the
remaining two orders of \(A_0,A_1\) cancel by symmetry of
\(\omega(A_0,A_1)\). Thus a contributing comb must have both
\(a\)-positions at its actor ends. For such a comb, apart from the
scalars of the squared blocks, the two orders give
\begin{align*}
 &\omega(A_0,C_0)\omega(C_1,A_1)
       +\omega(A_1,C_0)\omega(C_1,A_0)\\
 &\hspace{35mm}=\omega(A_0,A_1)\omega(C_0,C_1).
\end{align*}
The identity follows by expansion in the symplectic basis \(p,q\).
After summing the combs of \(f\), the resulting form on its active
terminals is therefore
\[
         E_a(f)\prod_{b\in K}\omega(B_0,B_1)
           =\prod_{b\in K}\omega(B_0,B_1).
\]
In particular the calculation for \(k=1\) has the same two end
orders and no squared blocks. The formula is independent of the initial leaf.

Each block pair in this product must receive opposite colors for its
factor to be one. The edges of \(A\) require opposite colors as
well. Since their union is a single alternating cycle, the prescribed
edge determines exactly one assignment. Each face therefore has
scalar one under the same functional. The group identity of \(\T\)
vanishes on \(P_m\), as does the trivial word, and the weight-\(m\)
correction has scalar zero. Applying the functional gives the claimed
equation.
\end{proof}

\section{The one-repeat relation in the first congruence class}

\begin{lemma}\label{lem:firststar}
Let \(d\geq 11\) satisfy \(d\equiv3\pmod4\), and put
\(F=F_{\D}(d)\). For each \(i\), the image in \(\gr_{d+1}F\) of
the zero-norm folds with \(x_i\) doubled and every other name single
is a line. If \(h_i\) is its nonzero element, then
\[
                         \sum_{i=1}^{d}h_i=0.
\]
\end{lemma}

\begin{proof}
Root the combs at \(\ell\), leaving \(m=d-1\) names as actors.
For a list \(w\) of \(t\) distinct actors, let \(C_t(w)\) be the sum
of the lists obtained by assigning its entries to three nonempty ordered
subsequences and concatenating the subsequences, with the original order
preserved within each. In the presentation of \(T_d^+\), the relations
are the proper cubics \(A C_t(w)B\) with nonempty combined context and
the differences of two full cubics. The common class \(c_d\) of the
full \(m\)-actor cubics is zero by Lemma~\ref{fb:lem:cubic-zero}, since
\(d\equiv3\pmod4\). Expressing one full cubic as a sum of these
relations yields an equality in the free binary vector space on lists,
\[
              \sum_\alpha C_m(w_\alpha)
                +\sum_\beta A_\beta C_{t_\beta}(u_\beta)B_\beta=0,
\]
in which the number of full cubics is odd.

Let \(N\) be the normal closure of \(x_\ell\) in \(F\).
On the elementary abelian normal subgroup \(N/N^2\) of \(F/N^2\),
write \(\Delta_x\) for right conjugation by \(x\) minus the identity.
If \(H\) is conjugation by a word \(g\), the fourth powers of \(tg\)
and \(g\), for \(t\in N/N^2\), give
\(1+H+H^2+H^3=(H-1)^3=0\) on this module.
For each sublist of \(w\), take \(H\) to be conjugation by its ordered product. Replace the cubic \(C_t(w)\) by the sum of \((H-1)^3\) over these sublists, and retain the left and right contexts as products of actor differences. In the resulting operator identity, deletion cancels every
monomial omitting a list entry. Its terms of actor length \(m\) give
exactly the preceding equality of lists. At length \(m+1\) precisely
one actor \(i\) is doubled. Let \(U_i\) be the product of the
corresponding ordinary group combs starting at \(x_\ell\), for
\(i\ne\ell\). On \(N/N^2\) each comb is exactly its product of actor
differences applied to \(x_\ell\). All longer terms have group weight
at least \(d+2\). Consequently
\[
 W=\prod_{i\ne\ell}U_i
   \ \in\ \gamma_{d+1}F\cap\bigl(N^2\gamma_{d+2}F\bigr),
 \qquad d_j(W)=1\quad(1\le j\le d),
\]
where \(d_j\) denotes deletion of \(x_j\).

The opposite-end parity of the lists defining \(U_i\) is one.
In a proper cubic, an actor in its nonempty context occupies at least one end of the list. In a full cubic these endpoints require \(i\) to
open the first subsequence and close the third. Each position before
\(i\) may enter the middle or the third subsequence, and each position
after \(i\) may enter the first or the middle. Exactly one of the
\(2^{m-1}\) choices leaves the middle empty. Thus each full cubic
contributes \(2^{m-1}-1\), which is odd.

To determine the contribution with \(\ell\) doubled, pass to \(G=F/\gamma_{d+2}F\) and denote the image of the normal closure again by \(N\). Consider bracket trees on
the original names with one additional allowed leaf, \(x_\ell^2\).
The trees containing such a leaf or two ordinary \(x_\ell\) leaves
generate \(N^2\). Indeed, their values generate a normal subgroup:
bracketing a tree with a generator stays in the family, and finiteness
of \(G\) gives invariance under inverse conjugation as well.
Every listed value lies in \(N^2\). In the two-leaf case the first
vertex where their branches meet is a commutator of two elements of
\(N\), and \([N,N]\le N^2\). Conversely, in the quotient by the subgroup generated by these trees, the trees containing \(x_\ell\) generate its normal closure
and commute pairwise. That normal closure is abelian and generated by
conjugates of an involution, so its square subgroup is trivial.

For \(S\subseteq[d]\), let \(B_S\) be generated by those same trees
that also cover \(S\), counting \(x_\ell^2\) as covering \(\ell\).
Each \(B_S\) is normal by the same bracketing argument. Every
generating tree of \(B_S\) agrees with its \(j\)-deletion modulo
\(B_{S\cup\{j\}}\). Thus
\(B_S\cap\ker d_j\le B_{S\cup\{j\}}\). Applying this successively
to \(W\in B_{\varnothing}=N^2\) gives \(W\in B_{[d]}\).
Give ordinary leaves weight one and \(x_\ell^2\) weight two in the
lower exponent-two central series \(P_j\). Since
\([P_a,P_b]\le P_{a+b}\) and \(P_j=\gamma_j\) for \(j\ge3\),
only trees of weight \(d+1\) can contribute. Each either has two
ordinary \(\ell\)-leaves or has a single \(x_\ell^2\) leaf and one
of every other name. In the latter case expand the homogeneous Lie
tree into combs starting at another name. The square is now an actor.
The graded identity
\(\operatorname{ad}(x_\ell^2)=\operatorname{ad}(x_\ell)^2\)
replaces it by an adjacent pair of \(\ell\)-actors. This identity
also holds on degree one, where the extra term \([u,x_\ell]^2\)
belongs to \(\gamma_4F\) by the proof of Lemma~\ref{gr:squares}.

For \(i\ne\ell\), write \(u_i\) for the symbol of \(U_i\). The preceding description expresses the symbol of \(W\) as a sum \(u_\ell\) with only \(\ell\) doubled. Hence \(\sum_i u_i=0\) in \(\gr_{d+1}F\).
Split the \(i\)-th variable into two fresh names and keep full
support at this same weight. Each term with \(i\) single disappears.
For a separated representative \(f_i\) of \(u_i\) the surviving
term is \((1+\tau_i)f_i\). Multilinear retention in \(\D\) gives
\((1+\tau_i)f_i=0\) in \(T_{d+1}\). Lemma~\ref{lem:normalization}
therefore puts \(u_i\) in the indicated space of dimension at most one.

The two-block calculation of Lemma~\ref{lem:faces} detects each \(u_i\) separately. For \(i\ne\ell\), choose \(c\notin\{i,\ell\}\).
Assign two distinct marks to each of \(i,c\) and one mark to each remaining name, with \(\ell\) as the initial leaf. On the elementary abelian normal closure
of the root, the two occurrences of \(i\) use the two marks in either order, and the singleton \(c\) supplies both its marks through the term
\(\Delta_{c_0}\Delta_{c_1}\) of \(\Delta_{c_0c_1}\).
The four-terminal contraction in that lemma thus evaluates this
ordinary comb lift to its opposite-end parity, which is one. Every
weight-\((d+2)\) correction on full marked support belongs to
\((1+\tau_i)(1+\tau_c)T_{d+2}\) and the contraction vanishes on this subspace.
Higher corrections vanish in the group on \(d+2\) marks. Hence
\(u_i\ne0\). With any other initial name outside the doubled pair,
each separated representative of this nonzero fold still has
opposite-end value one, since
\(\ker(1+\tau_i)\cap\ker E_i\subseteq\ker(\mathrm{fold}_i)\)
by Theorem~\ref{fb:thm:repeat}.

Suppose now that \(u_\ell=0\). The homogeneous relation would then involve only the faces indexed by \(i\ne\ell\). Choose \(\ell,i\) as the two doubled test blocks and root the combs at a third name. Then \(u_i\) is the only contributing face, and its opposite-end value is one.
Lemma~\ref{lem:faces} gives zero on every fully supported lift
correction, contradicting the homogeneous relation. Thus \(u_\ell\)
is nonzero as well. Every \(u_i\) equals \(h_i\), and their sum is zero.
\end{proof}

\section{The second congruence with two abelian normal closures}

\begin{lemma}\label{lem:mixed}
Let \(d\geq13\) satisfy \(d\equiv1\pmod4\). Fix distinct generator
indices \(l,u\) in \(F_{\D}(d)\), and factor out the derived subgroups
of their normal closures. In the resulting group \(G\), write
\(A_l,A_u\) for these abelian normal closures. For every
\(i\notin\{l,u\}\), the images of the canonical two-double classes
satisfy
\[
                       O_i=\sum_{t\ne i}e_{it}=0
                       \qquad\text{in }\gr_{d+2}G .
\]
\end{lemma}

\begin{proof}
Take \(x_l\) as the initial letter of the commutators. Besides \(x_u\)
and \(x_i\), the actor list contains \(r=d-3\) further generators.
The relation on this list follows from an operator identity. Throughout its proof the operators act on the right and are multiplied in their order of action. On an abelian normal subgroup put
\(\Delta_g=\rho(g)-1\), where \(\rho(g)\) denotes conjugation by \(g\).
For three symbols \(v,n,a\), let \(\operatorname{Sym}_3(v,n,a)\)
denote the sum of their six orderings and put
\begin{equation}\label{eq:mixed-operator}
\begin{split}
 R(v,n,a)={}&\operatorname{Sym}_3(v,n,a)
                  +vana+avna+avan\\
             &{}+navaa+avnaa .
\end{split}
\end{equation}
First suppose that the ambient group has exponent dividing four and that the normal subgroup is elementary abelian. Let \(v,x,a\) be conjugation differences
and suppose \(vPv=0\) for every operator word \(P\), including the
empty word. Then \(R(v,x^2,a)=0\). Here \(x^2=\Delta_{g^2}\)
when \(x=\Delta_g\).

To prove the identity, apply the fourth-power law to a product of an element of the elementary abelian normal subgroup and the acting element. The resulting four-term norm gives \((g-1)^3=0\) for its conjugation operator \(g\). Form the free associative
binary algebra on \(x,a\), truncated after degree eight. Impose the
cubic norms of all positive words of length at most four in
\(1+x,1+a\), together with their left and right multiples. The quotient has dimension \(19\), and every word of length eight has zero image by the elimination in \certprog{8}, described in Section~\ref{sec:certificate}. Thus the augmentation
ideal \(J\) of the two-generator operator algebra on the module satisfies
\(J^8=J^9\). The acting elements generate a finite \(2\)-group.
Its binary group algebra has nilpotent augmentation ideal. Indeed, for a central involution \(z\) the kernel of the map to the group algebra of the quotient is generated by \(z-1\) and has square zero. Induction on the group order gives the claim. Consequently \(J^8=0\), and the 19 coordinates suffice on
either side of \(v\).

A word with one occurrence of \(v\) therefore has a representative in
the \(19^2\) coordinates \(P v S\). With \(h=g-1\), subtract the cubic
norm of \(g\) from that of \((1+v)g\). All terms with two or more
occurrences of \(v\) vanish, leaving
\[
                   h^2vg+h(vg)h+(vg)h^2=0 .
\]
Use this relation for each of the same positive words \(g\) of length at most four. Close their linear span under left and right multiplication by the two generator differences and under substitution of conjugates of \(v\) by the generating units. Such conjugates also satisfy \(vPv=0\).
The resulting quotient of the coordinate space has dimension \(45\).
In it the vector \eqref{eq:mixed-operator} with \(n=x^2\) is zero.
The multiplication tables and row reduction for these two assertions are given by \certprog{8}, with the closure operations specified in Section~\ref{sec:certificate}.

Now set \(v=\Delta_{x_u}\) on the additive group \(A_l\), which can have
elements of order four. The image of \(v\) lies in \(A_l\cap A_u\).
This intersection is normal in \(G\) and centralized by \(x_u\).
Hence \(vPv=0\) for every \(P\). The integral norm on \(A_l\) reads
\[
        T^3+2T=0,\qquad T=\Delta_g ,
\]
by expanding \(1+(1+T)+(1+T)^2+(1+T)^3\) and using \(4A_l=0\).
Taking \(T=v\) gives \(2v=0\). Each word \(P v S\) therefore takes
values in \(A_l[2]\), and \(v\) annihilates \(2A_l\). Its left
coordinate can be reduced on \(A_l/2A_l\) and its right coordinate on
\(A_l[2]\). For a norm whose acting word involves \(v\), subtract its
specialization at \(v=0\). Every surviving term of the integral
correction \(2T\) contains \(v\) and is zero. For a norm in a
context containing \(v\), the same conclusion follows directly from
\(2v=0\). The binary relations therefore apply over \(A_l\) to every term with exactly one occurrence of \(v\). This also permits the replacement of
\(\Delta_{x_i^2}=2\Delta_{x_i}+\Delta_{x_i}^2\) by
\(\Delta_{x_i}^2\) in \eqref{eq:mixed-operator}, on either side of \(v\).

Temporarily regard \(n,v,Z_1,\ldots,Z_r\) as independent formal
actors. Substitute
\[
             A=(1+Z_1)\cdots(1+Z_r)-1
\]
for \(a\), and let \(f_d\) be the full multilinear coefficient of
\(R(v,n,A)\), with initial letter \(l\). In a monomial with \(h\)
copies of \(a\), each \(Z_j\) is assigned to one of the \(h\) copies;
each copy receives a nonempty subsequence in increasing order.
To prove that the image of \(f_d\) in \(T_d\) belongs to \(Q_d\), split its \(n\)-input into a bracket of two independent marks. Their
commutator is the square of their product. The remaining single marked
input \(v\) has the repeated-occurrence property above, so the full
coefficient after splitting is zero by \eqref{eq:mixed-operator}.
Multilinear retention on marks and injectivity of the split on pairing
quotients now give \(f_d\in Q_d\) in \(T_d\)
(Theorem~\ref{mk:ret} and Lemma~\ref{gr:split}).

Use the order \(n<v<Z_1<\cdots<Z_r\). On a list
\(b_1,\ldots,b_m\), \(m=d-1\), the comparison functional is
\[
 L(b_1\cdots b_m)=
 \sum_{j=2}^{m-2}
 \mathbf{1}\!\left\{\max(b_1,b_j)>\max(b_{j+1},b_m)\right\}
 \quad\text{in }\F .
\]
We compute \(L\) on the formal coefficient before passage to \(T_d\).
In each summand, fix the two endpoints and the chosen adjacent interior pair that enter the comparison. Specify which positions
contain \(v,n\), the relative order of the \(s\leq4\) distinguished
\(Z\)'s, and their destination blocks. Retain only assignments
consistent with the specified positions and comparison. Enforce
nonempty blocks by inclusion--exclusion. In each of the \(s+1\)
gaps in the increasing order of the distinguished indices, every
remaining index has the same permitted destinations. Choices in that
gap are independent. A gap with an even number of destinations
contributes only its empty assignment modulo two; a gap with an odd
number contributes the series \(1/(1+z)\). The generating function
for the fixed choices is thus \(z^s/(1+z)^b\) for some
\(0\leq b\leq s+1\). Denote the resulting series by \(S(z)\).
The polynomial \((1+z^8)S(z)=(1+z)^8S(z)\) has degree at most
\(12\). Comparing the coefficients of \(z^r\) gives
\([z^r]S(z)=[z^{r-8}]S(z)\) for every \(r>12\).

For both \(r=6\) and \(r=10\), the enumeration of surjections from \(\{1,\ldots,r\}\) onto the blocks in \certprog{8} gives
\[
\begin{array}{c|rrrrrr}
\text{word}&vna&nva&van&nav&avn&anv\\ \hline
L&0&0&0&0&1&1
\end{array}
\]
\[
\begin{array}{c|rrrrr}
\text{word}&vana&avna&avan&navaa&avnaa\\ \hline
L&1&1&1&0&0
\end{array}
\]
The values \(6\) and \(10\) represent the two required residue classes
modulo eight. The recurrence gives the displayed vector in each
degree \(r\equiv2\pmod4\), \(r\ge6\). Its entries sum to one in
\(\F\), so \(L(f_d)=1\). \certprog{9}, described in Section~\ref{sec:certificate}, also computes
the generating series for this sum directly.
Since \(d\equiv1\pmod4\), \(Q_d=0\) and \(L(c_d)=1\) in the enlarged
space \(T_d^+\) (Theorem~\ref{fb:thm:sep} and Lemma~\ref{fb:lem:cubic-zero}). The enlarged class of \(f_d\) is \(c_d\).
By the presentation of \(T_d^+\), this yields an equality in the free vector space on lists expressing \(f_d\) as an odd number of full cubics
and a sum of proper cubics with nonempty combined context.

Realize \(v=\Delta_{x_u}\), \(n=\Delta_{x_i^2}\), and each \(Z_j\) as
the difference of the corresponding ordinary generator. For each cubic in this equality of lists, take the full deletion component
of the cube of the difference of the associated ordered product of
units. Keep its prescribed contexts. All these expressions vanish on
the single-\(v\) terms of \(A_l\) by the integral norm argument.
The corresponding deletion component of \(R(v,n,A)\) also vanishes.
The two expansions have identical lists in their lowest weight, so these terms cancel. With initial element
\(x_l\) these lists have group weight \(d+1\), since \(n\) is the
difference of a square. At weight \(d+2\) exactly one \(Z\)-actor \(t\) is repeated. A second \(v\) annihilates the module, and a second \(n\) raises the group weight by at least two. The translation
\(x_l\) occurs only once.

Count the lists with the two copies of \(t\) at opposite ends. In a
full cubic the first subsequence must begin with \(t\) and the third
must end with \(t\). Every other letter has two choices according
to which side of \(t\) it originally occupied. Exactly one assignment
leaves the middle subsequence empty, giving odd parity. In a proper
cubic the repeated letter comes from within the cubic and the nonempty
context prevents it from occupying both ends. For a term of \(R\)
both ends must be \(A\)-blocks. With \(h\) such blocks each other
\(Z\) has \(h-1\) choices, because its original position relative
to \(t\) excludes one end block. For \(h=2\) the count is \(1\);
for \(h=3\) it is \(2^{r-1}-1\), after excluding the assignment
with empty middle block. Only \(avna\) and \(avnaa\) have the required
ends, and their parities cancel. Thus the odd number of full cubics
gives opposite-end value \(1\) for every \(t\).

Distinguish the two occurrences of \(t\) and replace the square at \(i\) by its unsquared input. Denote the resulting vector by \(g_t\in T_{d+1}\). Allocate independent mark
pairs to \(t\) and \(i\), and one independent mark to every other name.
In particular the initial generator \(l\) and the actor \(u\) have
abelian normal closures. The mixed-group relation therefore holds.
In full support on these \(d+2\) marks only the term indexed by
\(t\) contributes. Its value is the bracket split at \(i\) of
\(D_tg_t\), where \(D_t\) sums the two orders at \(t\), because the
square of a product of two marks is their commutator. Higher weights
vanish in this marked group. Split injectivity on the pairing quotient
gives \(D_tg_t\in Q_{d+1}\). Order the two separated \(t\)-actors
first for the source functional in this degree. As
\(d+1\equiv2\pmod4\), the identity \(E_t=(B+L)D_t\) and
\(E_t(g_t)=1\) identify \(D_tg_t\)
with the unique nonzero vector of this line (Theorem~\ref{fb:thm:sep}).

If the canonical two-double lines vanish, every term in the asserted relation is zero. Otherwise normalize these lines with \(t\) as the last fold.
Any two terminal representatives with this value under the opposite-end test have
the same \(D_t\)-image. Their difference folds to zero by the
single-repeat theorem at \(d+1\equiv2\pmod4\) (Theorem~\ref{fb:thm:repeat}).
Deleting at the still single \(i\) before reweighting it by its square
places the resulting ambiguity in \(\gamma_{d+3}\). Thus the
\(t\)-term represents \(e_{it}\) in weight \(d+2\).
Finally \(e_{il}\) and \(e_{iu}\) can each be represented with the
generator with abelian normal closure as the doubled input. The two occurrences
meet in its abelian normal closure and give zero in \(G\).
The relation therefore sums to \(O_i=0\) there.
\end{proof}

\section{Lifting the star relation to the relatively free group}

Fix \(d\ge9\) with \(d\equiv1\pmod4\), and put \(n=d+1\).
Write \(F=F_{\D}(d)\), \(\gamma_s=\gamma_s(F)\), and
\(N_x=\langle x^F\rangle\) for a named generator \(x\).
An element has full support if deletion of any one of the \(d\) generators
sends it to the identity.

\begin{lemma}[Lifting with a prescribed second name]\label{lem:protected-kernel}
Let \(\ell,q\) be distinct generators. If a full-support element
\(z\in\gamma_{n+1}\) belongs to \(N_\ell'\gamma_{n+2}\), then its image
in \(\gamma_{n+1}/\gamma_{n+2}\) is a sum of full-support ordinary
brackets of weight \(n+1\), each containing at least two occurrences
of \(\ell\) or at least two occurrences of \(q\). The generator \(q\)
may be chosen arbitrarily among the generators distinct from \(\ell\).
If \(z\in N_\ell'N_u'\gamma_{n+2}\) for distinct \(\ell,u\), the same
conclusion holds with the pair \(\ell,u\).
\end{lemma}

\begin{proof}
Choose a lift of \(z\) modulo \(\gamma_{n+2}\) in the derived subgroup of the normal closure of \(\ell\) in the absolutely free group. For two names, choose the lift in the product of the two corresponding derived subgroups. For each
deletion \(\delta_i\) replace the lift \(v\) successively by
\(v\delta_i(v)^{-1}\). Its image remains \(z\) modulo \(\gamma_{n+2}\).
The chosen kernel is stable under deletion, and the deletions commute,
so each successive difference remains in the kernels of the preceding deletions.

Collect the lift in the absolutely free nilpotent group of class \(n+1\).
Every Hall commutator contributed by the derived subgroup of the normal closure of \(\ell\) has at least two occurrences of that generator. Indeed, a
conjugate of \(\ell\) collects in brackets containing \(\ell\), and
commuting two such products adds their occurrence vectors. Further
commutation during collection, including conjugation, preserves this
lower bound. Equivalently, in the integral Magnus expansion of a
commutator of two elements \(g,h\in N_\ell\), the expression
\[
 g^{-1}h^{-1}\bigl((g-1)(h-1)-(h-1)(g-1)\bigr)
\]
for \([g,h]-1\) has at least two copies of the letter for \(\ell\)
in every monomial. In the product of the two derived normal closures,
each Hall bracket therefore has a repetition of \(\ell\) or of \(u\).
All nonzero coordinates have full support, since deleting a letter
preserves the Hall coordinates on the surviving letters. The first
possible weight is \(d+1=n\), where exactly one name is doubled.
The weight-\(n+1\) coordinates already have the required repetitions.

In the weight-\(n\) coordinates with \(\ell\) doubled, distinguish its two occurrences by \(X,Y\), and denote the resulting multilinear vector by \(f\in T_n\). The sum of all the weight-\(n\) coordinates is zero in \(\gr_n F\), since
\(z\in\gamma_{n+1}\). Substitute \(XY\) for \(\ell\) in this equality
and retain the full-support component on the \(n\) distinct names.
The terms with \(u\) doubled used \(\ell\) only once and contribute
zero. The resulting equality is \(D_a f=0\), where \(a=\{X,Y\}\),
because the distinct-name space \(T_n\) is retained in \(\D\).

To express this kernel element, use the presentation from the proof of Theorem~\ref{fb:thm:repeat}. Put \(S=\im D_a\). For \(n\equiv2\pmod4\)
the opposite-end test has the form \(E_a=(B+L)D_a\) in an order with
the designated ends. Thus \(E_a(f)=0\). Modulo \(S\), the simultaneous
kernel of \(D_a,E_a\) is generated by modified insertions \(t(h)\) of
multilinear brackets \(h\) on the other \(n-2\) names and a residual
space \(j(Q_{n-1})\). Here \(Q_{n-1}=0\) since \(n-1\equiv1\pmod4\).
The initial name in each shorter bracket may be chosen separately.
Indeed, in the notation of that proof the class \(s(h)\) modulo the
intermediate subspace \(J\) is independent of the initial name.
Its modified lift \(t(h)\) belongs to \(\ker D_a\), and the residual
part of \(J\cap\ker D_a\) modulo \(S\) lies in \(j(Q_{n-1})\).
The adjacent-bracket formula in the same proof sends an insertion
at a bracket actor \(H\), after \(X,Y\) are both identified with
\(\ell\), to the three actor lists
\[
                   AHA+A^2H+HA^2,\qquad A=\operatorname{ad}(\ell),
\]
where adjoints act on the right. The relations giving this formula
hold on the distinct names modulo \(S\).

Choose signed products of ordinary weight-\(n\) brackets representing the two sides on the \(n\) distinct names. Their discrepancy in the next weight can be controlled before identification. Their difference is a full-support element of
\(\gamma_{n+1}\) in the relatively free group on those names. Lift it
to the ordinary \(\gamma_{n+1}\) of the absolutely free group and
apply all deletion differences again. Its class at weight \(n+1\)
is a sum of brackets retaining every one of the \(n\) distinct names.
After identification all these errors have two occurrences of \(\ell\).
The same lifting argument applies to either choice of sign in a binary relation. An element \((1+(X\,Y))g\) can itself be lifted as
\(G(G^{(X\,Y)})^{-1}\), which folds to the identity exactly.

Expand \(h\) into left-normed brackets rooted at \(q\) by Jacobi.
Interchanging the first two arguments of an outer bracket gives each
summand the form \([y,[q,b],w,\ldots]\) in the binary layer. The
names \(q,b,y,w\) are distinct, and the bound on \(d\) ensures that
the suffix starting with \(w\) exists. Choose the initial name \(y\)
for this summand. The displayed actor formula now has root \(y\),
actor \(H=\operatorname{ad}([q,b])\), and suffix \(w,\ldots\).

Write \(h_0=[q,b]\) as an ordinary group commutator. The defining
identity of \(\D\)
\[
 \lambda(y,x,w)=
 [y,x,x,x,w]\,[y,x,x,y,w,x]\,[y,x,x,w,x,w,w]\,[w^2,x,y^2,x,x]=1
\]
gives \(\lambda(y,\ell h_0,w)\lambda(y,\ell,w)^{-1}=1\).
In the first factor its weight-six change, before appending the
remaining suffix, is the sum of the three brackets obtained by
replacing exactly one \(x\) by \(h_0\) and the other two by \(\ell\).
These give the three actor lists above. Choose their ordinary signs
using the distinct-name lifting argument. The changes in the second
and third factors begin at weights seven and eight, respectively.
The ordinary weight-five initial term of the last factor is linear in
each of \(w^2,y^2\), and each square contributes an integer factor
of two. Consequently each of its weight-six coefficients after a
single \(h_0\) replacement is divisible by four. Upon appending
the remaining suffix, the corresponding weight-\(n\) Hall powers
vanish in \(F\), whose exponent divides four.

To track the higher terms over the integers, assign three distinct pairs of slots \(X_j,H_j\) to the three occurrences of
\(x\) in each factor. Use \(X_jH_j\) in the changed word and \(X_j\)
in the unchanged word. The deviation becomes trivial when all \(H_j\)
are deleted, and also when both letters at any single slot are
deleted. Every nonzero Hall term therefore contains some \(H_j\) and
at least one letter from each of the three slots. Set \(X_j=\ell\) and \(H_j=[q,b]\). A term with just one occurrence
of an \(H_j\) must contain an \(X_j\) from each of the other two slots
and hence contains \(\ell\) twice. A term with at least two occurrences
of the \(H_j\)'s contains \(q\) twice after expanding the commutators.
A term with no \(X_j\) has an \(H_j\) in each slot. Together with
\(y,w\), its specialized weight before appending the suffix is at
least \(2+3\cdot2=8\). The suffix has length \(n-6\), so such a term
lies in \(\gamma_{n+2}\). Every term that survives through weight
\(n+1\) therefore contains \(\ell\), and some \(H_j\) supplies both
\(q\) and \(b\). Deletion of either \(y\) or \(w\) annihilates each
factor of the deviation, so both occur. The appended suffix supplies
the remaining names. Conjugation and further collection preserve the
stated occurrence lower bounds. Modulo \(\gamma_{n+2}\), the three weight-\(n\) brackets thus equal a product of full-support weight-\(n+1\) brackets, each with one of the required repetitions. In the two-name case
use \(q=u\) for the terms with \(\ell\) doubled, then interchange
\(\ell,u\) for the remaining terms.
\end{proof}

\begin{lemma}[The unrestricted star relation]\label{lem:liftstar}
For \(d\ge13\) with \(d\equiv1\pmod4\), the normalized two-double
classes \(e_{ab}\) on \(d\) names satisfy
\[
               O_i=\sum_{j\ne i}e_{ij}=0
               \qquad\text{in }\gr_{d+2}F_{\D}(d)
\]
for every \(i\).
\end{lemma}

\begin{proof}
Permutations act transitively on the two-double lines. If they all vanish the relation follows, so assume that they are nonzero. Fix distinct \(i,\ell,u\). By
Lemma~\ref{lem:mixed}, the star \(O_i\) vanishes at weight \(d+2=n+1\)
in the quotient imposing abelian normal closures at \(\ell,u\). A
full-support product \(z\) of ordinary representatives of its edges
therefore belongs to \(N_\ell'N_u'\gamma_{n+2}\). This product is the kernel obtained by imposing the two normal-closure conditions and truncating at the stated weight.
By Lemma~\ref{lem:protected-kernel}, \(z\) is a sum at weight \(n+1\)
of full-support brackets with \(\ell\) or \(u\) repeated.

Group these brackets by exact multiplicities. A profile has one triple
or two doubles. To test one profile \(p\), split its names into the
indicated numbers of distinct letters and retain full support at the
same weight. A different profile has too few occurrences of some name
and contributes zero. The full polarization of a normalized edge lies
in \(Q_{n+1}\), so the equality to the edge sum puts the contribution
of each error profile in \(d_p(N_p^{-1}(Q_{n+1}))\). This isolation
uses the distinct-name test before identification. By
Lemmas~\ref{lem:profiles} and~\ref{lem:normalization}, a triple
contributes zero since \(n+1-1\) is even, and each two-double
contribution is a multiple of its normalized edge. Every surviving
error edge meets \(\{\ell,u\}\).

Pass to the formal \(\F\)-space on the edges. Choose
\(v\notin\{i,\ell,u\}\). The relation just obtained has coefficient
one at \(iv\), so the unrestricted relation space is nonzero.
Lemma~\ref{lem:faces} gives coefficient sum zero on every triangle
for every vector in that space. Fixing a base vertex shows that the solutions to the triangle equations are exactly the cuts \(c_{ab}=t_a+t_b\).
The cut space is the permutation module modulo its constant line.
Since \(d\) is odd, the constant line complements the
even-coordinate-sum subspace in \(\F^d\). The cut space is thus
isomorphic to this subspace as a permutation module. A nonzero vector in this subspace has two unequal entries. Adding its image under the transposition of the corresponding vertices gives a vector supported on those two vertices. The permutations of that
vector span the subspace. Hence the cut space is simple, and its
nonzero permutation-invariant relation subspace equals the whole
space. In particular every star vanishes.
\end{proof}

\section{The relations on all incoming faces}\label{sec:rows}

\begin{lemma}\label{lem:rows}
Fix an odd integer \(d\ge13\). Use \(1\le k\le d\) when
\(d\equiv3\pmod4\) and \(2\le k\le d\) when \(d\equiv1\pmod4\).
For a \(k\)-subset \(A\) of the \(d\) names, let \(p\) be the
partition with a double at each member of \(A\) and singletons elsewhere.
Write \(e_A\) for the generator of \(d_p(N_p^{-1}(Q_{d+k}))\)
if this line is nonzero, and write \(e_A=0\) if the space vanishes.
Within either of the stated ranges of \(k\), every \((k-1)\)-subset
\(B\) satisfies
\[
                  \sum_{j\notin B} e_{B\cup\{j\}}=0
                  \qquad\text{in }\gr_{d+k}F_\D(d).
\]
In the remaining case \(k=1\) and \(d\equiv1\pmod4\), the zero-norm space \(d_a(\ker D_a)\) vanishes.
\end{lemma}

\begin{proof}
First let \(d\equiv3\pmod4\). By Lemma~\ref{lem:firststar} the one-double classes satisfy \(\sum_j h_j=0\) in weight \(d+1\). To determine the effect of the simultaneous group substitutions \(x_b\mapsto x_b^2\) for \(b\in B\) in weight \(d+1+|B|\), let \(W\) be a full-support product representing the original relation. Lift its value in \(F_{\D}(d)\) to an element of \(\gamma_{d+2}\) of the absolutely free group. Replacing the lift successively by its quotient by its deletion in each \(b\) retains its value in \(F_{\D}(d)\). Collect through the required finite weight. Every remaining bracket uses every \(b\in B\), so its image gains at least \(|B|\) in the lower exponent-two series, which agrees here with the lower central series. The discrepancy therefore has zero component in the target weight.

A summand with \(j\in B\) gains at least one extra weight since the \(j\)-slot was already doubled. If \(j\notin B\), take \(j\) as the last fold in Lemma~\ref{lem:normalization}. Every nonzero vector on the target line has a representative with this last fold, opposite-end value one, and square substitutions at the names in \(B\). The difference of two such terminal representatives has opposite-end value zero and transposition sum in \(Q_{d+1}\). By the interchange formula, this sum is in the split image. Its intersection with \(Q_{d+1}\) is zero. The single-repeat theorem then makes their folded difference zero. The preceding deletion argument preserves this equality after all reserved square substitutions. Thus the surviving term is \(e_{B\cup\{j\}}\) whenever the target line is nonzero.

Now let \(d\equiv1\pmod4\). At \(k=1\) the zero-norm line vanishes by the single-repeat theorem since \(d+1\equiv2\pmod4\). The larger space \(d_a(D_a^{-1}(Q_{d+1}))\) can be nonzero, as the terminal fold in Lemma~\ref{lem:mixed} illustrates. If \(k\ge2\), choose \(i\in B\). Lemma~\ref{lem:liftstar} gives the unrestricted weight-\((d+2)\) relation \(O_i=\sum_{j\ne i}e_{\{i,j\}}=0\), with zero terms when the edge lines vanish. Represent the edge by the final fold at \(j\) and the reserved square at \(i\). Perform the square substitutions in \(B\setminus\{i\}\). The filtration argument again makes the terms with \(j\in B\) vanish, and uniqueness for the final fold identifies each surviving term. If the target line is nonzero, its representation in Lemma~\ref{lem:normalization} factors through the two-double line in this order. The support-preserving substitution therefore forces the two-double line to be nonzero whenever the target line is nonzero. At \(k=d\), the row consists of the single top face, so it vanishes as well.
\end{proof}

\section{Detection on full support and the weight cutoff}

For a functor \(C\) on finite-dimensional binary vector spaces, put
\[
 C[r]=\Bigl(\prod_{i=1}^{r}(1-C(d_i))\Bigr)C(\F^r),
\]
where \(d_i\) deletes the \(i\)-th basis vector.  The factors in the product are commuting idempotents, and \(C[r]\) is the intersection of the deletion kernels.
Passage to this summand is exact on sequences of functors. For surjectivity, apply the same projector to a preimage of any full-support vector in the quotient.  At any rank the complementary coordinate idempotents
decompose the value of \(C\) according to its exact support.  The
summand on a subset of size \(r\) is identified with \(C[r]\) by the
inclusion and retraction of its coordinate span.

\begin{lemma}\label{lem:two-columns}
Let \(M(V)=\Lambda^a V\otimes\Lambda^b V\) with \(m=a+b\) odd.
Every nonzero subquotient \(C\) of \(M\) satisfies \(C[m]\ne0\)
and \(C[s]=0\) for \(s>m\).  In particular \(M\) has finite length.
\end{lemma}

\begin{proof}
With respect to the coordinate basis, \(M[r]\) has basis tensors
indexed by pairs \((A,B)\) of subsets of sizes \(a,b\) with
\(A\cup B=\{1,\ldots,r\}\).  Thus \(M[s]=0\) for \(s>m\), which also
holds for its subquotients.  If \(C\) is nonzero, the coordinate decomposition gives a nonzero summand \(C[r]\) in some rank.

Fix a coordinate \(x\) among these \(r\) coordinates.  Split it into
two new coordinates by \(e_x\mapsto e_++e_-\), retain all other old
coordinates, and project onto full support in this \((r+1)\)-space.
Denote the resulting operator by \(\Delta_x\).
For each original coordinate \(z\ne x\), define a linear map \(T_z\) to the original space by
\[
   e_+\longmapsto e_z,\qquad e_-\longmapsto e_x,\qquad
   e_z\longmapsto e_x.
\]
All other old basis vectors are fixed.  Write
\(P_x=\sum_{z\ne x} M(T_z)\Delta_x\).
If \(x\) occurs in exactly one column, the split has no full-support term.
If it lies in both columns, there are two terms with \(+\) and \(-\)
in opposite columns.  For a singleton \(z\), exactly one survives
\(T_z\), namely the one putting \(+\) in the column containing the
old \(z\).  This term returns the original tensor.  For a double
\(z\), each term acquires two copies of \(e_x\) in one column.
The number of singleton coordinates is \(2r-m\), which is odd.
Consequently \(P_x\) is the diagonal projector onto the tensors
with \(x\in A\cap B\).

Sums and compositions of the functor maps preserve subfunctors and descend to quotients. The formulas for these operators therefore hold on every subquotient.  When \(r<m\), every
full-support tensor has at least one double, giving
\[
          \prod_{x=1}^{r}(1-P_x)=0\qquad\text{on }M[r].
\]
The identity descends to \(C[r]\).  Every \(P_x\) on \(C[r]\)
factors through \(C[r+1]\).  Thus \(C[r+1]=0\) would force
\(C[r]=0\) for \(r<m\).  Starting with a nonzero support summand
and iterating proves \(C[m]\ne0\).
Every strict inclusion of subfunctors of \(M\) now gives a strict
inclusion on full support at rank \(m\), by exactness and the result
for its nonzero quotient.  The finite dimension of \(M[m]\) bounds
the length of any such chain.
\end{proof}

\begin{theorem}\label{thm:cutoff}
For \(F=F_{\D}(\aleph_0)\) and \(H=R_{\T}(F)\) one has
\[
                       H\cap\gamma_{25}F=1 .
\]
\end{theorem}

\begin{proof}
Fix a weight \(n\ge25\).  Let \(Z_n^{(m)}\) denote the image in
Lemma~\ref{lem:exterior} having odd total exterior degree \(m\), with
\(k=n-m\) and \(0\le k\le m\).  By Lemma~\ref{lem:two-columns} each
of its simple constituents has maximum full-support rank exactly \(m\).
Summands with different \(m\) have disjoint sets of simple constituents.
Their sum inside \(L_n\) is therefore direct. A nonzero intersection with the sum of the earlier images would have a simple
constituent in common with one of them, by finite length.

Every subfunctor \(X\) of this sum also splits into its intersections
with the individual summands.  For two complementary groups of
summands \(A,B\), the projection images of \(X\subseteq A\oplus B\)
satisfy the natural isomorphism
\[
    \frac{\operatorname{pr}_A X}{X\cap A}
        \ \simeq\ \frac{\operatorname{pr}_B X}{X\cap B}.
\]
It sends the first coordinate of an element of \(X\) to its second
coordinate modulo \(X\cap B\).  If the two isomorphic quotients were nonzero, a simple constituent of either would occur in both summands. Thus both quotients vanish. This proves the splitting for two summands, and induction gives the general case.

Apply the decomposition to the subfunctor \(\mathcal H_n\subseteq Z_n\).
If \(\mathcal H_n\ne0\), then \(\mathcal H_n\cap Z_n^{(m)}\) is nonzero for some \(m\).
It is a subquotient of \(\Lambda^k\otimes\Lambda^{m-k}\), so it contains
a nonzero full-support vector \(h\) at rank \(m\).  Lift \(h\) through
the surjection from the exterior tensor product, then project its
preimage to full support.  At rank \(m\) the two column subsets of a
full-support basis tensor are complementary.  The preimage therefore
gives coefficients \(c_J\in\F\) on the \(k\)-subsets \(J\) of the
\(m\) names. Its basis terms map into \(d_p(\ker N_p)\), with
double names in \(J\) and single names in its complement, by
Lemma~\ref{lem:exterior}. For \(k\ge1\), a nonzero such term is
the normalized face of Lemma~\ref{lem:normalization}, since
\(d_p(\ker N_p)\subseteq d_p(N_p^{-1}(Q_n))\) and the latter
has dimension at most one.
For \(k=0\) the full-support term is multilinear in weight \(n=m\). Its value on the marked group is zero, so multilinear retention gives \(h=0\).

If \(k=1\) and \(m\equiv1\pmod4\), every disjoint basis term has
one doubled name \(t\), and its image lies in \(d_t(\ker D_t)\).
Here \(n=m+1\equiv2\pmod4\), so Lemma~\ref{lem:profiles} gives
\(d_t(\ker D_t)=0\). All basis terms of the full-support preimage
therefore map to zero, contradicting \(h\ne0\). Here the exterior source supplies the zero-norm condition. At an intermediate fold in Lemma~\ref{lem:normalization}, \(D_t f\in Q_n\) can be nonzero.

The remaining cases have \(1\le k\le m\) and either
\(m\equiv3\pmod4\) or \(k\ge2\). Since \(h\ne0\), at least one
basis term has nonzero image. Permutations of the \(m\) names act
transitively on the \(k\)-subsets, so all the corresponding profile
lines are nonzero. Thus each \(c_J\) is a coefficient of the
normalized generator \(e_J\). Choose a representative of \(h\) in \(H(\F^m)\cap\gamma_n F_{\F^m}\).  Successively replace it by
\(w d_i(w)^{-1}\) for every name.  These operations preserve its
leading class because \(h\) lies in every deletion kernel.  They give
a word in the kernel of every individual deletion that is still a law of \(\T\).
The difference between this word and the indicated product of face
representatives belongs to \(\gamma_{n+1}F_{\F^m}\).  For \(k<m\)
these are the hypotheses of Lemma~\ref{lem:faces} for the chosen
coefficients, including the possibility of relations among the face
representatives.

Write \(e=\sum_{i=1}^m e_i\), and regard \(c=(c_J)\) as a vector in
\(\Lambda^k\F^m\) with its subset basis.  For \(k<m\) the face
equations give \(e\wedge c=0\), and this equality also holds at
\(k=m\) because \(\Lambda^{m+1}\F^m=0\).  Take \(f\) to be the first coordinate functional. Then \(f(e)=1\).
On an exterior basis element \(e_J\), its contraction \(\iota_f\)
removes the index \(1\) when \(1\in J\) and is zero otherwise.
The contraction rule over \(\F\) gives
\[
  \iota_f(e\wedge c)+e\wedge\iota_f(c)=c,
\]
so \(c=e\wedge\iota_f(c)\) is a sum of incoming rows.  For a
\((k-1)\)-subset \(B\) the row is
\(e\wedge e_B=\sum_{j\notin B} e_{B\cup\{j\}}\).  At \(k=m\)
each such row is the sole top face.  As \(n=m+k\le2m\), the
assumption \(n\ge25\) gives \(m\ge13\). The cases retained above
are precisely in the range of Lemma~\ref{lem:rows}, which makes each incoming row zero in the unrestricted \(\D\) layer.
Their sum represents \(h=0\), a contradiction.

We have shown that all the layers \(\mathcal H_n\) vanish for \(n\ge25\)
in every finite rank.  Take \(w\in H\cap\gamma_{25}F\) and choose
a finite set of free generators supporting a word for \(w\).
Retract \(F\) onto the relatively free group on this set.  The
retraction fixes \(w\) and places it in the corresponding finite-rank
intersection at weight \(25\).  Induction on the weight, using the vanishing of the successive layers, puts this element in every lower central subgroup of the finite-rank group.
The finite-rank exponent-four group is a finite \(2\)-group and hence
nilpotent.  It follows that \(w=1\).
\end{proof}

\section{The three characteristic factors}\label{sec:five}

Let \(L_j=\M\vee(\D\cap\Scal_j)\). For $j\ge3$, saturation gives $L_j=\T\vee(\D\cap\Scal_j)$. Passing to law subgroups converts a join to an intersection, and quotienting by $F^{(j)}$ imposes the $j$th derived law. Hence $R_{L_j}(F)=H\cap F^{(j)}$. We apply the interval criterion of Proposition~\ref{prop:inputs} by considering the following three characteristic factors of the law subgroup. Index the free generators by \(\mathbb Z\). The five endomorphisms are the two shifts \(\sigma^{\pm1}\), the transposition \(\tau\) of \(x_0,x_1\), the multiplication \(\mu(x_0)=x_0x_1\), and the deletion \(\delta(x_0)=1\). Each of the last three maps fixes every generator whose image has not been specified.

\begin{proposition}\label{prop:five}
Fix $j\ge3$ and put $I=R_{L_j}(F)$. Each invariant subspace of each of the three binary spaces
\[
        I/I^2,\qquad I^2/\gamma_3 I,\qquad \gamma_3 I
\]
is generated under the five maps by finitely many representatives supported on at most \(24\) names. In particular, invariant subspaces in each factor satisfy the ascending chain condition.
\end{proposition}

\begin{proof}
The equality above gives $I\le H$ and $I\le F^{(j)}\le F^{(3)}\le\gamma_8F$. Theorem~\ref{thm:cutoff} therefore gives \(\gamma_4 I\le H\cap\gamma_{32}F=1\). Since \(I/I^2\) has exponent dividing two, it is abelian. In particular,
\(\gamma_3 I\le [I,I]\le I^2\), so the three successive quotients in
the statement are defined. In the class-two quotient \(I/\gamma_3I\), the fourth-power formula gives \([a,b]^6=1\), hence every commutator has order dividing two, and squares are central of order dividing two. In \(I\), therefore, \([a,b]^2\in\gamma_3I\le Z(I)\). Since \([a,b,c]\) is central, \([a,b,c]^2=[[a,b]^2,c]=1\). Thus all three factors are elementary abelian.

Conjugating the given transposition by shifts gives every adjacent transposition, and hence every permutation with finite support. Conjugation by these permutations realizes multiplication at any ordered pair of distinct indices and deletion at any index. Given images for finitely many input letters, first move the inputs to pairwise distinct temporary letters outside the desired outputs. For each temporary letter \(h\) with prescribed image \(y_1\cdots y_m\), apply successively the substitutions \(h\mapsto hy_m,\ldots,h\mapsto hy_1\), then delete \(h\). Each \(y_j\) can be taken to be an original generator since an inverse equals its cube. A word of length zero requires only deletion. Since the temporary letters are distinct and do not occur in the prescribed images, this construction realizes the simultaneous substitution in the group, also when output words share letters or contain original input names. It includes inner substitutions on a finite support and descends to each additive factor.

For an invariant subspace, let \(K\) be its inverse image in the numerator of its factor. It is invariant under every endomorphism of \(F\) by the preceding substitution argument. In particular, it is normal in \(F\), and \(K\le I\le H\). For each of the finitely many names occurring in \(w\in K\), replace every current factor \(v\) by the product
\[
                    (v\,d_i(v)^{-1})\,d_i(v).
\]
Both factors lie in \(K\). Deleting \(i\) annihilates the first factor, while the second has no occurrence of \(i\). Each condition already obtained at another name persists in both factors because deletions commute. In this way \(w\) becomes a product of elements of \(K\), each of which becomes the identity on deletion of any generator in its support. A factor on \(s\) names belongs to \(\gamma_s F\). In fact, on the abelianization and then on each successive layer of weight \(t<s\), every spanning bracket omits at least one of the \(s\) names, so the product of their deletion differences acts as zero. By Theorem~\ref{thm:cutoff} all factors on at least \(25\) names are trivial. Relabel the others onto the first \(24\) generators. These representatives lie in a finite relatively free group, so their images form a finite generating set for the original subspace under addition and the five maps.

The union of any ascending chain has a finite generating set, which lies in one member of the chain. The chain therefore stabilizes. To relate this condition to the interval criterion, consider the corresponding law subgroups. The relative law subgroups of the varieties in \([L_j,\D]\) are precisely the subgroups of \(I\) invariant under every endomorphism of \(F\). From a nonstabilizing ascending chain in any one of the three factors, choose a strictly increasing subsequence and take inverse images in its numerator. This gives a strictly increasing chain of such law subgroups. Its union has no finite generating set under substitution. Conversely, given an ascending chain of fully invariant subgroups contained in \(I\), intersect each term with \(I,I^2,\gamma_3I\) and take the three successive images. If these three image chains stabilize, lift an element successively through all three factors to see that the original chain stabilizes. Finally, a subgroup without a finite set of fully invariant generators gives a strict ascending chain by adjoining one new word at each stage.
\end{proof}

\section{A binary certificate for the mixed quotient}\label{sec:certificate}

Both finite algebra calculations for the mixed quotient use binary coordinates. Bit $i$ records the coefficient of the $i$th basis word. The pivot of a nonzero relation is its largest nonzero index, and elimination proceeds in decreasing pivot order. Thus a reduced vector is supported on the nonpivot indices. To obtain the invariant relation space, adjoin the reduced images of basis rows under the prescribed operations whenever they enlarge the span. The dimension increases at each addition. Once the span is stable, linearity identifies it with the closure of the initial relations.

Order the words on $A,X$ first by length and then lexicographically, beginning with the empty word. In the algebra truncated after length eight, take the ideal spanned by the cubes of $g-1$ and their left and right multiples, with $g$ ranging over the positive words of length at most four in $1+A,1+X$. Repeated left and right multiplication by $A,X$ gives this ideal.
There are 19 nonpivot indices and every word of length eight reduces to
zero. Let $D=19$ and let $e_i$ denote the resulting quotient basis.
In the space with one distinguished actor $u$, coordinate $iD+j$
represents $e_i u e_j$. For $h=g-1$ the initial relations are
\[
             h^2u g+h u g h+u g h^2=0.
\]
The relation space is closed under multiplication by a letter on either side and under replacement of $u$ by its conjugate under either generating unit. The resulting
quotient has dimension 45. With $N=X^2$, \certprog{8} gives zero for the image in this quotient of the sum of the eleven terms in~\eqref{eq:mixed-operator}.

For the comparison functional, order the actors by $N<u<Z_1<\cdots<Z_r$. In each template, sum over the surjections assigning the $Z_i$ to the occurrences of $a$, preserving the order of the assigned labels within each occurrence. For the resulting list
$s_0,\ldots,s_{m-1}$ it sums, over the binary field, the comparisons
\[
 \max(s_0,s_j)>\max(s_{j+1},s_{m-1}),\qquad 1\le j\le m-3.
\]
For both $r=6$ and $r=10$, \certprog{8} gives the template values
\[ (0,0,0,0,1,1,1,1,1,0,0). \]
The periodicity argument for the mixed
quotient extends these two computations to the required larger values
of $r$.

\paragraph{A finite certificate for every arity of the comparison test.}
To determine the comparison values simultaneously in every arity, let
\(L_w(r)\in\mathbb F_2\) be the sum of the comparison functional on the
surjective allocations for a fixed template \(w\). The arguments that
can occur at the four positions read by a comparison are distinct.
Let \(s\) be the number of these arguments among the \(Z\)-labels. Since the only
other arguments are \(N,u\), one has \(2\le s\le4\). Fix which of \(N,u\) are distinguished and specify the occurrence of \(a\) assigned to each of the \(s\) distinguished \(Z\)-labels, listed in increasing order. Their positions in the expanded list now
determine the first, interior left, interior right and last distinguished
arguments \(f,i,j,l\), respectively. Retain the data precisely when
\(\max(f,i)>\max(j,l)\) in the original actor order. Every argument
must occupy an address between \(f,l\) inclusive and outside the open
interval between \(i,j\). These conditions say precisely that
\(f,l\) are endpoints and \(i,j\) are adjacent. The same restrictions apply to either of the two fixed arguments that has not been distinguished.

Inclusion--exclusion over the \(a\)-blocks with no distinguished argument enforces occupancy of every block. All signs are positive in characteristic two. In each of the \(s+1\) gaps in the ordered
list of distinguished \(Z\) labels let \(h\) be the number of allowed
destinations for another index in that gap. A run of \(t\) indices
has \(h^t\) allocations, so the run has series \(1\) if \(h\) is even
and \(1/(1+z)\) if \(h\) is odd. Distinct gaps are independent.
Consequently a term with \(b\) odd gaps contributes
\(z^s(1+z)^{8-b}\) to the polynomial
\[
       P_w(z)=(1+z^8)\sum_{r\ge0}L_w(r)z^r.
\]
In the template order of \certprog{9}, its eleven
coefficient masks, with bit \(i\) representing \(z^i\), are
\[
 (0,0,0,0,\mathtt{3fc},\mathtt{3fc},\mathtt{3fc},\mathtt{cc},
       \mathtt{3fc},\mathtt{2a8},\mathtt{198})_{16}.
\]
\certprog{9} obtains these masks by indexing each position in an expanded list by its template position and a secondary coordinate. Inside an \(a\)-block even
positive coordinates represent distinguished indices, and odd
coordinates represent intervening gaps. The two distinguished
comparison pairs retain their order in the expanded list.
Expanding the series \(P_w(z)/(1+z^8)\) gives the coefficient vector
\((0,0,0,0,1,1,1,1,1,0,0)\) in every degree
\(r\equiv2\pmod4\) with \(r\ge6\). For the sum of the eleven templates one can also read off the parity
without separating congruence classes. Over \(\F\), addition of the
eleven numerator polynomials gives
\[
 \sum_w P_w(z)=z^2+z^3+\cdots+z^9=z^2(1+z)^7.
\]
Here the four occurrences of \(\mathtt{3fc}\) cancel, and the remaining
three nonzero masks have binary sum \(\mathtt{3fc}\). Since
\(1+z^8=(1+z)^8\), the sum of the eleven series is \(z^2/(1+z)\).
Its coefficient is one in every degree \(r\ge2\), in particular at every
arity required in Lemma~\ref{lem:mixed}.

\section{The finite basis theorem}\label{sec:main}

\begin{theorem}\label{thm:main}
Every subvariety of the Burnside variety defined by \(x^4=1\) has a finite
basis of group identities.
\end{theorem}

\begin{proof}
Let \(F=F_\D(\aleph_0)\) and \(H=R_\T(F)\). The verbal subgroup of \(F\)
corresponding to \(\D\cap\Ncal_{24}\) is \(\gamma_{25}F\). The
correspondence between subvarieties of \(\D\) and fully invariant
subgroups of \(F\) reverses inclusion and takes joins to intersections
\cite{NEUMANN}. By Theorem~\ref{thm:cutoff},
\(H\cap\gamma_{25}F=1\), so
\[
                   \D=\T\vee(\D\cap\Ncal_{24}).
\]
For every group \(G\), induction using
\([\gamma_aG,\gamma_bG]\le\gamma_{a+b}G\) gives
\(G^{(j)}\le\gamma_{2^j}G\). For a group of class at most \(24\) this gives
\(G^{(5)}\le\gamma_{32}G\le\gamma_{25}G=1\).
Thus \(\Ncal_{24}\le\Scal_5\).
Proposition~\ref{prop:inputs} gives \(\T=\M\vee(\T\cap\Scal_3)\).
It follows that, for \(\mathcal S=\D\cap\Scal_5\),
\[
                         \D=\M\vee\mathcal S.
\]

By definition \(L_5=\M\vee(\D\cap\Scal_5)\), so the preceding
equality gives \(L_5=\D\). The interval \([L_5,\D]\) therefore consists
of \(\D\) alone. Its relative identity basis inside \(\D\) is empty.
Proposition~\ref{prop:inputs}, applied with \(j=5\), now gives a finite
basis among all groups for each subvariety of \(\B\). The passage from
a relative basis to an absolute basis uses the three defining laws of
\(\D\), as in the proof of that proposition.
\end{proof}

\section*{Acknowledgment}
The authors acknowledge the use of AI tools for exploratory discussions and language refinement during the preparation of this work.

\makeatletter
\@setaddresses
\global\let\addresses\@empty
\makeatother

\appendix
\section{Source code for the computational certificates}\label{app:programs}
Each subsection contains the complete source of one certificate. Programs are numbered in the order in which the certificates are identified in the text. The file named above each listing can be run independently. The Python programs require Python 3.10 or later and use the standard library. Run them with assertions enabled as in the following example.
\begin{Verbatim}[fontsize=\footnotesize]
python3 -I 01_rank_four_upper.py
\end{Verbatim}
For the C++ program, compile in C++17 mode with assertions enabled:
\begin{Verbatim}[fontsize=\footnotesize]
c++ -std=c++17 -O2 03_cubic_contractions.cpp -o contractions
./contractions
\end{Verbatim}
The ancillary files include the expected outputs and SHA-256 checksums of the nine source files. Programs~\ref{cert:prog:4} and~\ref{cert:prog:9} finish silently when their assertions hold.

\subsection{Four-generator upper bound}\label{cert:prog:1}

\leavevmode\par\nopagebreak\noindent\textit{Source file.}\quad\texttt{\detokenize{01_rank_four_upper.py}}

\begin{CertSource}
"""Certify rank-four Engel/ternary law images via a truncated group algebra."""
from collections import deque
from itertools import product
from functools import lru_cache

N = 6
rad = 4
sizes = [rad**d for d in range(N+1)]
starts = [sum(sizes[:d]) for d in range(N+1)]
def fromparts(data):
    return sum(x << starts[d] for d,x in enumerate(data))
def parts(a):
    return [(a >> start) & ((1<<s)-1) for start, s in zip(starts,sizes)]
def mul(a,b):
    A,B=parts(a),parts(b); out=[0]*(N+1)
    for i,ids in enumerate(A):
        while ids:
            q=ids & -ids; t=q.bit_length()-1; ids-=q
            for j in range(N-i+1):
                out[i+j] ^= B[j] << (t*sizes[j])
    return fromparts(out)
def terms(a):
    while a:
        q=a & -a; yield q.bit_length()-1; a-=q
def left(a, j):
    return fromparts([0]+[v << (j*sizes[d]) for d,v in enumerate(parts(a)[:-1])])
def right(a, j):
    return fromparts([0]+[sum(1 << (rad*k+j) for k in terms(v)) for v in parts(a)[:-1]])
def add_basis(p,x):
    while x:
        k=x.bit_length()-1
        if k not in p:
            p[k]=x
            return x
        x^=p[k]
    return 0
def reduce(p,x):
    for k in sorted(p,reverse=True):
        if x >> k & 1: x^=p[k]
    return x

def basis_ideal():
    rels={}; q=deque()
    def insert(x):
        y=add_basis(rels,x)
        if y:q.append(y)
    words=[1]
    for n in range(N):
        words=[w^right(w,j) for w in words for j in range(rad)]
        for w in words:
            b=mul(w^1,w^1); insert(mul(b,b))
    while q:
        y=q.popleft()
        for j in range(rad):
            insert(left(y,j)); insert(right(y,j))
    return rels
@lru_cache(maxsize=4096)
def inv(a):
    # Only used on elements with constant term 1. The geometric inverse
    # is computed in the free truncated algebra before taking the quotient.
    b=a^1; h=1
    for _ in range(N): h=1^mul(b,h)
    return h
@lru_cache(maxsize=8192)
def comm(a,b):
    defect=mul(a,b)^mul(b,a)
    if not defect:return 1
    return 1^mul(inv(a),mul(inv(b),defect))
def main():
    P=basis_ideal()
    cols=tuple(sorted(P,reverse=True))
    def rem(x):
        for k in cols:
            if x >> k & 1:x^=P[k]
        return x
    assert len(P)==1526
    gen=[1^(1<<(1+j)) for j in range(4)]
    ms=[]
    for bits in range(16):
        g=1
        for i in range(4):
            if (bits >> i) & 1:g=mul(g,gen[i])
        ms.append(g)
    L={}; E={}
    def adjoin(w,basis):
        x=rem(w^1)
        if add_basis(basis,x):
            for g in gen: add_basis(basis,rem(comm(w,g)^1))
    for x,y in product(ms,repeat=2):
        h=comm(comm(y,x),x); a=comm(h,x)
        e=comm(a,x)
        adjoin(e,E); adjoin(e,L)
        b=comm(h,y)
        for z in ms:
            lambda_word=mul(comm(a,z),comm(comm(b,z),x))
            adjoin(lambda_word,L)
    assert (len(E),len(L)) == (20,39)
    print(len(P),len(E),len(L))
if __name__=='__main__':main()
\end{CertSource}

\subsection{Eight-position shortening identity}\label{cert:prog:2}

\leavevmode\par\nopagebreak\noindent\textit{Source file.}\quad\texttt{\detokenize{02_eight_positions.py}}

\begin{CertSource}
from collections import Counter
from functools import lru_cache
from itertools import product
RELATIONS = """
|01234567 |01234576 |01234675 |01234756 |01235746 |01236457 |01236475
|01236745 |01243576 |01243675 |01245736 |01246357 |01246375 |01253647
|01253674 |01254637 |01254673 |01256374 |01263457 |01263475 |01264573
|01273456 |01324567 |01324756 |01326457 |01326475 |01326745 |01327456
|01342567 |01342657 |01342675 |01342756 |01345267 |01346257 |01352647
|01352674 |01352746 |01356274 |01362745 |01423567 |01423657 |01423675
|01423756 |01523467 |01523647 |01523674 |01523746 |01623457 |01623574
|01623745 |02134567 |02134657 |02134675 |02134756 |02135647 |02135674
|02135746 |02136457 |02136574 |02136745 |02145367 |02153467 |02314567
|02314657 |02314675 |02314756 |02315647 |02315674 |02315746 |02316457
|02316574 |02316745 |02341567 |02351467 |02413567 |02415367 |03145267
|03152467 |04125367 |05123467 |12340567 01|234567 01|234576 01|234657
01|235476 01|235647 01|235674 01|235746 01|236457 01|236475 01|236574
01|236745 01|237456 01|243567 01|243576 01|243675 01|253467 01|253476
01|256374 01|263475 01|263574 01|325467 01|326457 01|342567 01|345267
0123|4567 0123|4576 0123|4657 0123|5674 012345|67 012345|76 012346|57
012356|74 0124|3567 0124|3576 0124|5637 0124|5673 012435|67 012437|56
012456|73 0125|3476 0125|4367 0125|4376 012534|76 012537|46 0126|3745
0126|4375 0127|3465 0127|3645 0127|4536 012734|56 02|134567 02|134576
02|134657 02|135476 02|135647 02|135674 02|135746 02|136457 02|136475
02|136574 02|136745 02|137456 02|143567 02|143576 02|143675 02|153467
02|153476 02|156374 02|163475 02|163574 02|315467 02|316457 02|345167
0213|4567 0213|4576 0213|4657 0213|5674 021345|67 021345|76 021346|57
021356|74 0214|3576 0214|5637 0214|5673 021435|67 021437|56 021456|73
0215|3476 0215|4367 0215|4376 021534|76 021537|46 0216|3745 0216|4375
0217|3465 0217|3645 0217|4536 021734|56 03|124567 03|124576 03|124657
03|125476 03|125647 03|125674 03|125746 03|126457 03|126475 03|126574
03|126745 03|127456 03|142567 03|142576 03|142675 03|152467 03|152476
03|156274 03|162475 03|162574 03|215467 03|216457 03|241567 03|245167
0312|4567 0312|4576 0312|4657 0312|5674 031245|67 031245|76 031246|57
031256|74 0314|2567 0314|2576 0314|5627 0314|5672 031425|67 031427|56
031456|72 0315|2476 0315|4267 0315|4276 031524|76 031527|46 0316|2745
0316|4275 0317|2465 0317|2645 0317|4526 031724|56 04|123567
"""


@lru_cache(None)
def reduce_word(word):
    # Generators 1,2,3 are the directions D_i. 4,5 stand for D_1^2,D_2^2.
    for index, (a, b) in enumerate(zip(word, word[1:])):
        if a < b:
            continue

        def replace(*middle):
            return reduce_word(word[:index] + middle + word[index + 2:])

        if a == b:
            if a == 3:
                return replace(4) ^ replace(5)
            return replace(a + 3 if a <= 2 else a)

        result = replace(b, a)
        if a <= 3:
            result ^= replace(a ^ b)
        elif b <= 3 and b != a - 3:
            result ^= replace(b)
        return result
    # The 32 ordered squarefree words are indexed by subsets.
    return 1 << sum(1 << (a - 1) for a in word)


def check():
    forms = []
    for line in RELATIONS.split():
        paired, ordered = line.split("|")
        assert sorted(paired + ordered) == list("01234567")
        assert len(paired) % 2 == 0
        indices = list(map(int, paired))
        pairs = list(zip(indices[::2], indices[1::2]))
        forms.append((pairs, tuple(map(int, ordered))))
    counts = Counter(len(pairs) for pairs, order in forms)
    assert counts == {0: 81, 1: 72, 2: 47, 3: 30}
    for colors in product((1, 2, 3), repeat=8):
        total = 0
        for pairs, order in forms:
            if all(colors[i] == colors[j] for i, j in pairs):
                total ^= reduce_word(tuple(colors[j] for j in order))
        assert total == 0, colors
    print("Verified 230 terms on 6561 colorings, with 81 uncontracted terms.")


if __name__ == "__main__":
    check()
\end{CertSource}

\subsection{Cubic contractions}\label{cert:prog:3}

\leavevmode\par\nopagebreak\noindent\textit{Source file.}\quad\texttt{\detokenize{03_cubic_contractions.cpp}}

\begin{CertSource}
// C++17 independent convolution check of the cubic matching certificate.
// Free binary tensor coefficients are extracted in distinct labelled slots.
#include <array>
#include <cassert>
#include <cstdio>
#include <vector>

using Matrix = unsigned short;
using Colors = std::array<int, 11>;
std::array<std::array<Matrix, 512>, 512> mult;
std::array<Matrix, 4> actor{};
std::array<int, 12> pow3{};

int bit(int row, int col) { return 1 << (3 * (row - 1) + col - 1); }

void prepare() {
    for (int a = 0; a < 512; ++a) for (int b = 0; b < 512; ++b) {
        Matrix out = 0;
        for (int i = 1; i <= 3; ++i) for (int j = 1; j <= 3; ++j) {
            for (int k = 1; k <= 3; ++k)
                if ((a & bit(i,k)) && (b & bit(k,j))) out ^= bit(i,j);
        }
        mult[a][b] = out;
    }
    for (int c = 1; c <= 3; ++c) for (int start = 1; start <= 3; ++start)
        if (start != c) actor[c] |= bit(start, start ^ c);
    pow3[0] = 1;
    for (int n = 1; n <= 11; ++n) pow3[n] = 3 * pow3[n-1];
}

Colors colors(int code, int n) {
    Colors col{};
    for (int i = 0; i < n; ++i, code /= 3) col[i] = 1 + code % 3;
    return col;
}

std::vector<Matrix> cubic(int n) {
    std::vector<Matrix> result(pow3[n]);
    const Matrix id = bit(1,1) | bit(2,2) | bit(3,3);
    const int all = (1 << n) - 1;
    for (int code = 0; code < pow3[n]; ++code) {
        Colors col = colors(code, n);
        std::array<Matrix, 256> g{}, square{};
        g[0] = id;
        for (int s = 1; s <= all; ++s) {
            int last = 31 - __builtin_clz(s);
            g[s] = mult[g[s ^ (1 << last)]][actor[col[last]]];
        }
        // g is prod(1+t_i D_i). Remove its constant term and convolve
        // over disjoint labelled supports (t_i^2 = 0).
        g[0] = 0;
        for (int s = 1; s <= all; ++s)
            for (int sub = (s-1) & s; sub; sub = (sub-1) & s)
                square[s] ^= mult[g[sub]][g[s ^ sub]];
        for (int s = 0; s <= all; ++s) result[code] ^= mult[square[s]][g[all^s]];
    }
    return result;
}

int matching_count(int open, int fixed, int depth, std::array<int,5>& place,
                   const std::vector<unsigned char>& values) {
    if (!open) {
        int parity = 0;
        for (int code = 0; code < pow3[depth]; ++code) {
            int index = fixed, rest = code;
            for (int j = 0; j < depth; ++j, rest /= 3) index += (rest % 3) * place[j];
            parity ^= values[index];
        }
        assert(!parity);
        return 1;
    }
    const int i = __builtin_ctz(open);
    open ^= (1 << i);
    int count = 0;
    for (int bits = open; bits; bits &= bits-1) {
        const int j = __builtin_ctz(bits);
        place[depth] = pow3[i]+pow3[j];
        count += matching_count(open ^ (1 << j), fixed, depth+1, place, values);
    }
    return count;
}

int main() {
    prepare();
    std::array<std::vector<Matrix>,9> cubes;
    for (int n = 0; n <= 8; ++n) cubes[n] = cubic(n);
    int total = 0;
    for (int n = 1; n <= 11; n += 2) {
        int cases = 0, active = 0;
        for (int l = 0; l <= 3; ++l) for (int r = 0; r <= 3; ++r) {
            const int b = n-l-r;
            if (b < 0 || b > 8) continue;
            std::vector<unsigned char> values(pow3[n]);
            bool nonzero = false;
            for (int code = 0; code < pow3[n]; ++code) {
                Colors col = colors(code, n);
                Matrix mat = cubes[b][(code / pow3[l]) % pow3[b]];
                for (int i = l-1; i >= 0; --i) mat = mult[actor[col[i]]][mat];
                for (int i = n-r; i < n; ++i) mat = mult[mat][actor[col[i]]];
                values[code] = bool(mat & bit(1,3));
                nonzero |= values[code];
            }
            active += nonzero;
            std::array<int,5> place{};
            for (int i = 0; i < n; ++i)
                cases += matching_count(((1 << n)-1) ^ (1 << i), pow3[i], 0, place, values);
        }
        std::printf("%d %d %d\n", n, cases, active);
        total += cases;
    }
    assert(total == 120063);
    std::printf("total %d\n", total);
}
\end{CertSource}

\subsection{Ternary operator algebra}\label{cert:prog:4}

\leavevmode\par\nopagebreak\noindent\textit{Source file.}\quad\texttt{\detokenize{04_ternary_algebra.py}}

\begin{CertSource}
from collections import deque
from itertools import product,permutations
import sys,time
D=9
count=(3**(D+1)-1)//2
p3=[3**d for d in range(D+2)]
start=[(n-1)//2 for n in p3]
degree_mask=[((1<<p3[d])-1)<<start[d] for d in range(D+1)]
keep=(1<<start[D])-1
one=1
xs=[1|(1<<(a+1)) for a in range(3)]
def mul(a,b):
 layers=[(d,b&degree_mask[d]) for d in range(D+1) if b&degree_mask[d]]
 v=0
 while a:
  bit=a&-a
  i=bit.bit_length()-1
  for d,t in layers:
   if i>=start[D-d+1]:break
   v^=t<<(i*p3[d])
  a-=bit
 return v
def prod(seq):
 a=1
 for g in seq:a=mul(a,g)
 return a
def cube(a):return mul(mul(a,a),a)
def inv(a):return cube(a)
def comm(a,b):return prod([inv(a),inv(b),a,b])
def ln(a,*tail):
 for b in tail:a=comm(a,b)
 return a
def ell(x,y,z,u):
 return prod([ln(y,x,x,x,z),ln(y,x,x,y,z,x),ln(y,x,x,z,x,z,z),ln(mul(u,u),x,mul(y,y),x,x)])
def expand_masks(n):
 k=1
 while k<n:k*=2
 masks=[]
 while k>1:
  k//=2
  mask=0
  for j in range(0,n,2*k):mask|=((1<<k)-1)<<(3*j+3*k)
  masks.append((2*k,mask))
 return masks
smasks=expand_masks(start[D])
def right(a):
 for s,m in smasks:a^=((a<<s)&m)|(((a<<s)&m)>>s)
 return a<<1
def left3(a):
 bydeg=[(v,p3[d]) for d in range(D) if (v:=a&degree_mask[d])]
 return [sum(v<<((j+1)*power) for v,power in bydeg) for j in range(3)]
for k in [0,1,2,3,4,start[D]-1]:
 assert right(1<<k)==1<<(3*k+1)
basis={}; queue=deque()
def ins(a):
 while a:
  i=(a&-a).bit_length()-1
  if i not in basis:
   basis[i]=a
   if i<start[D]:queue.append(a&keep)
   return
  a^=basis[i]
def normal(a):
 for k in sorted(basis):
  if a>>k&1:a^=basis[k]
 return a
def fill():
 while queue:
  a=queue.popleft()
  if a:
   r=right(a)
   for row in [r, r<<1,r<<2]+left3(a):ins(row)

for n in range(1,6):
 for w in product(range(3),repeat=n):
  g=prod(xs[i] for i in w)
  ins(cube(g^1))
 fill()
assert count-len(basis)==133
x,y,z=xs
assert normal(ell(x,y,z,z)^1)==0
assert normal(ln(y,x,x,x,x)^1)==0
\end{CertSource}

\subsection{Four-generator lower bound}\label{cert:prog:5}

\leavevmode\par\nopagebreak\noindent\textit{Source file.}\quad\texttt{\detokenize{05_rank_four_lower.py}}

\begin{CertSource}
from functools import cache
from itertools import product, permutations

import sys

# The special actor is 1, the pairs are (2,3),...,(12,13).
# Slot zero gets marks 1,2,4,6; right context X_13 throughout.
TEMPLATES = (
    ((3,5,8),  (9,10,12), (7,11)),
    ((3,5,12), (7,8,10),  (9,11)),
    ((3,7,10), (5,8,12),  (9,11)),
    ((3,8,10), (5,9,11),  (7,12)),
    ((3,5,8),  (7,9,10),  (11,12)),
    ((3,5,10), (7,8,11),  (9,12)),
    ((3,7,8),  (9,10,12), (5,11)),
)
# Direction order is M_1,M_2,M_3,H_1,H_2. Directions are zero based.
SQUARE = ((3,), (4,), (3,4), (3,), (4,))

@cache
def reduced(word):
    """Ordered derivative monomials with nonzero coefficients, as masks."""
    for k,(i,j) in enumerate(zip(word,word[1:])):
        if i<j:
            continue
        head, tail = word[:k], word[k+2:]
        if i==j:
            result = frozenset()
            extra = SQUARE[i]
        else:
            result = reduced(head+(j,i)+tail)
            if i<3:
                extra = (3-i-j,)
            else:
                extra = (j,) if j<3 and j!=i-3 else ()
        for x in extra:
            result ^= reduced(head+(x,)+tail)
        return result
    return frozenset([sum(1<<i for i in word)])

def evaluations(groups, context):
    """Expand the pairing and reduce its four differential operators."""
    labels = sorted(sum(groups,()) + context)
    m = len(labels)
    assert 3 <= m <= 13 and m%2
    assert labels == list(range(1,m+1))
    selected = set()
    for colors in product((1,2,3),repeat=(m-1)//2):
        mark = (1,2) + tuple(c for a in colors for c in (a,a))
        col = 3
        for index in reversed(context):
            col ^= mark[index]
            if not col:
                break
        if col==0:
            continue
        factors = [reduced(tuple(mark[j]-1 for j in group)) for group in groups]
        for masks in product(*factors):
            selected ^= {(masks,col-1)}
    for p in permutations(range(4)):
        # Convert each column selector to a bit set on the 20-bit masks.
        bc = [bytearray(1<<17) for _ in range(3)]
        for masks,c in selected:
            key = sum(masks[i]<<(5*j) for j,i in enumerate(p))
            bc[c][key>>3] |= 1<<(key&7)
        yield tuple(int.from_bytes(a,'little') for a in bc)

def selectors(template):
    return evaluations(((1,2,4,6),) + template,(13,))

def containing(i):
    """One bit for each of the 2^20 masks containing parameter i."""
    spacing = 1<<i
    mask = ((1<<spacing)-1)<<spacing
    for j in range(i+1,20):
        mask |= mask<<(1<<j)
    return mask

MASKS = [containing(k) for k in range(20)]

def coefficients(word):
    """Full group expansion on 20 square-zero commuting parameters."""
    path = []
    for letter in word:
        g = list(range(5*int(letter),5*int(letter)+5))
        path = path[::-1]+g[::-1]+path+g if path else g
    row = [1,0,0]
    for idx in path:
        t = idx%5
        j,k = (t+1)%3, (t+2)%3
        a,b = row[j], row[k]
        shift, mask = 1<<idx, MASKS[idx]
        # M_i exchanges the other two colors. H_i fixes them.
        src_j,src_k = (b,a) if t<3 else (a,b)
        row[j] = a ^ ((src_j<<shift)&mask)
        row[k] = b ^ ((src_k<<shift)&mask)
    row[0] ^= 1
    return row

COUNTS = (6,20,55,64,80,80,40,20,10)
EXTRA = (
    ((), (2,), (1,), (), (3,)),
    ((2,), (), (5,), (6,), (7, 3, 1, 4)),
    ((), (3,), (1, 5), (), (2, 4)),
    ((3, 8), (6, 2), (5, 9), (), (4, 1, 7)),
    ((5,), (8, 1, 7), (2,), (6,), (3, 4, 9)),
    ((6, 1), (), (), (4, 2), (3, 7, 5)),
    ((7,), (5, 3, 8), (9, 6), (1,), (2, 4)),
    ((), (1, 4), (6, 2, 5), (), (3, 7)),
    ((), (3,), (1, 6), (2, 5), (4, 7)),
    ((1, 3), (11, 6, 5), (7, 8, 10, 9), (), (4, 2)),
    ((3, 6), (9,), (1,), (10, 5, 7), (11, 4, 2, 8)),
    ((6,), (4, 1), (2,), (3, 5, 9), (7, 8)),
    ((9, 2, 4), (7, 3), (8,), (), (1, 6, 5)),
    ((), (8, 10, 9), (11, 1), (6, 4), (2, 7, 5, 3)),
    ((1, 6), (2, 5), (3, 4, 10, 8), (7, 9), (11,)),
    ((1,), (5, 11), (6,), (4, 8, 3, 9), (2, 10, 7)),
    ((5,), (2, 4, 1), (7,), (3,), (6,)),
    ((), (9, 4), (3, 8, 6), (10, 7, 1, 5), (2, 11)),
    ((8, 4, 2, 9), (1, 10, 5), (3, 7), (6,), (11,)),
    ((), (4, 8), (9, 1, 11), (7, 2), (10, 5, 3, 6)),
)

def binary_rank(rows):
    echelon = {}
    for row in rows:
        while row:
            j = row.bit_length()-1
            if j not in echelon:
                echelon[j] = row
                break
            row ^= echelon[j]
    return len(echelon)

def main():
    words = """
12 13 23 02 03 01 122 133 121 131 233 232 022 033 011 020 030 010 032
031 021 132 231 130 120 230 0303 0202 0101 1313 1212 2323 1222 1333 1211
1311 2333 2322 0222 0333 0111 0200 0300 0100 1220 1330 1210 1310 2330
2320 1202 1303 1201 1301 2303 2302 1200 1300 0201 0301 2300 0302 2331
2321 2313 2312 2311 1312 0312 1302 2301 1320 2310 0322 0332 0311 0211
0331 0221 1322 1332 23211 23311 23131 23213 23200 23300 13100 12100
13300 12200 23030 23203 13030 12020 13103 12102 23231 23121 23230 13130
12120 23020 13010 12010 23301 23101 23130 23011 23001 23031 23310 23013
23012 13022 13002 23021 13102 23201 13021 23120 13012 23010 13020 23210
13120 13302 03120 23202 23303 13101 12101 13303 12202 23212 23313 02010
03010 03020 13121 03012 12012 13013 23023 23123 233011 232011 232031
232130 230211 230311 233001 232001 230301 230201 230101 130102 232301
232310 231301 231201 233101 232101 230210 230310 230011 131002 233010
232010 231011 131012 232120 233130 232021 233031 230010 130020 131302
131022 232013 133002 130022 130120 121200 131300 121020 131030 232300
232030 232311 232131 030120 131021 233013 232012 232020 233030 131010
121010 133030 122020 232121 233131 231211 231311 232313 232123 130100
120100 230200 230300 120200 130300 131303 121202 232303 232023 121012
131013 231310 231210 231300 230213 131020 231200 2321231 2323131 2321311
2320230 2323030 1310130 1210120 1313030 1212020 2320300 1310300 1210200
2323001 2320301 2303011 2302011 2330011 2320011 2323101 2321301 2323011
2320311 2302131 2303101 2302101 2323010 2320310 2320101 2330101 2313010
2312010 2321300 2313011 2312011 2320231 2323031 2320211 2330311 2303010
2302010 2303001 2302001 2300101 1301002 2321230 2323130 2331011 2321011
2331301 2321201 2320210 2330310 2301011 1310102 2330301 2320201 2321310
1210122 1310133 2320233 1220200 1330300 1210100 1310100 2330300 2320200
2321233 2331311 2321211 2331300 2331310 2321210 1310122 2321200 1303002
1300202 1310132 2302130 1310022 1313002 13011020 23002011 23002101
23003011 23003101 23012011 23013011 23022010 23022011 23022101 23022301
23022310 23022311 23022313 23032001 23032010 23032011 23032101 23032301
23032310 23032311 23033010 23033011 23033101 23102011 23102300 23102301
23102311 23103011 23122010 23122011 23122301 23132010 23132011 23132301
23133010 23133011 23302011 23302101 23312011 133210100 231210100
232120100 232121010 233032100 233120100 233121010 233121100 233130100
233131010 233132010 233132020 233132021 233132100 233132101 233202100
233210100 233212010 233212100 233212101 2321210100 2331210100 2331310100
2331320100 2331320200 2331320210 2331320211 2331321010 2332120100
2332121010
""".split()
    assert [len(w) for w in words] == [i+2 for i,c in enumerate(COUNTS) for _ in range(c)]
    templates = tuple(((1,2,4,6),)+t+((13,),) for t in TEMPLATES)+EXTRA
    fields = []
    for a,b,c,d,context in templates:
        n = len(a+b+c+d)
        for gradient in evaluations((a,b,c,d),context):
            fields.append((n,gradient))
    rows = [0]*len(fields)
    for j,w in enumerate(words):
        args = coefficients(w)
        for i,(n,gradient) in enumerate(fields):
            if not len(w)<=n<2*len(w):
                continue
            t = sum((a&b).bit_count() for a,b in zip(args,gradient)) & 1
            rows[i] |= t<<j
    if '--matrix' in sys.argv:
        for (n,_),row in zip(fields,rows):
            print(n,f'{row:094x}')
    print("Weight  Rank from this weight  Rank from next weight  Difference")
    start = 0
    for k,d in enumerate(COUNTS,2):
        current = [row>>start for (n,_),row in zip(fields,rows) if k<=n<2*k]
        full = binary_rank(current)
        high = binary_rank(row>>d for row in current)
        print(k,full,high,full-high)
        assert full-high == d
        start += d
    print("Independent ordered binary choices",start)
    print("Log-order lower bound, including four abelian C4 coordinates",start+8)

if __name__=='__main__':
    main()
\end{CertSource}

\subsection{Changes of a marked argument}\label{cert:prog:6}

\leavevmode\par\nopagebreak\noindent\textit{Source file.}\quad\texttt{\detokenize{06_marked_derivatives.py}}

\begin{CertSource}
from functools import reduce
from itertools import product

def act(v, columns):
    out = 0
    while v:
        bit = v & -v
        out ^= columns[bit.bit_length() - 1]
        v ^= bit
    return out

def extend(right):
    d = len(right[0])
    width = 1 + 3*d
    shift = [1 + j*d for j in range(3)]
    words = [w for k in range(1, 6) for w in product(range(3), repeat=k)]
    piv = {}
    def normal(v):
        for i in sorted(piv, reverse=True):
            if (v >> i) & 1:
                v ^= piv[i]
        return v
    for w in words:
        for i in range(d):
            p = 1 << i
            row = 0
            for t in range(3):
                for j in w:
                    if t != 1:
                        row ^= p << shift[j]
                    p ^= act(p, right[j])
            while row:
                h = row.bit_length()-1
                if h not in piv:
                    piv[h] = row
                    break
                row ^= piv[h]
    free = [i for i in range(width) if i not in piv]
    inds = {i:k for k,i in enumerate(free)}
    red = []
    for i in range(width):
        v = normal(1 << i)
        red.append(sum(1 << inds[j] for j in free if (v >> j) & 1))
    proj = [1] + [v for j in range(3) for v in right[j]]
    assert free[0] == 0
    return [[act(proj[i] << shift[j], red) for i in free] for j in range(3)]

right = [[0] for j in range(3)]
dims = [1]
for t in range(10):
    right = extend(right)
    dims.append(len(right[0]))
print(dims)
assert dims[-2:] == [133,133]

def inverse(w):
    return tuple(-j for j in reversed(w))
def comm(u,v):
    return inverse(u)+inverse(v)+u+v
def bracket(*args):
    return reduce(comm,args)
x,y,z = (1,), (2,), (3,)
word = (bracket(y,x,x,x,z)+bracket(y,x,x,y,z,x)
        +bracket(y,x,x,z,x,z,z)+bracket(z+z,x,y+y,x,x))
def derivative(w,i):
    v = 0
    for j in w:
        if j == -i:
            v ^= 1
        for k in range(3 if j < 0 else 1):
            v ^= act(v,right[abs(j)-1])
        if j == i:
            v ^= 1
    return v
print(derivative(word,3), derivative(bracket(y,x,x,x,x),2))
assert derivative(word,3) == derivative(bracket(y,x,x,x,x),2) == 0
\end{CertSource}

\subsection{Local relations on actor lists}\label{cert:prog:7}

\leavevmode\par\nopagebreak\noindent\textit{Source file.}\quad\texttt{\detokenize{07_local_operators.py}}

\begin{CertSource}
from functools import lru_cache, reduce
from itertools import combinations, permutations, product
from math import comb
from operator import xor


def lin(x, images):
    v = 0
    while x:
        i = x.bit_length() - 1
        x ^= 1 << i
        v ^= images[i]
    return v


def residue(x, pivots):
    while x:
        i = x.bit_length() - 1
        if i not in pivots:
            break
        x ^= pivots[i]
    return x


def close(seeds, maps=()):
    pivots = {}
    for seed in seeds:
        agenda = [seed]
        while agenda:
            x = residue(agenda.pop(), pivots)
            if x:
                pivots[x.bit_length() - 1] = x
                agenda.extend(lin(x, g) for g in maps)
    return pivots


class Space:
    # A is -1. Marks X,Y,Z,T are 0,1,2,3 respectively.
    def __init__(self, q, previous=None, full_defect=False):
        self.previous = previous
        self.pivots = {}
        if not q:
            self.words = [(), (-1,), (-1, -1)]
            return
        self.candidates = [
            tuple(i + (i >= j) for i in w) + (j,) + (-1,) * k
            for j in range(q) for k in range(3) for w in previous.words
        ]
        expand, candidates = self.expand, self.candidates
        seeds = []
        if previous.pivots:
            left = [expand((q - 1,) + w) for w in previous.candidates]
            seeds.extend(lin(v, left) for v in previous.pivots.values())
        norms = []
        for z in range(4):
            v = 0
            # (g-1)^3=1+g+g^2+g^3. Keep only terms containing all marks.
            exponents = [p for p in range(3) if comb(z, p) % 2]
            for k in range(1, 4):
                for slots in product(range(k), repeat=q):
                    pieces = [tuple(i for i, j in enumerate(slots) if j == r)
                              for r in range(k)]
                    for powers in product(exponents, repeat=k):
                        w = sum((s + (-1,) * p for s, p in zip(pieces, powers)), ())
                        v ^= expand(w)
            norms.append(v)
        maps = []
        if q >= 2:
            for perm in ([1, 0] + list(range(2, q)), list(range(1, q)) + [0]):
                maps.append([expand(tuple(perm[i] if i >= 0 else i for i in w))
                             for w in candidates])
        maps.append([expand((-1,) + w) for w in candidates])
        maps.append([expand(w + (-1,)) for w in candidates])

        def conjugate_difference(w):
            j = w.index(0)
            return reduce(xor, (expand(w[:j] + (-1,) * a + (0,)
                                       + (-1,) * b + w[j+1:])
                                for a, b in product(range(3), range(2)) if a or b), 0)

        maps.append([conjugate_difference(w) for w in candidates])
        if not full_defect:
            seeds.extend(norms)
        else:
            defect = norms[1]
            seeds.extend([norms[0], norms[2], norms[3] ^ defect])
            # Only the two mark permutations carry defect to itself.
            # The multiplications and the conjugation difference kill it.
            seeds.extend(lin(defect, g) ^ (defect if i < 2 else 0)
                         for i, g in enumerate(maps))
        self.pivots = close(seeds, maps)
        self.words, self.normal = [], []
        for i, w in enumerate(candidates):
            if i in self.pivots:
                x = lin(self.pivots[i] ^ (1 << i), self.normal)
            else:
                x = 1 << len(self.words)
                self.words.append(w)
            self.normal.append(x)
        if full_defect:
            self.defect = lin(defect, self.normal)
        print("rank", q, "columns", len(candidates), "retained", len(self.words))

    def expand(self, w):
        k = 0
        while w[-1-k] == -1:
            k += 1
        if k >= 3:
            return 0
        last = w[-1-k]
        prefix = tuple(i - (i > last) for i in w[:-1-k])
        return self.previous.eval(prefix) << ((3 * last + k) * len(self.previous.words))

    @lru_cache(maxsize=None)
    def eval(self, w):
        if self.previous is None:
            return (1 << len(w)) if len(w) < 3 else 0
        return lin(self.expand(w), self.normal)


def check_insertion():
    s = Space(0)
    for q in range(1, 5):
        s = Space(q, s, full_defect=(q == 4))
    sym = close((1 << j) ^ s.eval(tuple(1-i if i in (0, 1) else i for i in w))
                for j, w in enumerate(s.words))

    def val(w):
        return s.eval(tuple('AXYZT'.index(i) - 1 for i in w.replace('N', 'XY')))

    terms = [''.join(p) for b in ('T', 'AT') for u in ('XZY', 'NZ', 'ZN')
             for p in permutations(['A', b, u])]
    terms += 'NZAT NAZT ZTAN ZATN TNAZ TANZ NTAZA ZNTAA AZATN AATNZ'.split()
    rem = residue(reduce(xor, map(val, terms), s.defect), sym)
    print("exchange rank", len(sym), "remainder", rem)
    assert len(s.words) == 100 and len(sym) == 41 and not rem
    



def check_gap(s, q):
    # A is arbitrary, A^3=0. X,Y,Z,T are squarefree.
    # s.eval gives coordinates in the quotient by the known norm relations.
    def ev(word):return s.eval(tuple('AXYZT'.index(i)-1 for i in word))
    swap = str.maketrans('XY','YX')
    def columns():
        for order in permutations('XYZT'[:q]):
            for ks in product(range(3), repeat=q+1):
                word=''.join('A'*k+t for k,t in zip(ks,(*order,'')))
                yield ev(word)^ev(word.translate(swap))
                if 'XY' in word:yield ev(word)
    J=close(columns())
    if q==3:
        # C(AZ + ZA) + AXZY + XZYA + AXZYA
        terms='XAZY XZAY AXZY XZYA AXZYA'.split()
    else:
        # Sum over the six orders of A, (1+A)T, XZY
        terms=[''.join(p) for B in ('T','AT') for p in permutations(['A',B,'XZY'])]
    test=reduce(xor,map(ev,terms),0)
    rem=residue(test,J)
    print('marks',q,'dimension before imposing J',len(s.words),
          'rank of J',len(J),'remainder',rem)
    assert not rem and len(J) == {3:32, 4:81}[q]



def check_two_triples(p):
    # SIX marks, with no cubic relation using all of them.
    # Column order is last mark, final A-power, prefix coordinate.
    raw=Space.__new__(Space)
    raw.previous=p
    X=(0,1,2)
    Y=(3,4,5)
    marks=X+Y
    A=(-1,)
    def sub(w,b):
        return tuple(-1 if i<0 else b[i] for i in w)
    def omit(k):
        return tuple(i for i in marks if i!=k)
    cand=[sub(w,omit(k))+(k,)+A*j
          for k in marks for j in range(3) for w in p.words]
    def rows():
        # Interchange any neighboring marks inside either triple.
        for i in (0,1,3,4):
            b=list(marks)
            b[i],b[i+1]=b[i+1],b[i]
            for a,w in enumerate(cand):
                yield (1<<a)^raw.expand(sub(w,b))
        # Left multiply known five-mark relations by one new mark.
        for k in (0,3):
            left=[i for i in X if i!=k]
            right=[i for i in Y if i!=k]
            for I in combinations(range(5),len(left)):
                it,jt=iter(left),iter(right)
                b=[next(it if i in I else jt) for i in range(5)]
                cols=[raw.expand((k,)+sub(w,b))for w in p.candidates]
                for v in p.pivots.values():yield lin(v,cols)
    R=close(rows())
    print('Six marks, columns',len(cand),'rank',len(R))
    for h in ((),A):
        def e(x,y):
            return raw.expand(x[:2]+h+y+x[2:]) ^ raw.expand(x[:1]+h+y+x[1:])
        v=residue(e(X,Y)^e(Y,X),R)
        print('Inserted A-power',len(h),'remainder',v)
        assert v==0
    assert len(cand) == 4302 and len(R) == 4250



s = Space(0)
for q in range(1, 6):
    s = Space(q, s)
    if q in (3, 4):
        check_gap(s, q)
check_two_triples(s)
check_insertion()

# Compute all cubic relation rows in arities 2..5.
# Two inputs have colors 1,2, the output 3; the other inputs are paired.
def pairings(labels):
    if not labels:
        yield ()
    for j in range(1, len(labels)):
        for rest in pairings(labels[1:j] + labels[j+1:]):
            yield ((labels[0], labels[j]),) + rest


def small_arity(n):
    words = list(permutations(range(1, n)))
    index = {word:i for i, word in enumerate(words)}
    relations = []
    for w in words:
        for a in range(n-1):
            for b in range(a+3, n):
                chunk = w[a:b]
                row = 0
                for mask in product(range(3), repeat=b-a):
                    if len(set(mask)) == 3:
                        mid = tuple(x for j in range(3)
                                    for x,y in zip(chunk, mask) if y==j)
                        row ^= 1 << index[w[:a]+mid+w[b:]]
                relations.append(row)
    r = n + n%2
    tests = []
    for x,y in combinations(range(r),2):
        others = tuple(i for i in range(r) if i not in (x,y))
        for pairs in pairings(others):
            row = 0
            for c in product((1,2,3), repeat=len(pairs)):
                colors = [0]*r
                colors[x],colors[y] = 1,2
                for (u,v),t in zip(pairs,c):
                    colors[u] = colors[v] = t
                for j,w in enumerate(words):
                    t = colors[0]
                    for i in w + ((n,) if n%2 else ()):
                        t ^= colors[i]
                        if not t:
                            break
                    if t == 3:
                        row ^= 1<<j
            tests.append(row)
    dims = len(words)-len(close(relations)), len(close(tests))
    print('small arity', n, *dims)
    assert dims == {2:(1,1),3:(2,2),4:(5,5),5:(14,14)}[n]
    assert all(bin(r&t).count("1")%2 == 0 for r in relations for t in tests)


for n in range(2,6):
    small_arity(n)
\end{CertSource}

\subsection{Mixed operator identity}\label{cert:prog:8}

\leavevmode\par\nopagebreak\noindent\textit{Source file.}\quad\texttt{\detokenize{08_mixed_quotient.py}}

\begin{CertSource}
from collections import deque
from functools import lru_cache
from itertools import product


def indices(row):
    while row:
        bit = row & -row
        yield bit.bit_length() - 1
        row ^= bit


def binary_sum(values):
    result = 0
    for value in values:
        result ^= value
    return result


def remainder(pivots, row):
    for index in sorted(pivots, reverse=True):
        if (row >> index) & 1:
            row ^= pivots[index]
    return row


def close_relations(seeds, images):
    pivots = {}
    pending = deque()

    def insert(row):
        row = remainder(pivots, row)
        if row:
            pivots[row.bit_length() - 1] = row
            pending.append(row)

    for seed in seeds:
        insert(seed)
    while pending:
        for row in images(pending.popleft()):
            insert(row)
    return pivots


words = [w for n in range(9) for w in product('AX', repeat=n)]
column = {w: i for i, w in enumerate(words)}
letter = {c: 1 << column[(c,)] for c in 'AX'}


@lru_cache(None)
def raw_product(left, right):
    return binary_sum(1 << column[words[i] + words[j]]
                      for i in indices(left) for j in indices(right)
                      if len(words[i]) + len(words[j]) <= 8)


def unit_word(word):
    value = 1
    for c in word:
        value = raw_product(value, 1 ^ letter[c])
    return value


units = [unit_word(w) for n in range(5)
         for w in product('AX', repeat=n)]


def cubic_rows():
    for g in units:
        h = g ^ 1
        yield raw_product(raw_product(h, h), h)


def outside_products(row):
    for c in letter.values():
        yield raw_product(c, row)
        yield raw_product(row, c)


pivots = close_relations(cubic_rows(), outside_products)
free = [i for i in range(len(words)) if i not in pivots]
dim = len(free)
assert dim == 19
for i, w in enumerate(words):
    if len(w) == 8:
        assert remainder(pivots, 1 << i) == 0
index = {col: i for i, col in enumerate(free)}


def pack(row):
    return binary_sum(1 << index[i]
                      for i in indices(remainder(pivots, row)))


@lru_cache(None)
def basis_product(i, j):
    return pack(raw_product(1 << free[i], 1 << free[j]))


@lru_cache(None)
def multiply(left, right):
    return binary_sum(basis_product(i, j)
                      for i in indices(left) for j in indices(right))


def tensor(left, right):
    return binary_sum(1 << (i * dim + j)
                      for i in indices(left) for j in indices(right))


def table(action):
    return [action(1 << i, 1 << j)
            for i in range(dim) for j in range(dim)]


one = pack(1)
a, x = (pack(letter[c]) for c in 'AX')
actions = []
for h in (a, x):
    g = one ^ h
    inverse = multiply(multiply(g, g), g)
    actions.append(table(lambda l, r: tensor(multiply(h, l), r)))
    actions.append(table(lambda l, r: tensor(l, multiply(r, h))))
    actions.append(table(lambda l, r: tensor(multiply(l, inverse),
                                              multiply(g, r))))


def marked_rows():
    for raw in units:
        g = pack(raw)
        h = g ^ one
        square = multiply(h, h)
        yield (tensor(square, g) ^ tensor(h, multiply(g, h))
               ^ tensor(one, multiply(g, square)))


def marked_images(row):
    for action in actions:
        yield binary_sum(action[i] for i in indices(row))


marked = close_relations(marked_rows(), marked_images)
assert dim * dim - len(marked) == 45
n_actor = multiply(x, x)


def context(word):
    value = one
    for c in word:
        value = multiply(value, n_actor if c == 'N' else a)
    return value


templates = ['uNa', 'Nua', 'uaN', 'Nau', 'auN', 'aNu',
             'uaNa', 'auNa', 'auaN', 'Nauaa', 'auNaa']
residues = []
for word in templates:
    left, right = word.split('u')
    row = tensor(context(left), context(right))
    residues.append(remainder(marked, row))
assert binary_sum(residues) == 0


def comparison_bits(word, r):
    slots = word.count('a')
    ends, interior = 0, 0
    for assignment in product(range(slots), repeat=r):
        if len(set(assignment)) != slots:
            continue
        blocks = [[i + 2 for i in range(r) if assignment[i] == s]
                  for s in range(slots)]
        choices = iter(blocks)
        sequence = []
        for c in word:
            if c == 'a':
                sequence.extend(next(choices))
            else:
                sequence.append(0 if c == 'N' else 1)
        first, last = sequence[0], sequence[-1]
        ends ^= first > last
        for j in range(1, len(sequence) - 2):
            interior ^= (max(first, sequence[j]) >
                         max(sequence[j + 1], last))
    return ends | (interior << 1)


expected = [0, 0, 0, 0, 1, 1, 1, 1, 1, 0, 0]
for r in (6, 10):
    assert [comparison_bits(w, r) >> 1 for w in templates] == expected
print(dim, dim * dim - len(marked), binary_sum(residues), expected)
\end{CertSource}

\subsection{Comparison series in arbitrary arity}\label{cert:prog:9}

\leavevmode\par\nopagebreak\noindent\textit{Source file.}\quad\texttt{\detokenize{09_comparison_parity.py}}

\begin{CertSource}
from itertools import combinations, product
from math import comb

def comparison_numerator(word):
    blocks = [i for i, letter in enumerate(word) if letter == 'a']
    answer = 0
    for s in (2, 3, 4):
        for fixed in combinations((0, 1), 4 - s):
            for assignment in product(blocks, repeat=s):
                pos = [(word.index('N'), 0), (word.index('u'), 0)]
                pos += [(slot, 2*t + 2)
                        for t, slot in enumerate(assignment)]
                marked = list(fixed) + list(range(2, s + 2))
                f, i, j, l = sorted(marked, key=pos.__getitem__)
                if max(f, i) <= max(j, l):
                    continue
                def allowed(at):
                    return (pos[f] <= at <= pos[l]
                            and not pos[i] < at < pos[j])
                if not all(allowed(at) for at in pos):
                    continue
                unused = set(blocks) - set(assignment)
                for size in range(len(unused) + 1):
                    for absent in combinations(unused, size):
                        active = set(blocks) - set(absent)
                        odd_gaps = sum(
                            sum(allowed((slot, 2*t + 1))
                                for slot in active) % 2
                            for t in range(s + 1))
                        power = 8 - odd_gaps
                        for e in range(power + 1):
                            if comb(power, e) % 2:
                                answer ^= 1 << (s + e)
    return answer

templates = ('uNa','Nua','uaN','Nau','auN','aNu',
             'uaNa','auNa','auaN','Nauaa','auNaa')
assert [comparison_numerator(w) for w in templates] == [
    0,0,0,0,0x3fc,0x3fc,0x3fc,0xcc,0x3fc,0x2a8,0x198]
\end{CertSource}

\begin{thebibliography}{99}

\bibitem{AHN75}
W.~A. Alford, G. Havas and M.~F. Newman, Groups of exponent four,
\textit{Notices Amer. Math. Soc.} \textbf{22} (1975), A-301, abstract
75T--A51.

\bibitem{BRYANT}
R.~M. Bryant, review of M. Quick, \textit{A classification of some
insoluble varieties of groups of exponent four},
\href{https://zbmath.org/0890.20020}{Zbl 0890.20020}.

\bibitem{GAOZHOU}
Z. Gao and Y. Zhou, An explicit construction of a limit variety of groups,
preprint (2026), \href{https://arxiv.org/abs/2610.17086v1}{arXiv:2610.17086v1}.

\bibitem{GK}
C.~K. Gupta and A. Krasilnikov, The finite basis question for varieties
of groups---some recent results, \textit{Illinois J. Math.}
\href{https://doi.org/10.1215/ijm/1258488153}{\textbf{47} (2003), 273--283}.

\bibitem{HN80}
G. Havas and M.~F. Newman, Application of computers to questions like
those of Burnside, \textit{Lecture Notes in Math.} \textbf{806} (1980),
\href{https://staff.itee.uq.edu.au/havas/1980hn.pdf}{211--230}.

\bibitem{KOUROVKA}
E.~I. Khukhro and V.~D. Mazurov (eds.), \textit{The Kourovka Notebook:
Unsolved Problems in Group Theory},
\href{https://arxiv.org/abs/1401.0300}{arXiv:1401.0300}.

\bibitem{KRAS}
A.~N. Krasil'nikov, The identities of a group with nilpotent commutator
subgroup are finitely based, \textit{Math. USSR-Izv.}
\href{https://doi.org/10.1070/IM1991v037n03ABEH002158}{\textbf{37}
(1991), 539--553}.

\bibitem{NEUMANN}
H. Neumann, \textit{Varieties of Groups}, Ergebnisse der Mathematik und
ihrer Grenzgebiete, vol.~37, Springer-Verlag, Berlin, 1967,
\href{https://doi.org/10.1007/978-3-642-88599-0}{doi:10.1007/978-3-642-88599-0}.

\bibitem{QUICK97}
M. Quick, A classification of some insoluble varieties of groups of exponent
four, \textit{J. Algebra}
\href{https://doi.org/10.1006/jabr.1997.7133}{\textbf{197} (1997), 342--371}.

\bibitem{QUICK99}
M. Quick, Varieties of groups of exponent 4, \textit{J. London Math.
Soc.} (2) \href{https://doi.org/10.1112/S0024610799008169}{\textbf{60}
(1999), 747--756}.

\bibitem{RAZ}
Yu.~P. Razmyslov, On a problem of Hall and Higman, \textit{Math.
USSR-Izv.} \textbf{13} (1979), 133--146.

\bibitem{TOBIN}
S. Tobin, On groups with exponent four, \textit{Proc. Roy. Irish Acad.
Sect. A} \textbf{75} (1975), 115--120.

\bibitem{TUFFLEY}
C. Tuffley, \textit{Some computational results on modules connected with
Burnside groups of exponent 4}, \href{https://ir.canterbury.ac.nz/server/api/core/bitstreams/95c98646-3227-46e2-8bfc-04298b621adc/content}{Research Report~125}, University of Canterbury, May 1995.

\bibitem{VL85}
M.~R. Vaughan-Lee, The restricted Burnside problem, \textit{Bull.
London Math. Soc.} \href{https://doi.org/10.1112/blms/17.2.113}{\textbf{17}
(1985), 113--133}.

\bibitem{WRIGHT}
C.~R.~B. Wright, On the nilpotency class of a group of exponent four,
\textit{Pacific J. Math.}
\href{https://msp.org/pjm/1961/11-1/pjm-v11-n1-p32-p.pdf}{\textbf{11}
(1961), 387--394}.

\end{thebibliography}
\end{document}